\documentclass[11pt]{amsart}
\usepackage{amsmath,amssymb,amsthm,enumerate}
\usepackage[height=22.5cm,width=15.5cm]{geometry}
\usepackage[colorlinks=true,linkcolor=blue,citecolor=blue,urlcolor=blue]{hyperref}
\newtheorem{thm}{Theorem}

\newtheorem*{cor}{Corollary}
\newtheorem{theorem}{Theorem}[section]
\newtheorem{proposition}[theorem]{Proposition}
\newtheorem{lemma}[theorem]{Lemma}
\newtheorem{corollary}[theorem]{Corollary}
\newtheorem{conjecture}[theorem]{Conjecture}
\newtheorem{problem}[theorem]{Problem}
\theoremstyle{definition}

\newtheorem{example}[theorem]{Example}
\newtheorem{question}[theorem]{Question}

\newtheorem*{remark}{Remark}
\newtheorem{rem}[theorem]{Remark}
\newcommand{\C}{\mathbb C}
\newcommand{\R}{\mathbb R}
\newcommand{\Z}{\mathbb Z}
\newcommand{\Q}{\mathbb Q}
\newcommand{\g}{\mathfrak g}
\newcommand{\n}{\mathfrak n}
\newcommand{\h}{\mathfrak h}
\newcommand{\rr}{\mathfrak r}
\newcommand{\zz}{\bar{\mathfrak z}}

\newcommand{\spanR}{\operatorname{span}_\R}
\newcommand{\doi}[1]{\href{https://doi.org/#1}{doi:#1}}
\DeclareMathOperator{\Ad}{Ad}
\DeclareMathOperator{\Rea}{Re}
\DeclareMathOperator{\Ima}{Im}
\DeclareMathOperator{\Heis}{Heis}
\DeclareMathOperator{\Hom}{Hom}

\title{Plurisubharmonic functions and pseudoconcavity\\ on complex solvmanifolds}
\author{Raheel Farooki}
\address{International Institute of Science, Arts and Technology, Gujranwala, Pakistan}
\email{raheelfarooqi2012@gmail.com}
\author{Bruce Gilligan}
\address{Department of Mathematics and Statistics, University of Regina, Regina, Saskatchewan S4S 0A2, Canada}
\email{Bruce.Gilligan@uregina.ca}
\urladdr{https://orcid.org/0000-0002-9249-6538}
\thanks{Corresponding author: Bruce Gilligan, \texttt{Bruce.Gilligan@uregina.ca}.}

\hypersetup{pdftitle={Plurisubharmonic functions and pseudoconcavity on complex solvmanifolds},pdfauthor={Raheel Farooki and Bruce Gilligan}}

\begin{document}

\begin{abstract}
Let $\Gamma$ be a discrete subgroup of a simply connected complex solvable Lie group $G$, and put $X=G/\Gamma$. We study plurisubharmonic functions and pseudoconcavity in the sense of Andreotti on $X$. We consider $G=\C^k\ltimes_\rho N$ with $N$ nilpotent and the image of $\Gamma$ in $\C^k$ a lattice, under a mild condition on the real Malcev hull of $\Gamma\cap N$ that holds, for instance, when $\Gamma\cap N$ is Zariski dense in $N$. If $\Gamma$ is the semidirect product of this image and $\Gamma\cap N$, or if $N$ has step at most two, then $X$ carries a non-constant plurisubharmonic function if and only if it carries a non-constant pluriharmonic one, and this happens exactly when $0$ is a weight of $\rho$ on an explicit abelian quotient of the Lie algebra of $N$. No density condition on the Malcev hull of $\Gamma\cap N$ and no non-resonance condition is needed. When $N$ has step at most two, these conditions are also equivalent to the pseudoconcavity of $X$. We also prove a going-up theorem for pseudoconcavity along fibrations with abelian fiber over non-compact pseudoconcave bases. Heisenberg groups over rings of integers give non-compact pseudoconcave examples in which the second derived group has non-compact orbits. These examples show that a compactness hypothesis in our earlier work is necessary.
\end{abstract}

\maketitle

\section{Introduction}

Let $G$ be a connected complex Lie group and $\Gamma\subset G$ a discrete subgroup. The role of holomorphic functions in determining the structure of $X=G/\Gamma$ is well understood when $G$ is solvable. When $X$ has no non-constant holomorphic functions, the work of Barth and Otte \cite{BO69}, Akhiezer \cite{Akh84}, and Oeljeklaus \cite{Oel85} leads to a tower of fibrations of $X$ whose fibers are Cousin groups. At the other extreme, Huckleberry and Oeljeklaus \cite{HO86} characterized the holomorphically separable case. On the other hand, the role of plurisubharmonic functions is much less understood. Plurisubharmonic functions are the natural objects for the Levi problem, and they detect convexity and concavity that holomorphic functions cannot see. A Cousin group, for instance, has only constant holomorphic functions but many plurisubharmonic ones.

For nilpotent $G$ the picture is complete. Every complex nilmanifold carries a smooth plurisubharmonic exhaustion \cite[Zusatz to Prop.~2.9]{Huc10}, \cite[Thm.~8.1]{GMO13}, and hence a nilmanifold without non-constant plurisubharmonic functions is compact. For solvable $G$ this fails. A construction modeled on the Oeljeklaus--Toma manifolds \cite{OT05} gives a Cousin-group bundle over $\C^*$ that is not pseudoconvex \cite[Ex.~8.6]{GMO13}. In \cite[Ex.~8.2]{FG} we showed that a closely related quotient over an elliptic curve is non-compact and pseudoconcave, and carries no non-constant plurisubharmonic function at all. The mechanism is a unit of a number field acting with eigenvalues off the unit circle. The Main Theorem of \cite{FG} gives the opposite conclusion in a different setting: if $X$ fibers by central non-compact Cousin groups over a compact base, then $X$ carries a non-constant pluriharmonic function. When the nilradical $N$ of $G$ is abelian and acts diagonalizably, Theorem~\ref{thm:abelian} below, which goes back to a preliminary version of \cite{FSZO}, shows that $X$ is pseudoconcave if and only if it has no non-constant plurisubharmonic function, if and only if it has no non-constant pluriharmonic function, and gives an explicit criterion.

This raises three questions:
\begin{enumerate}[\rm(Q1)]
\item Which non-compact $X=G/\Gamma$ carry no non-constant plurisubharmonic function?
\item If $X$ carries a non-constant plurisubharmonic function, must it carry a non-constant pluriharmonic one?
\item Which $X$ are pseudoconcave?
\end{enumerate}
Since a space as in (Q1) has no non-constant holomorphic functions, we work throughout with this condition in mind. A pseudoconcave homogeneous manifold carries no non-constant plurisubharmonic function \cite[Prop.~4]{FSZO}, see also \cite{Huc10}, and a connected pseudoconcave manifold carries no non-constant pluriharmonic function \cite{FG}. The examples above suggest that, for solvmanifolds fibered over a compact torus by the orbits of the nilradical, the converse implications hold.

\begin{conjecture}\label{conj:main}
Let $N$ be the nilradical of $G$, and assume that $N\Gamma$ is closed and $G/N\Gamma$ is compact. Then the following are equivalent: {\rm(i)} $X$ is pseudoconcave; {\rm(ii)} every plurisubharmonic function on $X$ is constant; {\rm(iii)} every pluriharmonic function on $X$ is constant.
\end{conjecture}

For a natural class of solvmanifolds fibered by nilmanifolds over a compact torus and satisfying condition (R) below, we answer (Q1) completely and (Q2) affirmatively, for fibers of arbitrary step when $\Gamma$ splits and for fibers of step at most two in general (Theorem~\ref{thm:B}). For fibers of step at most two we also bring in pseudoconcavity and prove Conjecture~\ref{conj:main} in this setting (Theorem~\ref{thm:C}). Finally, we show how pseudoconcavity passes up along fibrations with abelian fiber over a non-compact pseudoconcave base (Theorem~\ref{thm:E}).

\subsection*{The setting}
For our first result, $G=\C^k\ltimes_\rho N$, where $N$ is a simply connected complex nilpotent Lie group and $\rho\colon\C^k\to\operatorname{Aut}(N)$ is a holomorphic action. The subgroup $\Gamma\subset G$ is discrete, with $\Gamma_N:=\Gamma\cap N$ and with discrete image $\Delta\subset\C^k$. We say that $\Gamma$ \emph{splits} if $\Gamma=\Delta\ltimes\Gamma_N$, that is, if $(\delta,1)\in\Gamma$ for every $\delta\in\Delta$. Let $R$ be the real Malcev hull of $\Gamma_N$, so that $R/\Gamma_N$ is compact. Let $M$ be the connected subgroup of $R$ with Lie algebra $\rr\cap i\rr$, the largest complex subgroup of $R$. We assume:
\begin{itemize}
\item[(R)] the real and imaginary parts of $\rr$ span $\n$, i.e.\ $\rr+i\rr=\n$.
\end{itemize}
Condition (R) implies that $M$ is normal in $N$, and that $\bar N:=N/M$ is a complex nilpotent group in which $\bar R:=R/M$ is a real form, i.e.\ $\bar\rr\cap i\bar\rr=0$ and $\bar\rr+i\bar\rr=\bar\n$ (Lemma~\ref{lem:Mideal}). Condition (R) holds when $\Gamma_N$ is Zariski dense in $N$, in particular when $\mathcal O(N/\Gamma_N)=\C$. For abelian $N$ it says that $N/\Gamma_N$ has no factor $\C$, i.e.\ that it is a product $(\C^*)^a\times C$ with $C$ a Cousin group. When $\Delta$ is a lattice, $\rho$ preserves $M$ (Section~\ref{sec:coords}) and therefore acts on $\bar N$. The \emph{weights} are then the $\C$-linear forms $\nu$ on $\C^k$ such that $e^{\nu}$ is a generalized eigencharacter of $\rho$ on $\bar\n$. We do not assume that $\rho$ is semisimple, and we do not assume any density condition on the orbits of $M$ in $R/\Gamma_N$.

\begin{thm}\label{thm:B}
In this setting:
\begin{enumerate}[\rm(a)]
\item If $\Delta$ is not a lattice in $\C^k$, then $X$ carries a non-constant pluriharmonic function.
\item Let $\Delta$ be a lattice, and suppose that $\Gamma=\Delta\ltimes\Gamma_N$, or that $N$ has step at most two. Then $X$ carries a non-constant plurisubharmonic function if and only if $0$ is a weight of $\rho$ on $\bar\n/[\bar\n,\bar\n]$. In that case it carries a non-constant pluriharmonic function.
\end{enumerate}
\end{thm}

\begin{cor}
In the setting of Theorem~\ref{thm:B}:
\begin{enumerate}[\rm(1)]
\item If $X$ carries no non-constant pluriharmonic function, then $\Delta$ is a lattice, the monodromy has real eigenvalues on $\bar\n$, and for every weight $\nu$ on $\bar\n/[\bar\n,\bar\n]$ there is $\delta\in\Delta$ with $|e^{\nu(\delta)}|\neq1$.
\item If $\Delta$ is not a lattice, or $\Gamma=\Delta\ltimes\Gamma_N$, or $N$ has step at most two, then $X$ carries a non-constant plurisubharmonic function if and only if it carries a non-constant pluriharmonic function.
\end{enumerate}
\end{cor}

The reality of the eigenvalues is a consequence of holomorphy. Since a holomorphic character of $\C^k$ is determined by its modulus on a lattice, over a compact base the eigenvalues of the monodromy on $\bar\n$ are real, though possibly negative, and irrational rotations cannot occur (Section~\ref{sec:coords}). The same argument excludes Jordan blocks: on each quotient of the lower central series of $\bar\n$ the action of $\C^k$ is automatically semisimple, and on $\bar\n$ itself whenever $\Gamma$ splits, or $N$ has step at most two and $0$ is not a weight on $\bar\n/[\bar\n,\bar\n]$ (Proposition~\ref{prop:normalform}). This rules out the most obvious source of plurisubharmonic functions that are not pluriharmonic, namely invariant quadratic forms on subspaces where the monodromy acts by rotations.

Weight-$0$ directions in $[\bar\n,\bar\n]$ do not produce plurisubharmonic functions, since the holomorphic discs of Section~\ref{sec:proofB} force every plurisubharmonic function to be constant in these directions. This is why the answer depends only on the abelianization.

\subsection*{Pseudoconcavity}
We use pseudoconcavity in the sense of Andreotti \cite{And63}; see Subsection~\ref{subsec:pc-prelim}. For fibers of step at most two we add pseudoconcavity to the equivalence of Theorem~\ref{thm:B}.

\begin{thm}\label{thm:C}
In the setting of Theorem~\ref{thm:B}, let $\Delta$ be a lattice and $N$ of step at most two. The subgroup $\Gamma$ need not split. Then the following are equivalent:
\begin{enumerate}[\rm(i)]
\item $X$ is pseudoconcave;
\item every plurisubharmonic function on $X$ is constant;
\item every pluriharmonic function on $X$ is constant;
\item {\rm(W)} $0$ is not a weight of $\rho$ on $\bar\n/[\bar\n,\bar\n]$.
\end{enumerate}
\end{thm}

The equivalence of (ii)--(iv) is Theorem~\ref{thm:B}. The new implication (W)$\Rightarrow$(i) is proved with a single invariant exhaustion whose sublevel sets have a negative Levi direction at every boundary point. Two mechanisms produce these directions: the coupling between the base and the fiber directions of non-zero weight, as in Theorem~\ref{thm:abelian}, and a Levi-form version of the holomorphic discs used for Theorem~\ref{thm:B}. No condition on the weights beyond (W) is needed. In the first mechanism the base moves along a vector $a$ with $\nu(a)\neq0$ for all non-zero weights, and the values $\nu(a)$ need not be real. Brackets of fiber directions then produce cross terms in the central coordinates. Those in the central coordinates of weight $0$ cancel, because they only involve pairs of opposite weights. The others are of higher order, and they are absorbed by giving the central terms of non-zero weight a small coefficient in the exhaustion. For abelian $N$, Theorem~\ref{thm:C} is contained in Theorem~\ref{thm:abelian}.

\subsection*{Going up}
Theorems~\ref{thm:B} and~\ref{thm:C} concern fibrations over a compact torus. An inductive approach along towers of equivariant fibrations with abelian fiber (Section~\ref{sec:open}) needs pseudoconcavity passed from a base to a total space whose fibers are not compact. Going up through compact fibers is easy (Proposition~\ref{prop:going-up}). For abelian fibers over a non-compact base we prove the following. Let $G=B\ltimes H$, where $B$ is a connected complex Lie group, $H\cong\C^n$ is abelian and $\Ad(B)|_\h$ is diagonalizable, and let $\Gamma=\Gamma_B\ltimes\Gamma_H$ with $\Gamma_B\subset B$ and $\Gamma_H\subset H$ discrete. Put $Y=B/\Gamma_B$, $W=\spanR\Gamma_H$, and $V=W\cap iW$.

\begin{thm}\label{thm:E}
\begin{enumerate}[\rm(a)]
\item If every pluriharmonic function on $X$ is constant, for instance if $X$ is pseudoconcave, then $W+iW=\h$, and no weight of $\Ad(B)$ on $\h/V$ is trivial.
\item Conversely, suppose that these two conditions hold and that $Y$ is pseudoconcave through a relatively compact sublevel set $\{\varrho_Y<R\}$ of a smooth function $\varrho_Y$ with $d\varrho_Y\neq0$ and a negative Levi direction at each boundary point. Then $X$ is pseudoconcave.
\end{enumerate}
\end{thm}

For compact $Y$ this contains the split case of Theorem~\ref{thm:abelian}. The base need not be abelian, and $\Gamma_B$ need not be a lattice. The fiber exhaustion is twisted by a small power of $e^{\varrho_Y}$, so that no transversality between the fiber weights and the boundary of the base is needed. We do not know of an example where Theorem~\ref{thm:E} is actually needed. Over compact bases the total space is covered by Theorem~\ref{thm:abelian} together with going up through compact fibers (Corollary~\ref{cor:ne-compact}), and we expect the same over the bases of Theorems~\ref{thm:abelian} and~\ref{thm:C} (Remark~\ref{rem:scope}). The theorem is nevertheless of structural interest, since $X$ fibers both over $Y$ and over a manifold of abelian type, compatibly over a compact torus (Proposition~\ref{prop:torus}).

\subsection*{Examples}
Number fields provide many examples.

\begin{thm}\label{thm:D}
Let $K$ be a number field with $r_1\ge1$ real and $r_2\ge1$ complex places, $n=r_1+r_2$, and $\iota\colon\mathcal O_K\to\C^n$ the map given by the real embeddings and one embedding from each complex pair. Let $\Delta\subset\C^k$ be a lattice and $\varepsilon,\eta\colon\Delta\to\mathcal O_K^*$ homomorphisms, and suppose there are $\C$-linear forms $\alpha_i,\beta_i$ on $\C^k$ with $e^{\alpha_i(\delta)}=\iota_i(\varepsilon(\delta))$ and $e^{\beta_i(\delta)}=\iota_i(\eta(\delta))$ for $\delta\in\Delta$; these forms are then unique. Let $\C^k$ act on $N=\Heis(\C^n)$ by $\rho(t)(x,y,z)=(e^{\alpha(t)}x,\,e^{\beta(t)}y,\,e^{\alpha(t)+\beta(t)}z)$, componentwise, and put
\[
X=\bigl(\C^k\ltimes_\rho N\bigr)\big/\bigl(\Delta\ltimes\iota(\Heis(\mathcal O_K))\bigr).
\]
Then $X$ is non-compact, and it carries no non-constant plurisubharmonic function if and only if $\varepsilon$ and $\eta$ are both non-trivial. Moreover:
\begin{enumerate}[\rm(1)]
\item if $\varepsilon$ and $\eta$ are non-trivial, then $G'=N$ and $G''=Z(N)$; thus $G$ has derived length $3$, and the orbits of $G''$ in $X$ are non-compact Cousin groups; in particular, $G$ is not metabelian, and, unlike in Remark~\ref{rem:abelian-compact}(2), this does not come from a compact factor;
\item if $\varepsilon$ is non-trivial and $\eta=\varepsilon^{-1}$, then $Z(N)$ is central in $G$ and has closed non-compact Cousin orbits, yet $X$ has no non-constant plurisubharmonic function;
\item if $\varepsilon$ and $\eta$ are non-trivial, then $X$ is pseudoconcave.
\end{enumerate}
\end{thm}

Theorem~\ref{thm:D} shows that the assumption of compactness of the base in the Main Theorem of \cite{FG} cannot be dropped. In part~(2), the subgroup $H=Z(N)$ satisfies every other hypothesis of that theorem, but the base $G/H\Gamma$ is not compact, and $X$ carries no non-constant pluriharmonic function. By part~(3), the space $X$ of part~(2) is a non-compact pseudoconcave manifold fibered by central non-compact Cousin groups over a non-compact base.

\subsection*{The method}
The proof of Theorem~\ref{thm:B} has three steps.

First, a plurisubharmonic function on $X$ may be replaced by its maximum over the right translates by the real Malcev hull $R$. This maximum is again plurisubharmonic and is invariant under $R$, and it is constant only if the original function is (Lemma~\ref{lem:R-average}). It therefore suffices to treat $R$-invariant functions, which factor through a \emph{coset coordinate} $Y\in\bar\rr$: every $g\in\bar N$ is uniquely $\exp(iY)\,r$ with $r\in R/M$. If the orbits of $M$ are dense in $R/\Gamma_N$, every plurisubharmonic function is $R$-invariant already, by Liouville's theorem and upper semicontinuity, but we do not need this. When $\Gamma$ splits, the monodromy acts on $Y$ by Lie algebra automorphisms with real eigenvalues. In step at most two, after conjugating $\Gamma$ by an element of $N$, the same holds up to translations in the central directions of weight $0$ (Proposition~\ref{prop:normalform}).

Second, we construct entire curves
\[
s\longmapsto\Bigl(t_0+as,\ \exp\bigl(i\,d\rho(-as)Y_0\bigr)\,r_0\Bigr).
\]
Along these curves the coset coordinate of weight $\nu$ is
\[
\Rea\bigl(E_\nu(s)\bigr)\,y_\nu\;+\;\tfrac12\sum_{\lambda<\mu,\ \lambda+\mu=\nu}\Ima\bigl(\overline{E_\lambda(s)}\,E_\mu(s)\bigr)\,[y_\lambda,y_\mu],\qquad E_\nu(s)=e^{-\nu(a)s}.
\]
The bracket terms are not pluriharmonic. But since weights add, $|\overline{E_\lambda}E_\mu|=|E_{\lambda+\mu}|=|E_\nu|$. In higher step there are also iterated brackets, with coefficients of modulus at most $|E_{\lambda_1}\cdots E_{\lambda_d}|=|E_{\lambda_1+\dots+\lambda_d}|$. Thus the bracket terms, like the leading term $\Rea(E_\nu)\,y_\nu$, are bounded by a constant multiple of $|E_\nu(s)|=e^{-\Rea\nu(as)}$. In the invariant exhaustion of Section~\ref{sec:proofB}, the norm of this component is weighted by $e^{\Rea\nu(t)}$, with $t=t_0+as$. Since $e^{\Rea\nu(t_0+as)}=e^{\Rea\nu(t_0)}\,|E_\nu(s)|^{-1}$, the growth of the weight is canceled by the decay of the component, and their product is bounded independently of $s$. The exhaustion therefore stays bounded along the curves, and Liouville's theorem makes every plurisubharmonic function constant on them. Choosing $a$ suitably, the curves connect every point to the set where the components of non-zero weight vanish.

Third, on that set we use holomorphic discs $s\mapsto\exp\bigl(s(iU+V)\bigr)\exp(iw_0)\,r_0$, with $U,V$ of opposite weights. Along these the coset coordinate equals $\sigma U+\tau V+w_0-\frac12|s|^2[U,V]$, where $s=\sigma+i\tau$. Subharmonicity forces every point to be a minimum in the direction $[U,V]$. These directions span the weight-$0$ part of $[\bar\rr,\bar\rr]$. Hence the function is constant. In higher step the disc formula holds only modulo the next term of the lower central series, and a downward induction along that series completes the argument.

For Theorem~\ref{thm:C} the same exhaustion, with the central weight-$0$ term scaled by a large constant, has pseudoconcave sublevel sets. Where some coordinate of non-zero weight is non-zero, a complex direction that moves the base along $a$ and each fiber coordinate of weight $\nu$ in proportion to $\nu(a)$ gives a negative Levi direction, as in Theorem~\ref{thm:abelian}. The central terms of non-zero weight are scaled by a small constant, which absorbs the cross terms produced by the brackets. Where all such coordinates vanish, the Levi form of the coset coordinate, $-\frac12[\Ima h,\Rea h]$ in the abelianized directions, plays the role of the discs above.

\subsection*{Relation to earlier work}
\begin{itemize}
\item For abelian $N$, Theorem~\ref{thm:B} is a criterion in terms of linear forms fixed by the monodromy. This makes precise the mechanism behind \cite[Ex.~8.2]{FG}. In this case Theorem~\ref{thm:abelian} also gives pseudoconcavity, and covers the three-dimensional example over $\Q(\sqrt2)$ of \cite[Prop.~6]{FSZO}, for which $M$ is trivial. By \cite[Prop.~7]{FSZO}, three is the lowest dimension in which a non-compact pseudoconcave complex solvmanifold occurs. An elliptic-curve bundle over this example with Heisenberg nilradical is given in Example~\ref{ex:heis-elliptic}. A similar mechanism occurs for bundles over $\C^*$ whose fiber is a bounded Reinhardt domain in $(\C^*)^2$ and whose monodromy is given by a hyperbolic matrix in $GL(2,\Z)$: such bundles need not carry a plurisubharmonic exhaustion \cite{CL85,PZ04}. For the real Lie group underlying $\C\ltimes_\rho\C^2$ with $\rho(w)=\operatorname{diag}(e^w,e^{-w})$, which has lattices, there is a different left-invariant complex structure for which the group is not Stein \cite{Kan26}.
\item Loeb's criterion \cite{Loe85} and \cite[Ex.~8.6]{GMO13} concern pseudoconvexity. Our results concern the existence of plurisubharmonic functions and pseudoconcavity, which are different questions.
\item The compact Oeljeklaus--Toma manifolds \cite{OT05} are quotients of a real, not complex, solvable group. The spaces of Theorem~\ref{thm:D} are non-compact complex homogeneous analogues of them.
\end{itemize}

\subsection*{Organization}
Section~\ref{sec:prelim} collects preliminaries on Cousin groups, Malcev hulls, and pseudoconcavity, and proves the criterion for abelian nilradical (Theorem~\ref{thm:abelian}). Section~\ref{sec:coords} introduces the averaging over the Malcev hull, coset coordinates, and the normal form of the monodromy. Section~\ref{sec:proofB} proves Theorem~\ref{thm:B}, and Section~\ref{sec:pc} proves Theorem~\ref{thm:C}. Section~\ref{sec:going-up} proves Theorem~\ref{thm:E}, and Section~\ref{sec:new} discusses the scope of that theorem. Section~\ref{sec:examples} treats the examples and proves Theorem~\ref{thm:D}. Section~\ref{sec:open} discusses open problems.

\section{Preliminaries}\label{sec:prelim}

\subsection{Conventions}
A function $u$ on a connected complex manifold is \emph{plurisubharmonic} (psh) if it is upper semicontinuous with values in $[-\infty,\infty)$, its restriction to every holomorphic disc is subharmonic or $\equiv-\infty$, and $u\not\equiv-\infty$. We use three elementary facts:
\begin{enumerate}[\rm(i)]
\item if $u$ is psh on $X$ and $\psi\colon\C\to X$ is holomorphic, then $u\circ\psi$ is subharmonic or $\equiv-\infty$; if it is bounded above, it is constant (Liouville);
\item a psh function on $\C^d$ that is bounded above is constant;
\item if $v$ is subharmonic or $\equiv-\infty$ on $\C$ and depends only on $|s|$, then $v(0)\le v(s)$ for all $s$ (sub-mean value property).
\end{enumerate}
For a group $G$ we write $G'=[G,G]$, $Z(G)$ for the center, $C_G(S)$ for the centralizer of a subset $S$, and $G^\circ$ for the identity component. All Lie groups are second countable.

\subsection{Cousin groups}
A \emph{Cousin group} is a connected complex abelian Lie group with only constant holomorphic functions \cite{AK01}. Every such group is $\C^n/\Lambda$ with $\Lambda$ discrete. Put $W=\operatorname{span}_\R\Lambda$, so that $\Lambda$ is a lattice in $W$.

\begin{lemma}\label{lem:cousin}
Let $\Lambda\subset\C^n$ be discrete, $W=\operatorname{span}_\R\Lambda$, and $M=W\cap iW$. Then $\C^n/\Lambda$ is a Cousin group if and only if $W+iW=\C^n$ and $M$ is dense in the torus $W/\Lambda$.
\end{lemma}

\begin{proof}
If $W+iW\neq\C^n$, a non-zero $\C$-linear form vanishing on $W$ gives a non-constant holomorphic function. Assume $W+iW=\C^n$. If $\ell$ is $\C$-linear, non-zero, with $\ell(\Lambda)\subset\Z$, then $\ell$ is real on $W$. For $w\in M$, both $\ell(w)$ and $\ell(iw)=i\ell(w)$ are real, which forces $\ell(w)=0$. Thus $\ell|_W$ is a non-trivial character of $W/\Lambda$ trivial on $M$, and $M$ is not dense. Conversely, if $M$ is not dense, there is a non-zero real form $\mu$ on $W$ with $\mu(\Lambda)\subset\Z$ and $\mu(M)=0$. Write $W=M\oplus W_1$; then $\C^n=M\oplus W_1\oplus iW_1$. The $\C$-linear form $\ell$ that vanishes on $M$ and equals $\mu$ on $W_1$ satisfies $\ell|_W=\mu$. Therefore $e^{2\pi i\ell}$ is a non-constant holomorphic function on $\C^n/\Lambda$. Finally, holomorphic functions on $\C^n/\Lambda$ are constant if and only if no such $\ell$ exists, by Fourier expansion along the compact torus $W/\Lambda$ and Liouville's theorem in the directions of $M$ \cite[Ch.~1]{AK01}.
\end{proof}

\subsection{Malcev hulls and the subgroup \texorpdfstring{$M$}{M}}
Let $N$ be a simply connected complex nilpotent Lie group, and $\Gamma_N\subset N$ a discrete subgroup. Then $\Gamma_N$ is finitely generated, and there is a unique connected closed real subgroup $R\subset N$ containing $\Gamma_N$ with $R/\Gamma_N$ compact, the \emph{real Malcev hull} of $\Gamma_N$ \cite{Mal49}, \cite[Ch.~II]{Rag72}. By uniqueness, every automorphism of $N$ preserving $\Gamma_N$ preserves $R$. Let $\mathfrak m=\rr\cap i\rr$, and let $M\subset R$ be the corresponding connected subgroup, the largest complex subgroup of $R$.

\begin{lemma}\label{lem:Mideal}
\begin{enumerate}[\rm(1)]
\item The subspace $\mathfrak m$ is an ideal of $\rr$, and $\rr+i\rr$ is a complex subalgebra of $\n$.
\item If $\Gamma_N$ is Zariski dense in $N$, then $\rr+i\rr=\n$, i.e.\ {\rm(R)} holds.
\item If {\rm(R)} holds, then $\mathfrak m$ is an ideal of $\n$, $M$ is closed and normal in $N$, and $\bar N:=N/M$ is a simply connected complex nilpotent group in which $\bar R:=R/M$ is a real form: $\bar\rr\cap i\bar\rr=0$ and $\bar\rr+i\bar\rr=\bar\n$.
\item Every holomorphic automorphism of $N$ preserving $\Gamma_N$ preserves $R$, $M$, and $\bar R$.
\end{enumerate}
\end{lemma}

\begin{proof}
(1) For $X\in\rr$ and $Y=iY'\in\mathfrak m$ with $Y'\in\rr$, the bracket $[X,Y]$ lies in $\rr$ and equals $i[X,Y']\in i\rr$. The second claim is clear. (2) Via $\exp$, the group $N$ is a unipotent algebraic group. The connected subgroup with Lie algebra $\rr+i\rr$ is algebraic and contains $\Gamma_N$. (3) For $X\in\rr$ and $Y\in\mathfrak m$ we have $[iX,Y]=i[X,Y]\in i\mathfrak m=\mathfrak m$. Connected subgroups of simply connected nilpotent groups are closed and simply connected. The last statement follows from $\mathfrak m=\rr\cap i\rr$ and $\rr+i\rr=\n$. (4) Uniqueness of $R$, and $M$ is defined from $R$.
\end{proof}

We note in passing that for abelian $N=\C^n$ we have $R=W$ and $M=W\cap iW$. By Lemma~\ref{lem:cousin}, condition (R), together with density of the orbits of $M$ in $R/\Gamma_N$, says that $\C^n/\Gamma_N$ is a Cousin group. We will not need the density condition.

\subsection{Pseudoconcavity}\label{subsec:pc-prelim}
We use the definition of Andreotti \cite{And63}, as in \cite{FG} and \cite{FSZO}. For an open set $U$ in a complex manifold and $E\subset U$, put $\widehat E_U=\{p\in U:|f(p)|\le\sup_E|f|\ \text{for all }f\in\mathcal O(U)\}$. A non-empty, relatively compact open set $Z$ in a complex manifold $X$ is \emph{pseudoconcave in $X$} if every $p\in\partial Z$ has a fundamental system of open neighbourhoods $U$ for which $p$ is an interior point of $\widehat{(U\cap Z)}_U$. A connected complex manifold is \emph{pseudoconcave} if it contains such a set $Z$. Compact connected manifolds are pseudoconcave. We use the following facts.
\begin{enumerate}[\rm(P1)]
\item A connected homogeneous pseudoconcave manifold carries no non-constant plurisubharmonic function \cite[Prop.~4]{FSZO}, see also \cite{Huc10}. A connected pseudoconcave manifold carries no non-constant pluriharmonic function \cite{FG}, see also \cite[Prop.~3]{FSZO}.
\item If $\pi\colon X\to Y$ is an open holomorphic surjection of connected complex manifolds and $X$ is pseudoconcave, then $Y$ is pseudoconcave \cite[Thm.~1]{FSZO}.
\item If $\pi\colon X\to Y$ is a proper surjective holomorphic submersion, $X$ is connected, and $Y$ is pseudoconcave, then $X$ is pseudoconcave (Proposition~\ref{prop:going-up} below). In particular, if $H\subset G$ is a closed complex subgroup normalized by $\Gamma$ with $H\Gamma$ closed and $H/(H\cap\Gamma)$ compact, then $G/\Gamma$ and $G/H\Gamma$ are pseudoconcave simultaneously (Corollary~\ref{cor:going-up}).
\end{enumerate}
A smooth real function $\varrho$ has a \emph{negative Levi direction} at $p$ if there is a tangent vector $h$ with $\partial\varrho_p(h)=0$ and Levi form $\mathcal L_\varrho(p;h)<0$. If $Z=\{\varrho<R\}$ is relatively compact, $d\varrho\ne0$ on $\partial Z$, and $\varrho$ has a negative Levi direction at every point of $\partial Z$, then $Z$ is pseudoconcave in $X$. This is the case $m=1$ of the following lemma, which we also need at corners.

\begin{lemma}[Discs at smooth points and at corners]\label{lem:discs}
Let $p$ be a point of a complex manifold, and let $\varrho_1,\dots,\varrho_m$ ($m\in\{1,2\}$) be smooth real functions near $p$ with $\varrho_j(p)=R_j$, such that $\partial\varrho_1(p),\dots,\partial\varrho_m(p)$ are linearly independent over $\C$. Suppose there is a vector $h$ with $\partial\varrho_j(p)(h)=0$ and $\mathcal L_{\varrho_j}(p;h)<0$ for all $j$. Put $Z=\bigcap_j\{\varrho_j<R_j\}$. Then for every neighbourhood $U$ of $p$, the point $p$ is an interior point of $\widehat{(U\cap Z)}_U$.
\end{lemma}

\begin{proof}
Work in local coordinates centered at $p$, and write $\varrho_{j,il}=\partial^2\varrho_j/\partial z_i\partial z_l$. By linear independence there is $v$ with $2\,\partial\varrho_j(p)(v)=-\sum_{i,l}\varrho_{j,il}(p)h_ih_l$ for all $j$. For $q$ near $p$ put $\psi_q(\zeta)=q+h\zeta+v\zeta^2$. Taylor's formula at $q$ gives
\[
\varrho_j(\psi_q(\zeta))=\varrho_j(q)+2\Rea\bigl(\partial\varrho_{j,q}(h)\zeta\bigr)+\Rea\bigl(c_j(q)\zeta^2\bigr)+\mathcal L_{\varrho_j}(q;h)|\zeta|^2+E_j(q,\zeta),
\]
with $c_j(q)=2\,\partial\varrho_{j,q}(v)+\sum_{i,l}\varrho_{j,il}(q)h_ih_l$ and $|E_j(q,\zeta)|\le C|\zeta|^3$ for $q$ near $p$ and $|\zeta|\le1$. Since $\partial\varrho_{j,p}(h)=0$ and $c_j(p)=0$, we may also assume $|\partial\varrho_{j,q}(h)|+|c_j(q)|\le C|q-p|$. Put $\epsilon=-\frac12\max_j\mathcal L_{\varrho_j}(p;h)>0$; near $p$ we have $\mathcal L_{\varrho_j}(q;h)\le-\epsilon$ for all $j$. Let $U$ be a neighbourhood of $p$. Choose $0<r\le1$ with $Cr\le\epsilon/4$, and then $0<\eta\le r$ so small that $\psi_q(\{|\zeta|\le r\})\subset U$, $3C\eta\le\epsilon r/4$, and $|\varrho_j(q)-R_j|<\epsilon r^2/4$ whenever $|q-p|<\eta$. For such $q$, all $j$, and $|\zeta|=r$,
\[
\varrho_j(\psi_q(\zeta))\le\varrho_j(q)+3C|q-p|\,r-\epsilon r^2+Cr^3<R_j+\tfrac{\epsilon r^2}4+\tfrac{\epsilon r^2}4-\epsilon r^2+\tfrac{\epsilon r^2}4<R_j .
\]
Thus the boundary circle of $\psi_q$ lies in $U\cap Z$, and the maximum principle on the disc gives $|f(q)|\le\sup_{U\cap Z}|f|$ for every $f\in\mathcal O(U)$. Hence the ball $\{|q-p|<\eta\}$ lies in $\widehat{(U\cap Z)}_U$.
\end{proof}

In the situation of the lemma with $m=1$ at every boundary point of a relatively compact $Z=\{\varrho<R\}$, the set $Z$ is pseudoconcave in $X$.

\subsection{Going up through compact fibers}\label{subsec:going-up-compact}

\begin{proposition}\label{prop:going-up}
Let $\pi\colon X\to Y$ be a proper surjective holomorphic submersion between complex manifolds, and let $Z'\subset Y$ be pseudoconcave in $Y$. Then $Z=\pi^{-1}(Z')$ is pseudoconcave in $X$. If moreover $Z'=\{\varrho<R\}$ with $d\varrho\neq0$ on $\partial Z'$ and a negative Levi direction at every point of $\partial Z'$, then $Z=\{\varrho\circ\pi<R\}$ has the same properties. In particular, if $X$ is connected and $Y$ is pseudoconcave, then $X$ is pseudoconcave.
\end{proposition}

\begin{proof}
Since $\pi$ is proper, $\pi^{-1}(\overline{Z'})$ is a compact set containing $Z$. Hence $Z$ is relatively compact; it is non-empty because $\pi$ is surjective. Since $\pi$ is continuous and open, $\pi^{-1}(\overline{Z'})=\overline{\pi^{-1}(Z')}$, hence $\partial Z=\pi^{-1}(\partial Z')$. Let $x\in\partial Z$ and $y=\pi(x)$. Because $\pi$ is a submersion, there are holomorphic coordinates in which a neighbourhood of $x$ is $U_0\times V_0$, with $U_0$ a coordinate neighbourhood of $y$, $V_0$ a ball, $x=(y,0)$, and $\pi(u,v)=u$. For open $U'\subset U_0$ and $V\subset V_0$ we then have $Z\cap(U'\times V)=(Z'\cap U')\times V$.

Let $\{U'\}$ be a fundamental system of neighbourhoods of $y$ as in the definition, with $U'\subset U_0$. The sets $U'\times V$, with $V\subset V_0$ a ball centered at $0$, form a fundamental system of neighbourhoods of $x$. Let $f\in\mathcal O(U'\times V)$, $u\in\widehat{(U'\cap Z')}_{U'}$, and $v\in V$. Since $f(\cdot,v)\in\mathcal O(U')$,
\[
|f(u,v)|\le\sup_{u'\in U'\cap Z'}|f(u',v)|\le\sup_{Z\cap(U'\times V)}|f| .
\]
Hence $\widehat{(U'\cap Z')}_{U'}\times V\subset\widehat{(Z\cap(U'\times V))}_{U'\times V}$, and $x=(y,0)$ is an interior point of the right-hand side.

For the second statement, $d(\varrho\circ\pi)=d\varrho\circ d\pi\neq0$ on $\partial Z$, since $d\pi$ is surjective. Given $x\in\partial Z$, let $\xi\in T_{\pi(x)}Y$ be a negative Levi direction of $\varrho$ at $\pi(x)$, and choose a lift $\tilde\xi\in T_xX$ with $d\pi_x(\tilde\xi)=\xi$. Since $\pi$ is holomorphic, $\partial(\varrho\circ\pi)_x(\tilde\xi)=\partial\varrho_{\pi(x)}(\xi)=0$ and $\mathcal L_{\varrho\circ\pi}(x;\tilde\xi)=\mathcal L_\varrho(\pi(x);\xi)<0$.
\end{proof}

The properness assumption cannot be dropped. For an elliptic curve $E$, the projection $\C\times E\to E$ is a surjective submersion onto a compact manifold, but $\C\times E$ carries the non-constant pluriharmonic function $\Rea z$.

\begin{corollary}\label{cor:going-up}
Let $G$ be a connected complex Lie group, $\Gamma\subset G$ discrete, and $H\subset G$ a closed complex subgroup normalized by $\Gamma$, with $H\Gamma$ closed and $H/(H\cap\Gamma)$ compact. Then $G/\Gamma$ is pseudoconcave if and only if $G/H\Gamma$ is pseudoconcave.
\end{corollary}

\begin{proof}
Since $\Gamma$ normalizes $H$, $H\Gamma$ is a closed subgroup of $G$, and $G/\Gamma\to G/H\Gamma$ is a holomorphic fiber bundle with fiber $H\Gamma/\Gamma\cong H/(H\cap\Gamma)$, which is compact. It is therefore a proper surjective holomorphic submersion. Apply Proposition~\ref{prop:going-up} in one direction and (P2) in the other.
\end{proof}

\begin{example}[An elliptic-curve bundle with Heisenberg nilradical]\label{ex:heis-elliptic}
Let $K=\Q(\sqrt2)$ with real embeddings $\sigma_1,\sigma_2$, $\varepsilon=3+2\sqrt2$, $c=\log\varepsilon$, and $\Delta=\Z+\Z\frac{2\pi i}{c}$, and let $X_0=(\C\ltimes\C^2)/(\Delta\ltimes\Lambda)$, with $t$ acting by $\operatorname{diag}(e^{ct},e^{-ct})$ and $\Lambda=\{(\sigma_1(a),\sigma_2(a)):a\in\mathcal O_K\}$, be the non-compact pseudoconcave threefold of \cite[Prop.~6]{FSZO}. Let $N=\Heis_3(\C)$ with the product
\[
(x,y,z)(x',y',z')=\bigl(x+x',\,y+y',\,z+z'+\tfrac12(xy'-yx')\bigr),
\]
let $t\in\C$ act by $\rho(t)(x,y,z)=(e^{ct}x,e^{-ct}y,z)$, and put $G=\C\ltimes_\rho N$, $L=\sqrt2\,\Z+i\Z\subset\C$,
\[
\Gamma_N=\{(\sigma_1(a),\sigma_2(a),z):a\in\mathcal O_K,\ z\in L\},\qquad \Gamma=\Delta\ltimes\Gamma_N .
\]
For $a=m+n\sqrt2$ and $b=m'+n'\sqrt2$ in $\mathcal O_K$ we have $\frac12\bigl(\sigma_1(a)\sigma_2(b)-\sigma_2(a)\sigma_1(b)\bigr)=\sqrt2\,(nm'-mn')\in L$. It follows that $\Gamma_N$ is a discrete subgroup of $N$. Since $\rho(1)$ multiplies $a$ by $\varepsilon$ and $\rho(\frac{2\pi i}c)=1$, $\rho(\Delta)$ preserves $\Gamma_N$, and $\Gamma$ is a discrete subgroup of $G$. Since the nilradical $N$ of $G$ is not abelian, Theorem~\ref{thm:abelian} does not apply.

The center $H=\{(0,0,z)\}$ of $N$ is central in $G$, and $H\cap\Gamma=\{(0,0,z):z\in L\}$. The image of $\Gamma$ in $G/H\cong\C\ltimes\C^2$ is the discrete group $\Delta\ltimes\Lambda$. Consequently $H\Gamma$ is closed, $G/H\Gamma=X_0$, and the fiber $H/(H\cap\Gamma)=\C/L$ is an elliptic curve. By Corollary~\ref{cor:going-up}, $X=G/\Gamma$ is pseudoconcave. It is non-compact because $X_0$ is, and by (P1) it carries no non-constant plurisubharmonic function. Theorem~\ref{thm:C} also applies: here $\rr=\R^2\oplus\C z$ gives (R), $\mathfrak m$ is the center of $\n$, and $\bar\n=\n/\mathfrak m$ has the weights $\pm c$, which gives (W).
\end{example}

\subsection{Abelian nilradical}\label{subsec:abelian}
Let $G=\C^k\ltimes_\rho N$ with $N\cong\C^n$ abelian and $\rho\colon\C^k\to GL(N)$ holomorphic with $\rho(\C^k)$ diagonalizable, so that $\rho(t)$ acts on the weight space $N_\lambda$ by $e^{\lambda(t)}$, for finitely many $\C$-linear forms $\lambda$. Let $\Gamma\subset G$ be discrete, with image $\Delta\subset\C^k$ a lattice; we do not assume that $\Gamma$ splits. Put $\Gamma_N=\Gamma\cap N$, $W=\spanR\Gamma_N$, so that $\Gamma_N$ is a lattice in $W$, and $V=W\cap iW$. For $\gamma=(\delta,\mu)\in\Gamma$, $\Ad(\gamma)|_N=\rho(\delta)$ preserves $\Gamma_N$, hence $W$, and induces a real linear map $L(\delta)$ of $N/W$. Consider the conditions
\begin{itemize}
\item[(A1)] $W+iW=N$;
\item[(A2)] every eigencharacter $\chi$ of $L(\Delta)$ on $(N/W)\otimes_\R\C$ satisfies $|\chi|\not\equiv1$ on $\Delta$.
\end{itemize}
Given (A1), condition (A2) says that no weight of $\rho$ on $N/V$ is zero (see the proof below).

\begin{theorem}\label{thm:abelian}
In this setting the following are equivalent:
\begin{enumerate}[\rm(i)]
\item $X=G/\Gamma$ is pseudoconcave;
\item every psh function on $X$ is constant;
\item every pluriharmonic function on $X$ is constant;
\item {\rm(A1)} and {\rm(A2)} hold.
\end{enumerate}
If $W=N$, then {\rm(iv)} holds and $X$ is compact. If {\rm(iv)} holds, $X$ is pseudoconcave through a set $\{\varrho<R\}$ with $d\varrho\neq0$ and a negative Levi direction at every boundary point.
\end{theorem}

This criterion was proved in a preliminary version of \cite{FSZO}, but it is not included in the current version; we therefore give the proof here. We use Lemma~\ref{lem:realweights} of Section~\ref{sec:coords}, whose proof is independent of this section. By Lemma~\ref{lem:realweights}(1), distinct weights have distinct restrictions to $\Delta$. Hence the joint eigenspaces of $\rho(\Delta)$ are the weight spaces, and every $\rho(\Delta)$-invariant subspace of $N$ is $\rho(\C^k)$-invariant.

\begin{proof}
(i)$\Rightarrow$(ii) is (P1), and (ii)$\Rightarrow$(iii) is trivial. We use the coordinates $(t,F)$ of \eqref{eq:rightmult}, in which right multiplication by $\gamma=(\delta,\mu)$ is $(t,F)\mapsto(t+\delta,\rho(\delta)^{-1}(F+\mu))$.

\emph{(iii)$\Rightarrow$(A1).} Suppose $U:=W+iW\neq N$. Then $U$ is $\rho(\Delta)$-invariant, hence $\rho(\C^k)$-invariant. Pick a weight $\lambda$ and a non-zero $\C$-linear $\theta\colon N\to\C$ with $\theta|_U=0$ and $\theta\circ\rho(t)=e^{\lambda(t)}\theta$. Since $\theta(\Gamma_N)=0$, the function $\theta(F)$ transforms under $\gamma$ by the affine map $x\mapsto e^{-\lambda(\delta)}(x+\theta(\mu))$, which depends only on $\delta$ and defines an action of the abelian group $\Delta$. If $\lambda\neq0$, pick $\delta_0$ with $e^{\lambda(\delta_0)}\neq1$. Its unique fixed point $x_0$ is fixed by the whole commuting family, and $e^{\lambda(t)}(\theta(F)-x_0)$ is a non-constant $\Gamma$-invariant holomorphic function. If $\lambda=0$, then $\theta(F)$ shifts by a homomorphism $h\colon\Delta\to\C$. Let $\ell\colon\C^k\to\R$ be the $\R$-linear extension of $\Rea h$. Then $\Rea\theta(F)-\ell(t)$ is a non-constant invariant pluriharmonic function.

\emph{Characters and weights.} Assume (A1). The complex subspace $V$ is $\rho(\Delta)$-invariant, hence $\rho(\C^k)$-invariant. Multiplication by $i$ induces a $\Delta$-equivariant real isomorphism $W/V\to N/W$: it is injective because $w\in W$ and $iw\in W$ force $w\in V$, and surjective by (A1). Thus $W/V$ is a real form of the complex $\rho(\C^k)$-module $N/V$, and $(N/W)\otimes_\R\C\cong(W/V)\otimes_\R\C\cong N/V$ as $\Delta$-modules. Hence $L(\Delta)$ is a commuting family of semisimple maps, and each of its eigencharacters is $\chi=e^{\lambda}|_\Delta$ for a weight $\lambda$ of $\rho$ on $N/V$, unique by Lemma~\ref{lem:realweights}(1). By the same lemma, $|\chi|\equiv1$ on $\Delta$ if and only if $\lambda=0$. This gives the reformulation of (A2).

\emph{(iii)$\Rightarrow$(A2).} Assume (A1) and suppose $|\chi|\equiv1$ on $\Delta$ for some eigencharacter $\chi$. Then $\chi\equiv1$, and there is a non-zero real linear form $\eta\colon N/W\to\R$ with $\eta\circ L(\delta)=\eta$ for all $\delta$. Let $P\colon N\to N/W$ be the projection. Then $\eta(P(F))$ shifts under $\gamma$ by the homomorphism $\delta\mapsto\eta(P\mu)$, and as before $\eta(P(F))-\ell(t)$ is a non-constant invariant function. It is pluriharmonic, because $\eta\circ P$ is the real part of a $\C$-linear form on $N$ (see the coordinates below).

\emph{(iv)$\Rightarrow$(i).} If $W=N$, then $\Gamma_N$ is a lattice in $N$, $\Delta$ is a lattice in $\C^k$, and $X$ is compact, hence pseudoconcave. From now on assume $W\neq N$.

\emph{Coordinates.} By (A1) we can write $N=V\oplus N''$ with a complex complement $N''$ chosen so that $W=V\oplus W''$, where $W''$ is a real form of $N''$. With $F=(F',F'')$, the projection $P$ is $y:=\Ima F''$, and in the holomorphic coordinates $z''=-iF''$ we have $y=\Rea z''$. The action of $\gamma$ on $y$ is $y\mapsto L(\delta)^{-1}(y+P\mu)$.

\emph{Linearizing the action.} By (A2) and Lemma~\ref{lem:realweights}(4), some $\delta_0$ has no eigenvalue $1$ on $N/W$. Its affine action on $y$ has a unique fixed point $y_0$, which is fixed by the whole commuting family of affine maps. After replacing $y$ by $y-y_0$ the action is linear: $y\mapsto L(\delta)^{-1}y$.

\emph{The exhaustion.} Choose a basis $\eta_1,\dots,\eta_r$ of $\Hom_\R(N/W,\C)$, closed under complex conjugation, with $\eta_k\circ L(\delta)^{-1}=\chi_k(\delta)^{-1}\eta_k$, and let $\lambda_k$ be the weight with $\chi_k=e^{\lambda_k}|_\Delta$. By (A2), $\lambda_k\neq0$, and conjugate characters have the same $\lambda_k$. Put
\[
\varrho(t,F)=\sum_{k=1}^re^{2\Rea\lambda_k(t)}\,|\eta_k(y)|^2 .
\]
Under $\gamma$ the $k$-th term becomes $e^{2\Rea\lambda_k(t+\delta)}|\chi_k(\delta)|^{-2}|\eta_k(y)|^2=e^{2\Rea\lambda_k(t)}|\eta_k(y)|^2$. Thus $\varrho$ is $\Gamma$-invariant. The space $X$ maps to $(\C^k\times N/W)/\Delta$ with compact fibers $(y+W)/\Gamma_N$. On $D\times N/W$, with $D\subset\C^k$ a compact fundamental domain for $\Delta$, the set $\{\varrho\le R\}$ is bounded because the $\eta_k$ span the dual. Hence $\varrho$ is a proper exhaustion, and $Z=\{\varrho<R\}$, $R>0$, is non-empty and relatively compact. For fixed $t$, $\varrho$ is a positive definite quadratic form in $y$; hence $d\varrho\neq0$ on $\partial Z$.

\emph{Levi form.} We have $\varrho=\varphi(\Rea\Phi)$ with $\Phi(t,F)=((\lambda_k(t))_k,z'')$ holomorphic and linear, and $\varphi(s,y)=\sum_ke^{2s_k}|\eta_k(y)|^2$. For a tangent vector $h$ put $H=d\Phi(h)$. Then
\[
\partial\varrho(h)=\tfrac12\nabla\varphi\cdot H,\qquad\mathcal L_\varrho(h)=\tfrac14\bigl(\operatorname{Hess}\varphi(\Rea H)+\operatorname{Hess}\varphi(\Ima H)\bigr),
\]
and $\partial\varrho(h)=0$ if and only if $\nabla\varphi\cdot\Rea H=\nabla\varphi\cdot\Ima H=0$. For a real vector $\xi=(\sigma,\beta)$ put $A_k=e^{s_k}\eta_k(y)$ and $b_k=e^{s_k}\eta_k(\beta)$. A direct computation gives
\[
\nabla\varphi\cdot\xi=\sum_k\bigl(2\sigma_k|A_k|^2+2\Rea(\bar A_kb_k)\bigr),\qquad\operatorname{Hess}\varphi(\xi)=\sum_k\bigl(2|b_k+2\sigma_kA_k|^2-4\sigma_k^2|A_k|^2\bigr).
\]
Given $\sigma$, take $\beta$ with $\eta_k(\beta)=(c_\sigma-2\sigma_k)\eta_k(y)$, where $c_\sigma=\sum_k\sigma_k|A_k|^2/\sum_k|A_k|^2$. This $\beta$ is real because the scalars are real and constant on conjugate pairs. Then $\nabla\varphi\cdot\xi=0$, and by Cauchy--Schwarz
\[
\operatorname{Hess}\varphi(\xi)=2\frac{\bigl(\sum_k\sigma_k|A_k|^2\bigr)^2}{\sum_k|A_k|^2}-4\sum_k\sigma_k^2|A_k|^2\le-2\sum_k\sigma_k^2|A_k|^2 .
\]
Choose $a\in\C^k$ with $\lambda_k(a)\neq0$ for all $k$. Let $h=(a,h'')$, with $h''$ chosen so that $\Ima h''$ and $-\Rea h''$, the real and imaginary parts of $dz''(h)=-ih''$, are the vectors $\beta$ above for $\sigma=(\Rea\lambda_k(a))_k$ and $\sigma=(\Ima\lambda_k(a))_k$ respectively. Then $\partial\varrho(h)=0$ and
\[
\mathcal L_\varrho(h)\le-\tfrac12\sum_k|\lambda_k(a)|^2|A_k|^2<0,
\]
since $\sum_k|A_k|^2=\varrho=R>0$ on $\partial Z$. By Lemma~\ref{lem:discs} with $m=1$, $Z$ is pseudoconcave in $X$, and hence so is $X$.
\end{proof}

\section{Averaging over the Malcev hull, coset coordinates, and the normal form}\label{sec:coords}

\subsection{The setting}\label{subsec:setting}
From now on $G=\C^k\ltimes_\rho N$ as in the introduction. Here $N$ is a simply connected complex nilpotent group, and $\rho\colon\C^k\to\operatorname{Aut}(N)$ is holomorphic. We write $d\rho(t)=\exp D(t)$, where $D\colon\C^k\to\operatorname{Der}(\n)$ is $\C$-linear with commuting values; no semisimplicity is assumed. The product is $(t,n)(t',n')=(t+t',\,n\cdot\rho(t)(n'))$. The subgroup $\Gamma\subset G$ is discrete, $\Gamma_N=\Gamma\cap N$, the image $\Delta$ of $\Gamma$ in $\C^k$ is discrete, and (R) holds. For $\delta\in\Delta$ we fix $\gamma_\delta=(\delta,m_\delta)\in\Gamma$, where the element $m_\delta$ is determined up to right multiplication by $\rho(\delta)(\Gamma_N)$. From Subsection~\ref{subsec:cosets} on, $N$ has step at most two, except in Subsection~\ref{subsec:step3}, which treats split $\Gamma$ in arbitrary step.

\emph{Coordinates.} The map $(t,F)\mapsto(t,\rho(t)F)$ is a biholomorphism $\C^k\times N\to G$. In these coordinates, right multiplication by $(\delta,m)$ is
\begin{equation}\label{eq:rightmult}
(t,F)\longmapsto\bigl(t+\delta,\ \rho(\delta)^{-1}(Fm)\bigr).
\end{equation}
For $\gamma=(0,\gamma_N)\in\Gamma_N$ this is $F\mapsto F\gamma_N$. For $t\in\C^k$, $d\rho(t)\in\operatorname{Aut}(\n)$ is the differential of $\rho(t)$; on a weight space of $\bar\n$ of weight $\nu$ (see \S\ref{subsec:weights}) it acts by $e^{\nu(t)}$.

\subsection{Weights}\label{subsec:weights}
\begin{lemma}\label{lem:realweights}
Let $\Delta\subset\C^k$ be a lattice, and let $\lambda$ and $\mu$ be $\C$-linear forms on $\C^k$.
\begin{enumerate}[\rm(1)]
\item If $|e^{\lambda(\delta)}|=|e^{\mu(\delta)}|$ for all $\delta\in\Delta$, then $\lambda=\mu$. In particular, if $|e^{\lambda}|\equiv1$ on $\Delta$, then $\lambda=0$.
\item Let $\Delta$ act $\R$-linearly on a real vector space $V$, and suppose every eigencharacter of the complexified action is the restriction to $\Delta$ of some $e^{\nu}$ with $\nu$ a $\C$-linear form. Then all eigenvalues are real, and distinct forms $\nu$ give distinct eigencharacters.
\item Let $V$ be a finite-dimensional complex vector space with a real form $V_\R$, and $D\colon\C^k\to\operatorname{End}_\C(V)$ a $\C$-linear map with commuting values such that $\exp D(\delta)$ preserves $V_\R$ for every $\delta\in\Delta$. Then every $D(t)$ is semisimple. More precisely, $V$ is the direct sum of the joint eigenspaces $V_\nu=\{v:D(t)v=\nu(t)v\text{ for all }t\}$, for finitely many $\C$-linear forms $\nu$; each $V_\nu$ is the complexification of $V_\nu\cap V_\R$; and $e^{\nu(\delta)}$ is real for $\delta\in\Delta$.
\item If $\nu\neq0$, the subgroup $\{\delta\in\Delta:e^{\nu(\delta)}=1\}$ has infinite index in $\Delta$. Consequently, for finitely many non-zero forms $\nu_1,\dots,\nu_m$ there is $\delta_0\in\Delta$ with $e^{\nu_j(\delta_0)}\neq1$ for all $j$.
\end{enumerate}
\end{lemma}

\begin{proof}
(1) The real parts $\Rea\lambda$ and $\Rea\mu$ are $\R$-linear and agree on $\Delta$, which spans $\C^k$ over $\R$. A $\C$-linear form is determined by its real part.
(2) If $e^{\nu}|_\Delta$ is an eigencharacter, so is its complex conjugate, say $e^{\nu'}|_\Delta$. Both have the same modulus. Hence $\nu=\nu'$ by (1), and $e^{\nu(\delta)}$ is real. If $e^{\nu}=e^{\nu'}$ on $\Delta$, then $\nu=\nu'$ by (1).
(3) The commuting family $D(\C^k)$ decomposes $V$ into generalized joint eigenspaces $V^\nu$, indexed by $\C$-linear forms $\nu$. On $V^\nu$ we have $D(t)=\nu(t)+N(t)$, with $N(t)$ nilpotent and $\C$-linear in $t$. By (1), distinct forms $\nu$ give distinct characters $e^{\nu}|_\Delta$. Therefore the $V^\nu$ are also the generalized joint eigenspaces of the operators $\exp D(\delta)$, $\delta\in\Delta$. These operators define an action of $\Delta$ on $V_\R$ whose eigencharacters are the $e^\nu|_\Delta$, and (2) shows that $e^{\nu(\delta)}$ is real. Then each $V^\nu$ is an intersection of kernels of the real operators $(\exp D(\delta)-e^{\nu(\delta)})^{\dim V}$. It is therefore stable under the complex conjugation defined by $V_\R$, and it is the complexification of $V^\nu\cap V_\R$. On $V^\nu$, the operator $\exp N(\delta)=e^{-\nu(\delta)}\exp D(\delta)$ is real and unipotent, and hence its logarithm $N(\delta)$ preserves $V^\nu\cap V_\R$. Since $\Delta$ spans $\C^k$ over $\R$ and $N$ is $\R$-linear, $N(t)$ preserves $V^\nu\cap V_\R$ for every $t\in\C^k$. Applying this to $t$ and to $it$, and using $N(it)=iN(t)$, we find that $N(t)$ maps $V^\nu\cap V_\R$ into $V_\R\cap iV_\R=0$. Hence $N(t)=0$ and $V^\nu=V_\nu$.
(4) If the subgroup had finite index, then $|e^\nu|\equiv1$ on a lattice of finite index in $\Delta$, and $\nu=0$ by (1). A group is not a finite union of cosets of subgroups of infinite index \cite{Neu54}.
\end{proof}

Assume $\Delta$ is a lattice. For $\delta\in\Delta$, the automorphism
\[
\varphi_\delta:=c_{m_\delta}\circ\rho(\delta),\qquad c_m(F)=mFm^{-1},
\]
preserves $\Gamma_N$, because $\gamma_\delta$ normalizes $\Gamma_N$. By Lemma~\ref{lem:Mideal}(4) it preserves $R$, $M$, and $\bar R$. Since $c_{m_\delta}$ preserves the normal subgroup $M$, so does $\rho(\delta)$. Hence $\mathfrak m$ is $d\rho(\Delta)$-invariant. By Lemma~\ref{lem:realweights}(1), the generalized joint eigenspaces of $D(\C^k)$ on $\n$ are those of $d\rho(\Delta)$. Consequently $\mathfrak m$ is the sum of its intersections with them. On each of them the semisimple part of $D(t)$ is a scalar, and for $t\in\Delta$ the nilpotent part is the logarithm of the unipotent part of $d\rho(t)$, a polynomial in $d\rho(t)$; it therefore preserves $\mathfrak m$. Since $\Delta$ spans $\C^k$ over $\R$, $\mathfrak m$ is $D(\C^k)$-invariant, and $\rho$ induces an action on $\bar N=N/M$.

\emph{Semisimplicity.} Let $C^j(\bar\n)$ be the lower central series of $\bar\n$, and $C^j(\bar\rr)$ that of $\bar\rr$. Since $\bar\rr$ is a real form of $\bar\n$, $C^j(\bar\n)=C^j(\bar\rr)\otimes\C$, and hence $C^j(\bar\rr)/C^{j+1}(\bar\rr)$ is a real form of $\operatorname{gr}_j:=C^j(\bar\n)/C^{j+1}(\bar\n)$. The automorphism $\Ad(m_\delta)$ acts trivially on each $\operatorname{gr}_j$. There, $d\rho(\delta)$ therefore agrees with $d\varphi_\delta$ and preserves this real form. By Lemma~\ref{lem:realweights}(3), $D(\C^k)$ acts semisimply on every $\operatorname{gr}_j$, and the numbers $e^{\nu(\delta)}$ are real for all its weights $\nu$. The \emph{weights} of $\rho$ on $\bar\n$ are the forms $\nu$ whose generalized eigenspace in $\bar\n$ is non-zero; they are the weights on the quotients $\operatorname{gr}_j$. In particular the weights on the abelianization $\operatorname{gr}_1=\bar\n/[\bar\n,\bar\n]$ and on the derived algebra $[\bar\n,\bar\n]$ are defined. We note the split case:
\begin{enumerate}
\item[(S1)] If $\Gamma=\Delta\ltimes\Gamma_N$, we may take $m_\delta=1$. Then $d\rho(\delta)$ preserves $\bar\rr$, and Lemma~\ref{lem:realweights}(3) applies to $\bar\n$ with the real form $\bar\rr$. Thus $\bar\n$ is the direct sum of the weight spaces $\bar\n_\nu$, on which $d\rho(t)$ acts by $e^{\nu(t)}$, and each $\bar\n_\nu$ is the complexification of $\bar\rr_\nu:=\bar\n_\nu\cap\bar\rr$.
\end{enumerate}
In step at most two, Proposition~\ref{prop:normalform} below reduces the general case to this one when $0$ is not a weight on $\bar\n/[\bar\n,\bar\n]$.

\subsection{Averaging over \texorpdfstring{$R$}{R}}
Lifts of functions on $X$ are functions on $\C^k\times N$ in the coordinates above. We say that a function $u$ on $X$ is \emph{$R$-invariant} if its lift satisfies $\tilde u(t,Fr)=\tilde u(t,F)$ for all $t$, $F$, and $r\in R$.

\begin{lemma}\label{lem:R-average}
Let $u$ be plurisubharmonic on $X$, and put $\tilde v(t,F)=\max_{r\in R}\tilde u(t,Fr)$. Then $\tilde v$ is the lift of an $R$-invariant plurisubharmonic function $v\ge u$ on $X$. If $v$ is constant, so is $u$. Consequently, if every $R$-invariant plurisubharmonic function on $X$ is constant, then every plurisubharmonic function on $X$ is constant.
\end{lemma}

\begin{proof}
In terms of the group, $\tilde v(g)=\max_{r\in R}\tilde u(gr)$, where now $\tilde u$ is the lift to $G$. Since $\tilde u(gr\lambda)=\tilde u(gr)$ for $\lambda\in\Gamma_N$, the maximum may be taken over a compact set $K\subset R$ with $K\Gamma_N=R$. The function $(g,r)\mapsto\tilde u(gr)$ is upper semicontinuous on $G\times K$. Hence $\tilde v$ is upper semicontinuous and the maximum is attained. As the upper semicontinuous upper envelope of the plurisubharmonic functions $g\mapsto\tilde u(gr)$, $r\in K$, it is plurisubharmonic. It is right $R$-invariant. It is right $\Gamma$-invariant, because $\tilde u(g\gamma r)=\tilde u\bigl(g\,(\gamma r\gamma^{-1})\,\gamma\bigr)=\tilde u(g\,\gamma r\gamma^{-1})$ and conjugation by $\gamma$ maps $R$ onto itself, since it preserves $\Gamma_N$ and the Malcev hull is unique. Consequently $\tilde v$ is the lift of a plurisubharmonic function $v\ge u$ on $X$. In the coordinates $(t,F)$, right multiplication by $r\in R\subset N$ is $F\mapsto Fr$, by \eqref{eq:rightmult}. If $v\equiv c$, then $u\le c$, and for every $g$ there is $r$ with $\tilde u(gr)=c$. Thus $u$ attains its maximum on the connected manifold $X$, and $u\equiv c$ by the maximum principle.
\end{proof}

\begin{remark}
If the orbits of $M$ in $R/\Gamma_N$ are dense, then every plurisubharmonic function on $X$ is already $R$-invariant. Indeed, for fixed $t$ and $F$ the function $r\mapsto\tilde u(t,Fr)$ is bounded above. By Liouville's theorem it is constant on the cosets of the complex group $M\cong\C^d$, and upper semicontinuity together with the density of the $M$-orbits makes it constant on $R$. Lemma~\ref{lem:R-average} makes this density condition unnecessary. It covers, for instance, the three-dimensional example over $\Q(\sqrt2)$ of \cite[Prop.~6]{FSZO}, where $M$ is trivial.
\end{remark}

Since $R\supset M$, the lift of an $R$-invariant function factors, for each $t$, through $N\to\bar N\to\bar N/\bar R$, where $\bar N/\bar R$ is the space of cosets $g\bar R$.

\subsection{Coset coordinates}\label{subsec:cosets}
In this subsection and the next two, $N$ has step at most two.
Write $\bar{\mathfrak z}:=[\bar\rr,\bar\rr]$. Since $\bar N$ has step at most two, $\bar{\mathfrak z}\otimes\C=[\bar\n,\bar\n]$ is central in $\bar\n$, and $\exp(P)\exp(Q)=\exp\bigl(P+Q+\frac12[P,Q]\bigr)$.

\begin{lemma}\label{lem:coset}
\begin{enumerate}[\rm(1)]
\item Every $g\in\bar N$ can be written uniquely as $g=\exp(iY)\,r$ with $Y\in\bar\rr$ and $r\in\bar R$. If $g=\exp(A+iB)$ with $A,B\in\bar\rr$, then $Y=B-\frac12[B,A]$. We write $Y=Y(g)$; it identifies $\bar N/\bar R$ with $\bar\rr$.
\item If $\varphi$ is a holomorphic automorphism of $\bar N$ preserving $\bar R$, then $Y(\varphi(g))=d\varphi\,(Y(g))$.
\item If $n=\exp(iQ)\exp(L)$ with $Q,L\in\bar\rr$, then $Y(ng)=Q+Y(g)+[L,Y(g)]$. In particular, left multiplication by $\exp(iQ)$ is the translation $Y\mapsto Y+Q$.
\item (Curves.) Let $\bar\rr=\bigoplus_\nu U_\nu$ be a grading by real subspaces indexed by $\C$-linear forms on $\C^k$, i.e.\ $[U_\lambda,U_\mu]\subset U_{\lambda+\mu}$. Let $y_\nu\in U_\nu$, $K\in\bar{\mathfrak z}\otimes\C$, $r_0\in\bar R$, and let $E_\nu\in\C$. Then
\[
Y\Bigl(\exp\bigl(i\textstyle\sum_\nu E_\nu y_\nu+iK\bigr)\,r_0\Bigr)=\sum_\nu\Rea(E_\nu)\,y_\nu+\Rea K+\tfrac12\sum_{\lambda<\mu}\Ima\bigl(\overline{E_\lambda}E_\mu\bigr)[y_\lambda,y_\mu],
\]
for any total order on the index set.
\item (Discs.) For $U,V\in\bar\rr$, $w\in\bar{\mathfrak z}$, $r_0\in\bar R$, and $s=\sigma+i\tau\in\C$,
\[
Y\bigl(\exp(s(iU+V))\exp(iw)\,r_0\bigr)=\sigma U+\tau V+w-\tfrac12|s|^2[U,V].
\]
\end{enumerate}
\end{lemma}

\begin{proof}
(1) With $P=i(B-\frac12[B,A])$ and $Q=A$, we have $[P,Q]=i[B,A]$, since $[[B,A],A]=0$. Hence $\exp(P)\exp(Q)=\exp(A+iB)$. Since $\exp\colon\bar\n\to\bar N$ is bijective and $\bar\n=\bar\rr\oplus i\bar\rr$, existence and uniqueness follow.
(2) This follows from $\varphi(\exp(iY)r)=\exp(i\,d\varphi Y)\varphi(r)$.
(3) We have $\exp(L)\exp(iY)=\exp\bigl(i(Y+[L,Y])\bigr)\exp(L)$, since $\Ad(\exp L)=1+\operatorname{ad}L$. Also $\exp(iQ)\exp(iY')=\exp\bigl(i(Q+Y')\bigr)\exp\bigl(-\tfrac12[Q,Y']\bigr)$, and the second factor lies in $\bar R$.
(4) Write the exponent as $A+iB$ with $A=-\sum\Ima(E_\nu)y_\nu-\Ima K$ and $B=\sum\Rea(E_\nu)y_\nu+\Rea K$. Then apply (1), using that $K$ is central and $\Rea a\,\Ima b-\Rea b\,\Ima a=\Ima(\bar ab)$.
(5) Since $w$ is central, the element is $\exp(A+iB)r_0$ with $A=\sigma V-\tau U$ and $B=\sigma U+\tau V+w$. Then $[B,A]=(\sigma^2+\tau^2)[U,V]$.
\end{proof}

\subsection{The affine monodromy}
An $R$-invariant function on $X$ is a function of $(t,Y)$, where $Y=Y(FM)\in\bar\rr$.

\begin{lemma}\label{lem:affine}
\begin{enumerate}[\rm(1)]
\item In the coordinates $(t,Y)$, right multiplication by $\gamma_\delta$ is $(t,Y)\mapsto(t+\delta,a_\delta(Y))$, where $a_\delta(Y)=A_\delta Y+b_\delta$ is an affine map of $\bar\rr$ that depends only on $\delta$. The maps $a_\delta$ define an action of $\Delta$.
\item Each $A_\delta$ is a Lie algebra automorphism of $\bar\rr$. It preserves $\bar{\mathfrak z}$, and after complexification it induces $d\rho(\delta)^{-1}$ on $\bar{\mathfrak z}\otimes\C=[\bar\n,\bar\n]$ and on $\bar\n/[\bar\n,\bar\n]$.
\item If $\Delta$ is a lattice, the eigenvalues of $A_\delta$ are the real numbers $e^{-\nu(\delta)}$, $\nu$ running over the weights of $\rho$ on $\bar\n/[\bar\n,\bar\n]$ and on $[\bar\n,\bar\n]$.
\item If $\Gamma=\Delta\ltimes\Gamma_N$, one may take $m_\delta=1$. Then $\rho(\delta)$ preserves $\bar R$, $b_\delta=0$, and $A_\delta=d\rho(\delta)^{-1}|_{\bar\rr}$ is semisimple by (S1).
\end{enumerate}
\end{lemma}

\begin{proof}
(1) By \eqref{eq:rightmult}, $F\mapsto\rho(\delta)^{-1}(Fm_\delta)=n_\delta\,\varphi_\delta^{-1}(F)$ with $n_\delta=\rho(\delta)^{-1}(m_\delta)$. Since $\varphi_\delta^{-1}$ preserves $\bar R$, this map sends cosets $g\bar R$ to cosets of the same form, and by Lemma~\ref{lem:coset}(2),(3) it is affine in $Y$. Replacing $m_\delta$ by $m_\delta\rho(\delta)(\gamma)$ with $\gamma\in\Gamma_N\subset R$ multiplies the image by $\gamma$ on the right, which does not change the coset.
(2) The linear part is $\Ad(\exp L)\circ d\varphi_\delta^{-1}$ for some $L\in\bar\rr$, a composition of automorphisms. Both $\Ad(\exp L)$ and $\Ad(m_\delta^{-1})$ are unipotent, act trivially on $[\bar\n,\bar\n]$ (which is central) and on $\bar\n/[\bar\n,\bar\n]$.
(3) Combine (2) with Lemma~\ref{lem:realweights}(2).
(4) If $(\delta,1)\in\Gamma$, then $\rho(\delta)=\varphi_\delta$ preserves $\bar R$ and $n_\delta=1$.
\end{proof}

\subsection{The normal form}
Let $N$ have step at most two, let $\Delta$ be a lattice, and assume
\begin{itemize}
\item[(W)] $0$ is not a weight of $\rho$ on $\bar\n/[\bar\n,\bar\n]$.
\end{itemize}
Conjugating $\Gamma$ by $n_0\in N$ replaces $X$ by the biholomorphic space $G/n_0^{-1}\Gamma n_0$ (via $g\Gamma\mapsto gn_0\,(n_0^{-1}\Gamma n_0)$), replaces $\Gamma_N$, $R$, $\bar R$ by their conjugates, and leaves $\Delta$, $M$ (which is normal), $\bar\zz\otimes\C=[\bar\n,\bar\n]$ and the weights unchanged. Since $\bar\n$ has step at most two, conjugation by $n_0$ acts trivially on $[\bar\n,\bar\n]$, leaving $\bar{\mathfrak z}=[\bar\rr,\bar\rr]$ unchanged as well.

\begin{proposition}[Normal form]\label{prop:normalform}
Let $N$ have step at most two, $\Delta$ a lattice, and assume {\rm(W)}. Then there is $n_0\in N$ such that, after replacing $\Gamma$ by $n_0^{-1}\Gamma n_0$, the following hold.
\begin{enumerate}[\rm(1)]
\item One can choose $m_\delta$ so that its image in $\bar N$ is $\exp(iu(\delta))\,r_\delta$ with $r_\delta\in\bar R$, where $u\colon\Delta\to\bar{\mathfrak z}$ is a homomorphism with values in the weight-$0$ part of $\bar{\mathfrak z}$.
\item $\rho(\delta)$ preserves $\bar R$ for every $\delta\in\Delta$. Hence $D(\C^k)$ is semisimple on $\bar\n$ with real eigenvalues $e^{\nu(\delta)}$, $\delta\in\Delta$, and $\bar\rr=\bigoplus_\nu\bar\rr_\nu$ with $\bar\rr_\nu=\bar\rr\cap\bar\n_\nu$.
\item In the coset coordinates, right multiplication by $\gamma_\delta$ is $(t,Y)\mapsto\bigl(t+\delta,\ d\rho(\delta)^{-1}Y+u(\delta)\bigr)$.
\end{enumerate}
If $\Gamma$ splits, one can take $n_0=1$ and $u=0$.
\end{proposition}

\begin{proof}
\emph{Step 1: the abelianized part.} Let $\alpha\colon\bar N\to\mathfrak a:=\bar\n/[\bar\n,\bar\n]$ be the abelianization, a holomorphic homomorphism, and $\mathfrak a_\R=\alpha(\bar R)=\bar\rr/\bar{\mathfrak z}$, a real form of $\mathfrak a$. By \S\ref{subsec:weights}, $\rho(\delta)$ preserves $\mathfrak a_\R$ and is semisimple on $\mathfrak a$ with real eigenvalues. Write $\Ima$ for the imaginary part with respect to $\mathfrak a_\R$, and put $c(\delta)=\Ima\alpha(m_\delta)\in\mathfrak a_\R$; it does not depend on the choice of $m_\delta$, since $\alpha(\Gamma_N)\subset\mathfrak a_\R$. From $\gamma_\delta\gamma_{\delta'}=(\delta+\delta',m_\delta\cdot\rho(\delta)(m_{\delta'}))$ we get $c(\delta+\delta')=c(\delta)+\rho(\delta)c(\delta')$; that is, $c$ is a $1$-cocycle. By (W) and Lemma~\ref{lem:realweights}(4) there is $\delta_0$ with $\rho(\delta_0)-1$ invertible on $\mathfrak a$. Since $\Delta$ is abelian, $(\rho(\delta_0)-1)c(\delta)=(\rho(\delta)-1)c(\delta_0)$. Hence $c(\delta)=(\rho(\delta)-1)x$ with $x=(\rho(\delta_0)-1)^{-1}c(\delta_0)\in\mathfrak a_\R$. Choose $n_1\in N$ with $\alpha(n_1M)=-ix$. Conjugation by $n_1$ replaces $m_\delta$ by $n_1^{-1}m_\delta\,\rho(\delta)(n_1)$, hence $c(\delta)$ by $c(\delta)+(\rho(\delta)-1)\Ima\alpha(n_1M)=0$. Now $\alpha(m_\delta M)\in\mathfrak a_\R=\alpha(\bar R)$, which means that $m_\delta M\in\bar R\exp(\bar{\mathfrak z}\otimes\C)$. Since $\exp\bar{\mathfrak z}\subset\bar R$ and $\bar{\mathfrak z}\otimes\C$ is central, $m_\delta M=\exp(iu(\delta))\,r_\delta$ with $u(\delta)\in\bar{\mathfrak z}$ and $r_\delta\in\bar R$.

\emph{Step 2: $\rho(\delta)$ preserves $\bar R$.} The automorphism $\varphi_\delta=c_{m_\delta}\circ\rho(\delta)$ preserves $\bar R$ by \S\ref{subsec:weights}, and on $\bar N$ the inner automorphism $c_{m_\delta}=c_{r_\delta}$ preserves $\bar R$. Hence $\rho(\delta)$ preserves $\bar R$, and Lemma~\ref{lem:realweights}(3), applied to $\bar\n$ with the real form $\bar\rr$, gives the rest of (2).

\emph{Step 3: the central part.} By Step 2 and Lemma~\ref{lem:coset}(1), the relation $m_{\delta+\delta'}\equiv m_\delta\cdot\rho(\delta)(m_{\delta'})$ modulo $\bar R$ gives $u(\delta+\delta')=u(\delta)+d\rho(\delta)u(\delta')$, making $u$ a $1$-cocycle with values in $\bar{\mathfrak z}=\bigoplus_\mu\bar{\mathfrak z}_\mu$. On the sum of the $\bar{\mathfrak z}_\mu$ with $\mu\ne0$ it is a coboundary $(d\rho(\delta)-1)y$, as in Step 1, and conjugation by $\exp(-iy)$, which is central in $\bar N$ and does not change $\bar R$, removes it. Since the action on $\bar{\mathfrak z}_0$ is trivial, the remaining $u$ is a homomorphism. This proves (1).

\emph{Step 4: the monodromy.} If $FM=\exp(iY)r$, then $Fm_\delta M=\exp(i(Y+u(\delta)))\,rr_\delta$, since $u(\delta)$ is central, and $\rho(\delta)^{-1}$ of this element is $\exp\bigl(i\,d\rho(\delta)^{-1}(Y+u(\delta))\bigr)\rho(\delta)^{-1}(rr_\delta)$, with $\rho(\delta)^{-1}(rr_\delta)\in\bar R$ by Step 2. Since $u(\delta)$ has weight $0$, (3) follows from \eqref{eq:rightmult}.
\end{proof}

\begin{lemma}\label{lem:graded}
In the situation of Proposition~\ref{prop:normalform}, put $U_\nu=\bar\rr_\nu$.
\begin{enumerate}[\rm(1)]
\item $\bar\rr=\bigoplus_\nu U_\nu$ is a grading: $[U_\lambda,U_\mu]\subset U_{\lambda+\mu}$, and $\bar{\mathfrak z}=\bigoplus_\mu(\bar{\mathfrak z}\cap U_\mu)$.
\item There is a graded complement $\bar{\mathfrak v}=\bigoplus_\nu\bar{\mathfrak v}_\nu$ of $\bar{\mathfrak z}$ in $\bar\rr$, and $\bar{\mathfrak v}_0=0$; in particular $U_0\subset\bar{\mathfrak z}$.
\item $U_0=\sum_{\lambda\ne0}[\bar{\mathfrak v}_\lambda,\bar{\mathfrak v}_{-\lambda}]$.
\end{enumerate}
\end{lemma}

\begin{proof}
(1) The $U_\nu$ are the joint eigenspaces of the commuting semisimple automorphisms $d\rho(\delta)|_{\bar\rr}$, with real eigenvalues $e^{\nu(\delta)}$, and distinct weights give distinct characters of $\Delta$ by Lemma~\ref{lem:realweights}(1). The ideal $\bar{\mathfrak z}$ is invariant, hence graded. (2) Choose a complement of $\bar{\mathfrak z}\cap U_\nu$ in each $U_\nu$. Since $\bar{\mathfrak v}\cong\mathfrak a_\R$ equivariantly, (W) gives $\bar{\mathfrak v}_0=0$. (3) Since $\bar{\mathfrak z}$ is central, $\bar{\mathfrak z}=[\bar\rr,\bar\rr]=[\bar{\mathfrak v},\bar{\mathfrak v}]=\sum_{\lambda,\mu}[\bar{\mathfrak v}_\lambda,\bar{\mathfrak v}_\mu]$, and $[\bar{\mathfrak v}_\lambda,\bar{\mathfrak v}_\mu]\subset U_{\lambda+\mu}$. Taking weight-$0$ parts and using $\bar{\mathfrak v}_0=0$ gives the claim.
\end{proof}

\begin{rem}\label{rem:nonsplit}
\begin{enumerate}[\rm(1)]
\item \emph{Splitting modulo $\bar R$ over another complement.} Let $\ell\colon\C^k\to\bar{\mathfrak z}_0:=\bar{\mathfrak z}\cap U_0$ be the $\R$-linear extension of $u$, and $\Lambda(t)=\ell(it)+i\ell(t)$, which is $\C$-linear with $\Ima\Lambda=\ell$. Then $\{(t,\exp\Lambda(t))\}$ is a subgroup of $\C^k\ltimes\bar N$ complementary to $\bar N$, acting on $\bar N$ by $\rho$, and in the normal form every element of $\Gamma$ lies in it modulo $\bar R$. Thus in step two, under (W), $\Gamma$ always splits modulo the Malcev hull over a suitable complement, although it need not split over any complement (Example~\ref{ex:nonsplit-heis}).
\item \emph{Jordan blocks.} By Proposition~\ref{prop:normalform}(2), under (W) the action of $\C^k$ on $\bar\n$ is semisimple for every decomposition $G=\C^k\ltimes_\rho N$ in which the image of $\Gamma$ is a lattice. In step at most two, Jordan blocks on $\bar\n$ can therefore occur only when (W) fails, and then $X$ carries a non-constant pluriharmonic function by Proposition~\ref{prop:plh}(2).
\end{enumerate}
\end{rem}

\section{Proof of Theorem~\ref{thm:B}}\label{sec:proofB}

\subsection{Existence of pluriharmonic functions}
\begin{proposition}\label{prop:plh}
In the setting of \S\ref{subsec:setting}:
\begin{enumerate}[\rm(1)]
\item If $\Delta$ is not a lattice, $X$ carries a non-constant pluriharmonic function.
\item If $\Delta$ is a lattice and $0$ is a weight of $\rho$ on $\bar\n/[\bar\n,\bar\n]$, $X$ carries a non-constant pluriharmonic function.
\end{enumerate}
\end{proposition}

\begin{proof}
(1) Since $\Delta$ is not a lattice, $\operatorname{span}_\R\Delta\neq\C^k$, and there is a non-zero $\C$-linear $\varphi$ with $\Rea\varphi=0$ on $\Delta$. Then $\Rea\varphi(t)$ is invariant under \eqref{eq:rightmult}.

(2) Put $\bar{\mathfrak z}=[\bar\rr,\bar\rr]$. By \S\ref{subsec:weights}, $d\rho(\delta)$ preserves the real form $\bar\rr/\bar{\mathfrak z}$ of $\bar\n/[\bar\n,\bar\n]$, and by Lemma~\ref{lem:realweights}(3) the latter is the direct sum of weight spaces, each the complexification of its intersection with $\bar\rr/\bar{\mathfrak z}$. The weight-$0$ part is non-zero, and $d\rho(\C^k)$ fixes it pointwise. Let $\ell$ be a non-zero real form on $\bar\rr$ that vanishes on $\bar{\mathfrak z}$ and induces on $\bar\rr/\bar{\mathfrak z}$ a form vanishing on the non-zero weight spaces. Its $\C$-linear extension vanishes on $[\bar\n,\bar\n]$. Therefore $\ell_\C(\exp X):=\ell_\C(X)$ is a holomorphic homomorphism $\bar N\to\C$. It is real on $\bar R$, and $\ell_\C\circ\rho(\delta)^{-1}=\ell_\C$. By \eqref{eq:rightmult}, $\Ima\ell_\C(FM)$ changes under $\gamma_\delta$ by $\theta(\delta)=\Ima\ell_\C(m_\delta M)$. This is well defined, because $\ell_\C$ is real on $\Gamma_N$, and it is a homomorphism $\Delta\to\R$. Extend $\theta$ to an $\R$-linear form on $\C^k$ and write it as $\Rea\varphi$ with $\varphi$ a $\C$-linear form. Then $h(t,F)=\Ima\ell_\C(FM)-\Rea\varphi(t)$ is $\Gamma$-invariant, pluriharmonic, and non-constant.
\end{proof}

\subsection{The exhaustion}
Until Subsection~\ref{subsec:step3}, assume that $N$ has step at most two, that $\Delta$ is a lattice, and that (W) holds. Replace $\Gamma$ by the conjugate of Proposition~\ref{prop:normalform}, use the grading $\bar\rr=\bigoplus_\nu U_\nu$ and the complement $\bar{\mathfrak v}$ of Lemma~\ref{lem:graded}, write $Y=\sum_\nu Y_\nu$ with $Y_\nu\in U_\nu$, fix norms on the $U_\nu$, and let $c_I\colon\C^k\to U_0$ be the $\R$-linear extension of the homomorphism $c:=u$ of Proposition~\ref{prop:normalform}(1). By Lemma~\ref{lem:R-average} it suffices to show that every $R$-invariant psh function on $X$ is constant, and such a function is a function of $(t,Y)$. Define
\[
\varrho(t,Y)=\sum_{\nu\neq0}e^{2\Rea\nu(t)}\,|Y_\nu|^2+\bigl|Y_0-c_I(t)\bigr|^2 .
\]

\begin{lemma}\label{lem:exhaustion}
The function $\varrho$ is invariant under $(t,Y)\mapsto(t+\delta,a_\delta(Y))$, and it defines a proper continuous function on $X$.
\end{lemma}

\begin{proof}
Invariance: $|e^{-\nu(\delta)}|=e^{-\Rea\nu(\delta)}$, and $c_I(t+\delta)=c_I(t)+c(\delta)$. Properness: since $N\to N/R$ is a principal $R$-bundle, the map $(\C^k\times N)/\Gamma_N\to\C^k\times\bar N/\bar R$, $(t,F)\mapsto(t,Y(FM))$, is a locally trivial bundle with compact fiber $R/\Gamma_N$, hence proper. It is equivariant for the free, properly discontinuous actions of $\Delta$ on both sides (through the $\gamma_\delta$ and the maps $(t,Y)\mapsto(t+\delta,a_\delta(Y))$). Hence the induced map $X\to(\C^k\times\bar\rr)/\Delta$ is proper. Let $D\subset\C^k$ be a compact fundamental domain for $\Delta$. For $t\in D$, $\varrho(t,\cdot)$ is a positive definite quadratic function of $Y$, up to a translation depending continuously on $t$. Hence $\{(t,Y):t\in D,\ \varrho\le C\}$ is compact, and it maps onto $\{\varrho\le C\}$.
\end{proof}

\subsection{Entire curves}
For $a\in\C^k$ put $E_\nu(s)=e^{-\nu(a)s}$, and $\Xi(s)=s\bigl(c_I(a)-i\,c_I(ia)\bigr)\in U_0\otimes\C$, so that $\Rea\Xi(s)=c_I(as)$.

\begin{lemma}\label{lem:curves}
Let $q=(t_0,F_0)$, with $Y(F_0M)=\sum_\nu y_\nu$, and $a\in\C^k$. There is a holomorphic map $\psi\colon\C\to\C^k\times N$ with $\psi(0)=q$, $t(\psi(s))=t_0+as$, and
\begin{equation}\label{eq:curve}
Y(\psi(s))=\sum_\nu\Rea\bigl(E_\nu(s)\bigr)y_\nu+c_I(as)+\tfrac12\sum_{\lambda<\mu}\Ima\bigl(\overline{E_\lambda(s)}E_\mu(s)\bigr)[y_\lambda,y_\mu].
\end{equation}
Every psh function on $X$ is constant along the image of $\psi$ in $X$.
\end{lemma}

\begin{proof}
Put $Y_q=\sum_\nu y_\nu$ and write $F_0M=\exp(iY_q)r_0$ with $r_0\in\bar R$. Put
\[
\bar F(s)=\exp\Bigl(i\textstyle\sum_\nu E_\nu(s)y_\nu+i\Xi(s)\Bigr)r_0 ,
\]
and let $F(s)=F_0\,\omega(\bar F(0))^{-1}\omega(\bar F(s))$, where $\omega\colon\bar N\to N$ is the holomorphic section given via $\exp$ by a linear complement of $\mathfrak m$. Then $F(0)=F_0$ and $F(s)M=\bar F(s)$, since $M$ is normal. Then \eqref{eq:curve} follows from Lemma~\ref{lem:coset}(3),(4), since $\Xi(s)$ is central.

For $\nu\neq0$, the $U_\nu$-component of \eqref{eq:curve} is bounded in norm by
\[
|E_\nu(s)|\Bigl(|y_\nu|+\tfrac12\sum_{\lambda+\mu=\nu}\bigl|[y_\lambda,y_\mu]\bigr|\Bigr),
\]
because $|\overline{E_\lambda}E_\mu|=|E_{\lambda+\mu}|$. Its weight in $\varrho$ is $e^{2\Rea\nu(t_0+as)}=e^{2\Rea\nu(t_0)}|E_\nu(s)|^{-2}$. The $U_0$-component minus $c_I(t_0+as)$ equals $y_0-c_I(t_0)$ plus bracket terms of modulus at most $\frac12\sum|[y_\lambda,y_{-\lambda}]|$. Hence $\varrho\circ\psi$ is bounded. By Lemma~\ref{lem:exhaustion}, the image of $\psi$ lies in a compact subset of $X$, on which a psh function $u$ is bounded above, and $u\circ\psi$ is constant by fact~(i).
\end{proof}

\begin{lemma}\label{lem:kill}
Let $u$ be an $R$-invariant psh function on $X$.
\begin{enumerate}[\rm(1)]
\item There is a function $f\colon U_0\to[-\infty,\infty)$ such that $u=f\bigl(Y_0-c_I(t)\bigr)$ at every point where all components $Y_\nu$ with $\nu\neq0$ vanish.
\item For every point $q$ of $X$ there is such a point $q'$ with $u(q')=u(q)$.
\end{enumerate}
\end{lemma}

\begin{proof}
(1) At such points, \eqref{eq:curve} has no bracket terms, and $Y_0-c_I(t)$ is constant along the curves, while $t_0+as$ is arbitrary. Since $u$ is a function of $(t,Y)$, it depends only on $Y_0-c_I(t)$ there.

(2) Write $y_\nu=v_\nu+z_\nu$ with $v_\nu\in\bar{\mathfrak v}_\nu$ and $z_\nu\in U_\nu\cap\bar{\mathfrak z}$. Since $\bar{\mathfrak z}$ is central, the bracket terms in \eqref{eq:curve} involve only the $v_\nu$ and lie in $\bar{\mathfrak z}$. For a weight $\lambda\neq0$, choose $a$ with $\Ima\lambda(a)=\pi/2$, possible since $\lambda\ne0$. Evaluate the curve of Lemma~\ref{lem:curves} at $s=1$. Each $\bar{\mathfrak v}_\mu$-component is multiplied by the real number $\Rea E_\mu(1)=e^{-\Rea\mu(a)}\cos\Ima\mu(a)$, which vanishes for $\mu=\lambda$. The $\bar{\mathfrak z}$-components change by bracket terms, and the $U_0$-component also by $c_I(a)$. Since the bracket terms lie in $\bar{\mathfrak z}$, each $\bar{\mathfrak v}$-component is only multiplied by a real number. In this way the $\bar{\mathfrak v}_\lambda$-component is killed, and a $\bar{\mathfrak v}$-component that was killed at an earlier step remains zero. Doing this for each weight of $\bar{\mathfrak v}$ (all non-zero by assumption) reaches a point with $Y\in\bar{\mathfrak z}$. Then there are no bracket terms, and the same procedure kills the $U_\nu$-components with $\nu\neq0$. By Lemma~\ref{lem:curves}, $u$ is unchanged at each step.
\end{proof}

\subsection{Discs}\label{subsec:discs}
\begin{lemma}\label{lem:psh-discs}
The function $f$ of Lemma~\ref{lem:kill} is constant.
\end{lemma}

\begin{proof}
Since $\bar{\mathfrak z}=[\bar\rr,\bar\rr]=[\bar{\mathfrak v},\bar{\mathfrak v}]=\sum_{\lambda,\mu}[\bar{\mathfrak v}_\lambda,\bar{\mathfrak v}_\mu]$ with $[\bar{\mathfrak v}_\lambda,\bar{\mathfrak v}_\mu]\subset U_{\lambda+\mu}$, and $\bar{\mathfrak v}_0=0$, we have
\[
U_0=\sum_{\lambda\neq0}[\bar{\mathfrak v}_\lambda,\bar{\mathfrak v}_{-\lambda}] .
\]
It therefore suffices to show: for $w_0\in U_0$, $\lambda\neq0$, $U\in\bar{\mathfrak v}_\lambda$, $V\in\bar{\mathfrak v}_{-\lambda}$, and $r\ge0$, we have $f(w_0\pm\frac12r^2[U,V])\ge f(w_0)$. Then every point of every line $w_0+\R[U,V]$ is a minimum of $f$ on that line. Thus $f$ is constant along these lines, and these directions span $U_0$.

Fix $t_0$ and a point with $t=t_0$ and $Y=w_0+c_I(t_0)$. Using Lemma~\ref{lem:coset}(3),(5), the holomorphic disc
\[
\phi(s)=\Bigl(t_0,\ \exp\bigl(s(iU+V)\bigr)\exp\bigl(i(w_0+c_I(t_0))\bigr)r_0\Bigr),
\]
lifted to $N$ as before, has
\[
Y(\phi(s))=\sigma U+\tau V+w_0+c_I(t_0)-\tfrac12|s|^2[U,V],\qquad s=\sigma+i\tau .
\]
From $\phi(s)$, apply Lemma~\ref{lem:curves} with $\Ima\lambda(a)=\pi/2$, at parameter $1$. Since $E_{-\lambda}=E_\lambda^{-1}$, both $\Rea E_\lambda(1)$ and $\Rea E_{-\lambda}(1)$ vanish, and $\sigma U$ and $\tau V$ are killed. The bracket term is
\[
\tfrac12\Ima\bigl(\overline{E_\lambda(1)}\,E_\lambda(1)^{-1}\bigr)[\sigma U,\tau V]=\tfrac12\sin\bigl(2\Ima\lambda(a)\bigr)\,\sigma\tau\,[U,V]=0 .
\]
And $Y_0-c_I(t)$ is unchanged. Hence
\[
u(\phi(s))=f\bigl(w_0-\tfrac12|s|^2[U,V]\bigr).
\]
The left side is subharmonic or $\equiv-\infty$ in $s$ and depends only on $|s|$. By fact~(iii), $f(w_0)\le f(w_0-\frac12r^2[U,V])$. Replacing $V$ by $-V$ gives the other sign.
\end{proof}

\subsection{Split \texorpdfstring{$\Gamma$}{Gamma}: fibers of arbitrary step}\label{subsec:step3}
In this subsection $N$ is nilpotent of arbitrary step $m$, $\Delta$ is a lattice, $\Gamma=\Delta\ltimes\Gamma_N$, and $0$ is not a weight on $\bar\n/[\bar\n,\bar\n]$. We write $C^j=C^j(\bar\rr)$, so that $\bar\rr=C^1\supset C^2\supset\dots\supset C^m\supset C^{m+1}=0$ and $C^j\otimes\C=C^j(\bar\n)$. By (S1), $\bar\rr=\bigoplus_\nu U_\nu$ with $U_\nu=\bar\rr_\nu$, and this is a grading: $[U_\lambda,U_\mu]\subset U_{\lambda+\mu}$. Each $C^j$ is graded, being invariant under $d\rho(\Delta)$. Since $0$ is not a weight on $\bar\rr/C^2$, we have $U_0\subset C^2$. Put $F_j=U_0\cap C^j$ for $j\ge2$, so that $U_0=F_2\supset F_3\supset\dots\supset F_{m+1}=0$. Put $E_\nu(s)=e^{-\nu(a)s}$ for $a\in\C^k$, as before.

By a \emph{Lie monomial} of degree $d$ we mean an iterated bracket $[x_1,[x_2,\dots,[x_{d-1},x_d]\dots]]$, or any bracketing of $d$ factors, in which the factors $x_i$ are taken from a given set and may repeat. If $x_i\in U_{\nu_i}\cap C^{j_i}$, the monomial lies in $U_{\nu_1+\dots+\nu_d}\cap C^{j_1+\dots+j_d}$.

\begin{lemma}\label{lem:coset3}
Every $g\in\bar N$ can be written uniquely as $g=\exp(iY)\,r$ with $Y\in\bar\rr$ and $r\in\bar R$, and Lemma~\ref{lem:coset}(2) holds with the same proof. There is a polynomial map $P\colon\bar\rr\times\bar\rr\to\bar\rr$, a finite sum of Lie monomials in $A$ and $B$ with real coefficients, such that $Y\bigl(\exp(A+iB)\bigr)=P(A,B)$. Moreover
\[
P(A,B)=B+\tfrac12[A,B]+P_{\ge3}(A,B),
\]
where every monomial of $P_{\ge3}$ has degree at least $3$ and contains $A$. In step three, $P(A,B)=B+\frac12[A,B]+\frac16[A,[A,B]]$.
\end{lemma}

\begin{proof}
Consider the map $\bar\rr\times\bar\rr\to\bar\n$, $(Y,Z)\mapsto\log\bigl(\exp(iY)\exp(Z)\bigr)$. Modulo $C^2(\bar\n)$ it is $(Y,Z)\mapsto iY+Z$. By the Baker--Campbell--Hausdorff formula, modulo $C^{j+1}(\bar\n)$ it is $iY+Z$ plus a polynomial in the classes of $Y$ and $Z$ modulo $C^j$. Since $\bar\n=\bar\rr\oplus i\bar\rr$, induction on $j$ shows that the map is bijective, which gives existence and uniqueness. For the formula, let $\mathfrak L$ be the free real Lie algebra on two letters $a,b$, truncated in degrees above the step $m$, and $\mathfrak L_\C$ its complexification, with real form $\mathfrak L$. The same induction, in $\mathfrak L_\C$ graded by degree, gives a unique $y\in\mathfrak L$ with $\log(\exp(-iy)\exp(a+ib))\in\mathfrak L$: taking imaginary parts of the Baker--Campbell--Hausdorff series degree by degree determines the homogeneous parts of $y$ one at a time as real Lie polynomials in $a$ and $b$. Put $P=y$. Evaluating $a\mapsto A$, $b\mapsto B$ is a homomorphism of real Lie algebras that maps $\mathfrak L$ into $\bar\rr$. By uniqueness, $Y(\exp(A+iB))=P(A,B)$. The degree-one part of $P$ is $b$, and every Lie monomial of degree at least $2$ in $b$ alone vanishes. Consequently every monomial of $P$ of degree at least $2$ contains $a$. In degree two, $0=-y_2+\frac12\Ima[-iB,A]$, that is, $y_2=\frac12[A,B]$. In step three, the degree-three terms are as follows. The term $\frac12[-iy_2,A]$ contributes $-\frac12[y_2,A]=\frac14[A,[A,B]]$, the term $\frac1{12}[-iB,[-iB,A]]$ is real, and $\frac1{12}[A+iB,[A+iB,-iB]]$ has imaginary part $-\frac1{12}[A,[A,B]]$. Hence $y_3=\frac16[A,[A,B]]$.
\end{proof}

\emph{Coordinates as monomials.} Suppose $Y=\sum_\nu y_\nu$, with $y_\nu\in U_\nu$. By Lemma~\ref{lem:coset3}, the coordinate
\begin{equation}\label{eq:curvegen}
Y\Bigl(\exp\bigl(i\textstyle\sum_\nu E_\nu y_\nu\bigr)\,r_0\Bigr)=P\Bigl(-\textstyle\sum_\nu\Ima(E_\nu)\,y_\nu,\ \sum_\nu\Rea(E_\nu)\,y_\nu\Bigr)
\end{equation}
is $\sum_\nu\Rea(E_\nu)y_\nu$ plus a sum of Lie monomials in the $y_\nu$ of degree at least $2$. A monomial in $y_{\nu_1},\dots,y_{\nu_d}$ has weight $\nu_1+\dots+\nu_d$, and its coefficient is a constant times a product of real or imaginary parts of $E_{\nu_1},\dots,E_{\nu_d}$. Since weights add, this coefficient has modulus at most a constant times $|E_{\nu_1+\dots+\nu_d}|$. The degree-two part is $\frac12\sum_{\lambda<\mu}\Ima(\overline{E_\lambda}E_\mu)[y_\lambda,y_\mu]$. Since $\Ima E_0=0$, every monomial of degree at least $2$ contains a component $y_\nu$ with $\nu\neq0$.

\begin{proposition}\label{prop:step3}
In the setting of this subsection, every psh function on $X$ is constant.
\end{proposition}

\begin{proof}
Let $u$ be an $R$-invariant psh function on $X$.

\emph{Monodromy and exhaustion.} By \eqref{eq:rightmult} with $m_\delta=1$ and Lemma~\ref{lem:coset3}, right multiplication by $(\delta,1)$ is $(t,Y)\mapsto(t+\delta,d\rho(\delta)^{-1}Y)$, and $d\rho(\delta)^{-1}=e^{-\nu(\delta)}$ on $U_\nu$. The function $\varrho(t,Y)=\sum_\nu e^{2\Rea\nu(t)}|Y_\nu|^2$ is invariant, and the proof of Lemma~\ref{lem:exhaustion} shows that it is a proper continuous function on $X$.

\emph{Curves.} Let $q=(t_0,F_0)$ with $Y(F_0M)=\sum_\nu y_\nu$, so that $F_0M=\exp(i\sum_\nu y_\nu)\,r_0$ with $r_0\in\bar R$. As in the proof of Lemma~\ref{lem:curves}, the holomorphic map $s\mapsto\exp\bigl(i\sum_\nu E_\nu(s)y_\nu\bigr)r_0$ lifts to a holomorphic map $\psi\colon\C\to\C^k\times N$ with $\psi(0)=q$ and $t(\psi(s))=t_0+as$, and $Y(\psi(s))$ is given by \eqref{eq:curvegen}. By the estimate above, the $U_\nu$-component of $Y(\psi(s))$ has norm at most $C|E_\nu(s)|$, with $C$ depending only on $q$. Its weight in $\varrho$ is $e^{2\Rea\nu(t_0)}|E_\nu(s)|^{-2}$. Hence $\varrho\circ\psi$ is bounded, and $u$ is constant along $\psi$, by fact~(i). We call the passage from $q$ to $\psi(1)$ a \emph{move} with parameter $a$. For a weight $\lambda\neq0$ we choose $a$ with $\Ima\lambda(a)=\pi/2$; then $E_\lambda(1)$ and $E_{-\lambda}(1)=E_\lambda(1)^{-1}$ are purely imaginary, and $E_0=1$.

\emph{Killing.} We show that every point $q$ is joined by finitely many moves to a point with $Y\in U_0$. Suppose that the components of $Y(q)$ of non-zero weight lie in $C^\ell$. In \eqref{eq:curvegen}, every monomial of degree at least $2$ contains a component of non-zero weight, hence lies in $C^{\ell+1}$. Thus, modulo $C^{\ell+1}$, a move with $\Ima\lambda(a)=\pi/2$ multiplies the component of weight $\lambda$ by $\Rea E_\lambda(1)=0$ and every other component by a real number. Doing this for each non-zero weight of $C^\ell/C^{\ell+1}$ in turn gives a point whose components of non-zero weight lie in $C^{\ell+1}$. Induction on $\ell$ gives the claim, since $C^{m+1}=0$. At a point with $Y\in U_0$, every move leaves $Y$ unchanged, while $t_0+as$ is arbitrary. Hence there is a function $f$ on $U_0$ with $u=f(Y)$ wherever $Y\in U_0$, and $u(q)=f(w)$ for the point $w$ reached from $q$.

\emph{Induction.} We show by downward induction on $j$ that $f(w+z)=f(w)$ for all $w\in U_0$ and $z\in F_j$. For $j=m+1$ there is nothing to prove. Assume it for $j+1$, where $j\ge2$. Since $C^j=[\bar\rr,C^{j-1}]$, and $C^{j-1}$ is graded, the weight-$0$ part of $C^j$ is $\sum_\lambda[U_\lambda,U_{-\lambda}\cap C^{j-1}]$. The term with $\lambda=0$ lies in $[C^2,C^{j-1}]\subset C^{j+1}$. Hence
\[
F_j=F_{j+1}+\sum_{\lambda\neq0}\,[U_\lambda,\ U_{-\lambda}\cap C^{j-1}],
\]
and it suffices to show that $f$ is invariant under translation by $[U,V]$, for $\lambda\neq0$, $U\in U_\lambda$, and $V\in U_{-\lambda}\cap C^{j-1}$.

Let $w_0\in U_0$. Lift the disc $s\mapsto\bigl(t_0,\exp(s(iU+V))\exp(iw_0)\,r_0\bigr)$ to a holomorphic disc $\phi$ in $\C^k\times N$, as before. Let $\phi(s)$ be followed by a move with $\Ima\lambda(a)=\pi/2$, and then by the moves of the killing step.

To keep track of the coordinates we compute in a free Lie algebra. Let $\mathfrak L$ be the free real Lie algebra on letters $\mathsf u,\mathsf v,\mathsf w$, divided by all brackets of degree greater than $m$; it is nilpotent and finite-dimensional. Let $\pi\colon\mathfrak L\to\bar\rr$ be the homomorphism with $\pi(\mathsf u)=U$, $\pi(\mathsf v)=V$, $\pi(\mathsf w)=w_0$. A Lie monomial with $n_u$ letters $\mathsf u$, $n_v$ letters $\mathsf v$, and $n_w$ letters $\mathsf w$ has \emph{charge} $n_u-n_v$ and \emph{depth} $n_u+(j-1)n_v+2n_w$, and $\pi$ maps it into $U_{(n_u-n_v)\lambda}\cap C^{\text{depth}}$. For $x\in\mathfrak L$ write $x=\sum_c x_c$ by charge. Given a move with parameter $a$, put $e_c=E_{c\lambda}(1)$ and define the formal move
\[
x\longmapsto P\Bigl(-\textstyle\sum_c\Ima(e_c)\,x_c,\ \sum_c\Rea(e_c)\,x_c\Bigr),
\]
with the universal polynomial $P$ of Lemma~\ref{lem:coset3}. Since the forms $c\lambda$ are distinct, the weight-$c\lambda$ component of $\pi(x)$ is $\pi(x_c)$, and by \eqref{eq:curvegen} the actual move takes $\pi(x)$ to $\pi$ of the formal move of $x$. By Lemma~\ref{lem:coset3}, the coordinate of $\phi(s)$ is $\pi(x(s))$ for an element $x(s)\in\mathfrak L$ obtained by the same formulas, and every later coordinate is $\pi$ of the corresponding formal image of $x(s)$. In $\mathfrak L$ the coefficients of $\mathsf u$, $\mathsf v$, $\mathsf w$, and of $[\mathsf u,\mathsf v]$ are well defined, because the part of $\mathfrak L$ with $n_u=n_v=1$ and $n_w=0$ is spanned by $[\mathsf u,\mathsf v]$.
\begin{itemize}
\item At $\phi(s)$, with $s=\sigma+i\tau$, the element is $\exp(A+iB)\,r_0$ with $A=\sigma V-\tau U+\dots$ and $B=\sigma U+\tau V+w_0+\dots$, where the dots are monomials containing $w_0$ and $U$ or $V$; the same holds for $x(s)$ in $\mathfrak L$. By Lemma~\ref{lem:coset3}, the degree-one part of $x(s)$ is $\sigma\mathsf u+\tau\mathsf v+\mathsf w$, and the coefficient of $[\mathsf u,\mathsf v]$ is that of $\frac12[\sigma\mathsf v-\tau\mathsf u,\sigma\mathsf u+\tau\mathsf v]$, namely $-\frac12|s|^2$.
\item Under a formal move, the letters $\mathsf u,\mathsf v,\mathsf w$ in degree one are multiplied by the real numbers $\Rea e_1$, $\Rea e_{-1}$, and $1$, and the coefficient of $[\mathsf u,\mathsf v]$ changes by $\frac12\Ima(\overline{e_1}e_{-1})$ times the product of the coefficients of $\mathsf u$ and $\mathsf v$, since all other contributions have degree at least $3$.
\item The first move kills the coefficients of $\mathsf u$ and $\mathsf v$, and does not change that of $[\mathsf u,\mathsf v]$, because $\overline{e_1}e_1^{-1}=-1$. The coefficient of $\mathsf w$ stays $1$. From then on the coefficients of $\mathsf u$ and $\mathsf v$ remain $0$, and that of $[\mathsf u,\mathsf v]$ remains $-\frac12|s|^2$.
\end{itemize}
Let $x_{\rm end}$ be the final element. Its charge-$0$ part is $\mathsf w-\frac12|s|^2[\mathsf u,\mathsf v]$ plus monomials of charge $0$ and depth at least $j+1$: a monomial of charge $0$ has $n_u=n_v$, and unless it is $\mathsf w$ or a multiple of $[\mathsf u,\mathsf v]$ it has $n_u=n_v\ge2$, or $n_u=n_v=1$ and $n_w\ge1$, or $n_u=n_v=0$ and $n_w\ge2$ (in which case it vanishes). Lying in $U_0$, the final coordinate equals $\pi$ of the charge-$0$ part of $x_{\rm end}$, and it lies in $w_0-\frac12|s|^2[U,V]+F_{j+1}$. By the induction hypothesis,
\[
u(\phi(s))=f\bigl(w_0-\tfrac12|s|^2[U,V]\bigr).
\]
The left side is subharmonic or $\equiv-\infty$ in $s$ and depends only on $|s|$. By fact~(iii), $f(w_0)\le f(w_0-\frac12h^2[U,V])$ for $h\ge0$, and replacing $V$ by $-V$ gives the other sign. Thus every point of the line $w_0+\R[U,V]$ is a minimum of $f$ on that line, and $f$ is constant along it. This completes the induction. For $j=2$ it gives that $f$ is constant on $U_0=F_2$. Hence $u$ is constant.
\end{proof}

\begin{remark}
The induction is needed from step four on. In the disc above, the part of $Y(\phi(s))$ of degree one in each of $U$, $V$, and $w_0$ is $-\frac{\sigma\tau}3\bigl([U,[V,w_0]]+[V,[U,w_0]]\bigr)$, which has weight $0$. Therefore the weight-$0$ coordinate of $\phi(s)$ does not depend on $|s|$ alone. Such terms lie in $F_{j+1}$ and are absorbed by the induction hypothesis. In step three they lie in $C^4=0$, and since $[U_0,U_0]\subset C^4=0$ one has $F_2=\sum_{\lambda\ne0}[U_\lambda,U_{-\lambda}]$. The case $j=2$, with $V$ ranging over all of $U_{-\lambda}$, already suffices.
\end{remark}

\subsection{Proof of Theorem~\ref{thm:B} and the Corollary}
(a) is Proposition~\ref{prop:plh}(1). In (b), if $0$ is a weight on $\bar\n/[\bar\n,\bar\n]$, Proposition~\ref{prop:plh}(2) gives a non-constant pluriharmonic function. If not, then by Lemma~\ref{lem:R-average} it suffices to show that every $R$-invariant psh function $u$ on $X$ is constant. If $N$ has step at most two, then by Lemmas~\ref{lem:kill} and~\ref{lem:psh-discs}, $u(q)=f(\cdot)$ takes the same value at every point $q$; that is, $u$ is constant. If $N$ has step at least three, then $\Gamma$ splits by hypothesis, and $u$ is constant by Proposition~\ref{prop:step3}.

For the Corollary: (1) If $X$ carries no non-constant pluriharmonic function, then $\Delta$ is a lattice by Proposition~\ref{prop:plh}(1), and $0$ is not a weight on $\bar\n/[\bar\n,\bar\n]$ by Proposition~\ref{prop:plh}(2). The monodromy eigenvalues $e^{\nu(\delta)}$ are real by \S\ref{subsec:weights}. For a weight $\nu\neq0$, Lemma~\ref{lem:realweights}(1) gives $\delta$ with $|e^{\nu(\delta)}|\neq1$. (2) If $\Delta$ is not a lattice, both kinds of functions exist by (a). Otherwise this is (b). \qed

\begin{remark}
For abelian $N$ we have $\bar{\mathfrak z}=0$, the discs are not needed, and the condition reads: no non-zero $\C$-linear form that is real on $\Gamma_N$ is fixed by the monodromy. Theorem~\ref{thm:B}(b) then says that $X$ carries a non-constant psh function exactly when it carries a pluriharmonic one of the form $\Ima\ell(F)-\Rea\varphi(t)$.
\end{remark}

\begin{remark}
Proposition~\ref{prop:plh} holds in every step and for non-split $\Gamma$: its proof uses only (R) and \S\ref{subsec:weights}. For non-split $\Gamma$ in step at least three, Theorem~\ref{thm:B}(b) is open (Section~\ref{sec:open}).
\end{remark}

\section{Pseudoconcavity for fibers of step two: proof of Theorem~\ref{thm:C}}\label{sec:pc}

Throughout this section $N$ has step at most two, $\Delta$ is a lattice, and (W) holds. By Proposition~\ref{prop:normalform} we may assume that $\Gamma$ is in normal form. We use the grading $\bar\rr=\bigoplus_\nu U_\nu$ and the complement $\bar{\mathfrak v}$ of Lemma~\ref{lem:graded}, and write $\bar{\mathfrak v}_\nu$ and $\bar{\mathfrak z}_\mu=\bar{\mathfrak z}\cap U_\mu$ for the weight spaces, each with a Euclidean norm. Let $\ell\colon\C^k\to\bar{\mathfrak z}_0$ be the $\R$-linear extension of the homomorphism $u$ of Proposition~\ref{prop:normalform}; $\ell=0$ if $\Gamma$ splits.

\subsection{Coordinates and the exhaustion}
On $\bar N$ we use the holomorphic coordinates $g=\exp(w_{\mathfrak z})\exp(w_{\mathfrak v})$ with $w_{\mathfrak v}\in\bar{\mathfrak v}\otimes\C$ and $w_{\mathfrak z}\in\bar{\mathfrak z}\otimes\C$. Real and imaginary parts are taken with respect to $\bar{\mathfrak v}$ and $\bar{\mathfrak z}$. Write $Y=Y_{\mathfrak v}+Y_{\mathfrak z}$. Since $w_{\mathfrak z}$ is central, $g=\exp(w_{\mathfrak z}+w_{\mathfrak v})$, and Lemma~\ref{lem:coset}(1) gives
\begin{equation}\label{eq:coset2}
Y_{\mathfrak v}=\Ima w_{\mathfrak v},\qquad
Y_{\mathfrak z}=\Ima w_{\mathfrak z}+q(w_{\mathfrak v}),\qquad q(w):=-\tfrac12\bigl[\Ima w,\Rea w\bigr]=\tfrac i4[w,\bar w].
\end{equation}
Thus $Y_{\mathfrak v}$ is pluriharmonic, while $Y_{\mathfrak z}$ has the $\bar{\mathfrak z}$-valued Levi form
\begin{equation}\label{eq:leviq}
\mathcal L_{Y_{\mathfrak z}}(h)=\mathcal L_q(h_{\mathfrak v})=-\tfrac12\bigl[\Ima h_{\mathfrak v},\Rea h_{\mathfrak v}\bigr],
\end{equation}
where $h_{\mathfrak v}$ is the $\bar{\mathfrak v}\otimes\C$-component of $h$. All functions below are functions of $(t,FM)\in\C^k\times\bar N$, and the projection $\C^k\times N\to\C^k\times\bar N$ is a holomorphic submersion, and we may compute Levi forms on $\C^k\times\bar N$.

Fix constants $\theta,\kappa>0$ and put
\[
\varrho(t,Y)=\sum_{\nu}e^{2\Rea\nu(t)}\,|Y_{\mathfrak v,\nu}|^2+\kappa\sum_{\mu\neq0}e^{2\Rea\mu(t)}\,|Y_{\mathfrak z,\mu}|^2+\theta\,\bigl|Y_{\mathfrak z,0}-\ell(t)\bigr|^2,
\]
where $\nu$ runs over the weights on $\bar{\mathfrak v}$ (all non-zero by (W)) and $\mu$ over the weights on $\bar{\mathfrak z}$. This is the exhaustion of Lemma~\ref{lem:exhaustion}, with the central term of weight $0$ scaled by $\theta$ and those of non-zero weight scaled by $\kappa$. By Proposition~\ref{prop:normalform}(3) it is $\Gamma$-invariant, and by the proof of Lemma~\ref{lem:exhaustion} it is a proper exhaustion of $X$. For fixed $t$ it is a positive definite quadratic function of $Y$, and $F\mapsto Y(FM)$ is a submersion. Hence $d\varrho\neq0$ wherever $\varrho>0$. Fix $R_0>0$, to be chosen, and put $Z=\{\varrho<R_0\}$, a non-empty relatively compact open subset of $X$.

\subsection{Negative Levi directions}

\begin{lemma}[Coupled directions]\label{lem:coupled}
Let $a\in\C^k$ satisfy $\nu(a)\neq0$ for every non-zero weight $\nu$ on $\bar\n$, and put $\sigma_\nu=\nu(a)\in\C$. Let $C_b\ge0$ be such that $|[x,y]|\le C_b|x||y|$ for all $x\in\bar{\mathfrak v}_\lambda$, $y\in\bar{\mathfrak v}_{\lambda'}$, and all weights $\lambda,\lambda'$, and let $N_{\mathfrak v}\ge1$ be at least the number of weights on $\bar{\mathfrak v}$. Suppose that $\kappa R_0C_b^2N_{\mathfrak v}^2<1$. Let $p\in\partial Z$, and suppose that some component of non-zero weight, $Y_{\mathfrak v,\nu}$ or $Y_{\mathfrak z,\mu}$ with $\mu\neq0$, is non-zero at $p$. Then there is $h$ with $\partial\varrho_p(h)=0$ and $\mathcal L_\varrho(p;h)<0$.
\end{lemma}

Such an $a$ exists, since it only has to avoid finitely many proper complex hyperplanes. The numbers $\sigma_\nu$ need not be real. The bracket maps $\bar{\mathfrak v}_\lambda\times\bar{\mathfrak v}_{\lambda'}$ into $\bar{\mathfrak z}_{\lambda+\lambda'}$ by Lemma~\ref{lem:graded}(1), since $\bar{\mathfrak z}$ contains all brackets.

\begin{proof}
We write $t$, $Y_\nu:=Y_{\mathfrak v,\nu}$, $Y_{\mathfrak z,\mu}$ and $Y_{\mathfrak z,0}-\ell(t)$ for the values at $p$, and put
\[
A_\nu=e^{\Rea\nu(t)}|Y_\nu|,\qquad A_{\mathfrak z,\mu}=\sqrt\kappa\,e^{\Rea\mu(t)}|Y_{\mathfrak z,\mu}|\quad(\mu\neq0),
\]
so that $A_\nu^2$ and $A_{\mathfrak z,\mu}^2$ are the values at $p$ of the corresponding terms of $\varrho$. In particular $A_{\mathfrak z,\mu}^2\le\varrho(p)=R_0$. We take $h=(a,\,h_{\mathfrak v},\,h_{\mathfrak z})$, where $h_{\mathfrak v}$ has the components
\[
h_{\mathfrak v,\nu}=-i\,\sigma_\nu\,Y_\nu\in\bar{\mathfrak v}_\nu\otimes\C,
\]
and $h_{\mathfrak z}\in\bar{\mathfrak z}\otimes\C$ is chosen below. We compute $\varrho$ along the complex line $\zeta\mapsto p+\zeta h$.

\emph{The base and $\bar{\mathfrak v}$.} The function $\Rea\nu(t)$ changes by $\Rea(\sigma_\nu\zeta)$, and $Y_{\mathfrak v,\nu}=\Ima w_{\mathfrak v,\nu}$ changes by $\Ima(\zeta h_{\mathfrak v,\nu})=-\Rea(\sigma_\nu\zeta)\,Y_\nu$. Hence the $\nu$-th term of $\varrho$ is exactly $A_\nu^2f(\Rea(\sigma_\nu\zeta))$, where $f(x)=e^{2x}(1-x)^2$.

\emph{The center.} The form $q$ is Hermitian, $q(w)=\frac i4[w,\bar w]$. Therefore
\[
q(w_{\mathfrak v}+\zeta h_{\mathfrak v})=q(w_{\mathfrak v})+B(\zeta)+|\zeta|^2q(h_{\mathfrak v}),
\]
with $B\colon\C\to\bar{\mathfrak z}$ real-linear. The function $\Ima w_{\mathfrak z}$ changes by $\Ima(\zeta h_{\mathfrak z})$, and $\ell(t)$ changes by the real-linear map $\zeta\mapsto\ell(\zeta a)$. Every real-linear map $\C\to\bar{\mathfrak z}$ has the form $\zeta\mapsto\Ima(\zeta h_{\mathfrak z})$ for a unique $h_{\mathfrak z}$. We choose $h_{\mathfrak z}$ so that, along the line,
\begin{equation}\label{eq:coupled-z}
\begin{aligned}
Y_{\mathfrak z,\mu}&=\bigl(1-\Rea(\sigma_\mu\zeta)\bigr)Y_{\mathfrak z,\mu}(p)+|\zeta|^2q(h_{\mathfrak v})_\mu\qquad(\mu\neq0),\\
Y_{\mathfrak z,0}-\ell(t)&=\bigl(Y_{\mathfrak z,0}-\ell(t)\bigr)(p)+|\zeta|^2q(h_{\mathfrak v})_0 .
\end{aligned}
\end{equation}

\emph{The quadratic term.} We have $\Rea h_{\mathfrak v,\nu}=\Ima(\sigma_\nu)\,Y_\nu$ and $\Ima h_{\mathfrak v,\nu}=-\Rea(\sigma_\nu)\,Y_\nu$. Expanding the bracket and using its antisymmetry,
\begin{equation}\label{eq:coupled-q}
q(h_{\mathfrak v})=-\tfrac12\bigl[\Ima h_{\mathfrak v},\Rea h_{\mathfrak v}\bigr]=\tfrac14\sum_{\lambda,\lambda'}\Ima\bigl(\bar\sigma_\lambda\sigma_{\lambda'}\bigr)\,[Y_\lambda,Y_{\lambda'}],
\end{equation}
the sum over ordered pairs of weights on $\bar{\mathfrak v}$. The term for $(\lambda,\lambda')$ lies in $\bar{\mathfrak z}_{\lambda+\lambda'}$. The weight-$0$ part therefore comes from the pairs with $\lambda'=-\lambda$, and for these $\sigma_{\lambda'}=-\sigma_\lambda$, so that $\Ima(\bar\sigma_\lambda\sigma_{\lambda'})=-\Ima|\sigma_\lambda|^2=0$. Hence $q(h_{\mathfrak v})_0=0$, and by \eqref{eq:coupled-z} the $\theta$-term of $\varrho$ is constant along the line.

\emph{First and second derivatives.} We have $f(0)=1$, $f'(0)=0$, and $f''(0)=-2$. For a function of the form $g(\Rea(\sigma\zeta))$, $\partial/\partial\zeta=\frac12\sigma g'$ and $\partial^2/\partial\zeta\partial\bar\zeta=\frac14|\sigma|^2g''$. Hence each term $A_\nu^2f(\Rea(\sigma_\nu\zeta))$ has $\partial$-derivative $0$ and Levi form $-\frac12|\sigma_\nu|^2A_\nu^2$ at $\zeta=0$. By \eqref{eq:coupled-z}, the $\mu$-th central term with $\mu\neq0$ equals
\[
A_{\mathfrak z,\mu}^2f\bigl(\Rea(\sigma_\mu\zeta)\bigr)+2\kappa\,e^{2\Rea\mu(t)}\,|\zeta|^2g_\mu(\zeta)\,Y_{\mathfrak z,\mu}(p)\cdot q(h_{\mathfrak v})_\mu+O(|\zeta|^4),
\]
where $g_\mu(\zeta)=e^{2\Rea(\sigma_\mu\zeta)}\bigl(1-\Rea(\sigma_\mu\zeta)\bigr)$, so that $g_\mu(0)=1$. The middle term has $\partial$-derivative $0$ and Levi form $2\kappa e^{2\Rea\mu(t)}Y_{\mathfrak z,\mu}\cdot q(h_{\mathfrak v})_\mu$ at $\zeta=0$. Terms that vanish at $p$ are covered by these formulas, with $A=0$. Consequently $\partial\varrho_p(h)=0$ and
\begin{equation}\label{eq:coupled-levi}
\mathcal L_\varrho(p;h)=-\tfrac12\sum_\nu|\sigma_\nu|^2A_\nu^2-\tfrac12\sum_{\mu\neq0}|\sigma_\mu|^2A_{\mathfrak z,\mu}^2+2\kappa\sum_{\mu\neq0}e^{2\Rea\mu(t)}\,Y_{\mathfrak z,\mu}\cdot q(h_{\mathfrak v})_\mu .
\end{equation}

\emph{The cross term.} If $\lambda+\lambda'=\mu$, then $e^{\Rea\mu(t)}=e^{\Rea\lambda(t)}e^{\Rea\lambda'(t)}$. By \eqref{eq:coupled-q},
\[
2\kappa\,e^{2\Rea\mu(t)}\bigl|Y_{\mathfrak z,\mu}\cdot q(h_{\mathfrak v})_\mu\bigr|
\le\tfrac12\sqrt\kappa\,A_{\mathfrak z,\mu}\,C_b\sum_{\lambda+\lambda'=\mu}|\sigma_\lambda|A_\lambda\,|\sigma_{\lambda'}|A_{\lambda'} .
\]
Each ordered pair $(\lambda,\lambda')$ occurs for at most one $\mu$, and $A_{\mathfrak z,\mu}\le\sqrt{R_0}$. Summing over $\mu\neq0$ and using the Cauchy--Schwarz inequality, the last sum in \eqref{eq:coupled-levi} is at most
\[
\tfrac12\sqrt{\kappa R_0}\,C_b\Bigl(\sum_\lambda|\sigma_\lambda|A_\lambda\Bigr)^2\le\tfrac12\sqrt{\kappa R_0}\,C_bN_{\mathfrak v}\sum_\lambda|\sigma_\lambda|^2A_\lambda^2
\]
in absolute value. Therefore
\[
\mathcal L_\varrho(p;h)\le-\tfrac12\bigl(1-\sqrt{\kappa R_0}\,C_bN_{\mathfrak v}\bigr)\sum_\nu|\sigma_\nu|^2A_\nu^2-\tfrac12\sum_{\mu\neq0}|\sigma_\mu|^2A_{\mathfrak z,\mu}^2 .
\]
Both coefficients are negative by the hypothesis on $\kappa R_0$. By assumption some $A_\nu$ or some $A_{\mathfrak z,\mu}$ with $\mu\ne0$ is non-zero, and the corresponding $\sigma$ is non-zero by the choice of $a$. Hence $\mathcal L_\varrho(p;h)<0$.
\end{proof}

\begin{lemma}[Bracket directions]\label{lem:bracket}
Suppose that $\bar{\mathfrak z}_0\neq0$, and let
\[
m_{\mathfrak z}:=\min_{\hat z}\ \max\bigl\{\hat z\cdot[Q,P]:\ Q\in\bar{\mathfrak v}_\lambda,\ P\in\bar{\mathfrak v}_{-\lambda},\ |Q|=|P|=1,\ \lambda\neq0\bigr\},
\]
the minimum over unit vectors $\hat z\in\bar{\mathfrak z}_0$. Then $m_{\mathfrak z}>0$. If $\theta R_0m_{\mathfrak z}^2>1$, the following holds. Let $p\in\partial Z$ be a point at which every component of non-zero weight vanishes. Then there is $h$ with $\partial\varrho_p(h)=0$ and $\mathcal L_\varrho(p;h)<0$.
\end{lemma}

\begin{proof}
By Lemma~\ref{lem:graded}(3), for every unit vector $\hat z\in\bar{\mathfrak z}_0$ some bracket $[Q,P]$ has $\hat z\cdot[Q,P]\ne0$, and replacing $P$ by $-P$ makes it positive. The maximum is continuous in $\hat z$, and the unit sphere is compact. Hence $m_{\mathfrak z}>0$.

At $p$ we have $\varrho(p)=\theta|Y_{\mathfrak z,0}-\ell(t)|^2=R_0$. Put $\hat z=(Y_{\mathfrak z,0}-\ell(t))/|Y_{\mathfrak z,0}-\ell(t)|$ at $p$, and choose $\lambda$, $Q$, $P$ as above with $\hat z\cdot[Q,P]\ge m_{\mathfrak z}$. For $\alpha,\beta>0$ take $h=(0,\ \beta P+i\alpha Q,\ h_{\mathfrak z})$, with $h_{\mathfrak z}$ chosen so that $\partial Y_{\mathfrak z}(h)=0$; this is possible because $\partial Y_{\mathfrak z}(h)=\frac1{2i}h_{\mathfrak z}+\partial q(h_{\mathfrak v})$. At $p$ every term of $\varrho$ except the last has a vanishing component, and for a term $c|f|^2$ with $f(p)=0$ and $f$ real we have $\partial(c|f|^2)_p=0$ and $\mathcal L_{c|f|^2}(p;h)=2c|\partial f(h)|^2$. The last term has $\partial=2\theta(Y_{\mathfrak z,0}-\ell)\cdot\partial Y_{\mathfrak z,0}(h)=0$, since $h$ has no $t$-component. Hence $\partial\varrho_p(h)=0$. Using $\partial(\Ima w)(h)=h/(2i)$, \eqref{eq:leviq}, and the pluriharmonicity of $\ell(t)$,
\[
\mathcal L_\varrho(p;h)=\tfrac12\bigl(e^{2s}\alpha^2+e^{-2s}\beta^2\bigr)-\theta\,\alpha\beta\,(Y_{\mathfrak z,0}-\ell(t))\cdot[Q,P],
\qquad s=\Rea\lambda(t_p),
\]
because $\Rea(-\lambda)(t_p)=-s$, and the bracket $[Q,P]$ has weight $0$. The choice $\alpha=e^{-s}$, $\beta=e^{s}$ gives $\mathcal L_\varrho(p;h)=1-\theta\,|Y_{\mathfrak z,0}-\ell(t)|\,\hat z\cdot[Q,P]\le1-\sqrt{\theta R_0}\,m_{\mathfrak z}<0$.
\end{proof}

\begin{proof}[Proof of Theorem~\ref{thm:C}]
(i)$\Rightarrow$(ii) is (P1), (ii)$\Rightarrow$(iii) is trivial, and (iii)$\Rightarrow$(iv) is Proposition~\ref{prop:plh}(2). For (iv)$\Rightarrow$(i), fix $\theta>0$, and choose $a$, $C_b$, and $N_{\mathfrak v}$ as in Lemma~\ref{lem:coupled}; they depend only on $\rho$ and $\bar\n$. Choose $R_0$ with $\theta R_0m_{\mathfrak z}^2>1$; if $\bar{\mathfrak z}_0=0$, any $R_0>0$ will do, since then every point of $\partial Z$ has a non-zero component of non-zero weight. Then choose $\kappa>0$ with $\kappa R_0C_b^2N_{\mathfrak v}^2<1$. The condition of Lemma~\ref{lem:bracket} does not involve $\kappa$. In its proof the central terms of non-zero weight vanish at $p$ to second order along $h$, since $\partial Y_{\mathfrak z}(h)=0$; they therefore contribute nothing to $\partial\varrho_p(h)$ or to $\mathcal L_\varrho(p;h)$. Every $p\in\partial Z$ satisfies the hypothesis of Lemma~\ref{lem:coupled} or of Lemma~\ref{lem:bracket}. By Lemma~\ref{lem:discs} with $m=1$, $Z$ is pseudoconcave in $X$, and hence so is $X$.
\end{proof}

\begin{rem}\label{rem:Re}
\begin{enumerate}[\rm(1)]
\item \emph{The constant $\kappa$.} If all $\sigma_\nu$ in Lemma~\ref{lem:coupled} are real, for instance when $k=1$ and all weights are real multiples of one linear form, then $q(h_{\mathfrak v})=0$ by \eqref{eq:coupled-q}, and the lemma holds for every $\kappa>0$. In general, brackets of fiber directions whose weights have non-real ratio give the cross term in \eqref{eq:coupled-levi}. It is cubic in the amplitudes, while the main term is quadratic, and it is absorbed by taking $\kappa R_0$ small. The cross term with the central coordinates of weight $0$ vanishes identically. This does not conflict with Lemma~\ref{lem:bracket}, which needs $\theta R_0$ large.
\item For abelian $N$ there are no central terms, the constant $\kappa$ plays no role, and Theorem~\ref{thm:C} is contained in Theorem~\ref{thm:abelian}.
\item \emph{Higher step.} In step at least three the coset coordinates of the deeper layers acquire iterated brackets (Lemma~\ref{lem:coset3}), and Lemma~\ref{lem:bracket} would have to be applied by downward induction along the lower central series, as in Subsection~\ref{subsec:step3}. We have not carried this out.
\end{enumerate}
\end{rem}

\begin{example}[A non-split lattice over $\C\ltimes\Heis_3(\C)$]\label{ex:nonsplit-heis}
Let $\n$ have basis $e_1,e_2,e_3$ with $[e_1,e_2]=e_3$, let $A=\left(\begin{smallmatrix}2&1\\1&1\end{smallmatrix}\right)$, with eigenvalues $\varepsilon^{\pm1}$, $\varepsilon=(3+\sqrt5)/2$, and $c=\log\varepsilon$. Let $\rho(t)=\exp(tD)$, where $D$ acts on $\operatorname{span}(e_1,e_2)$ by $\log A$ and kills $e_3$; this is a derivation since $\operatorname{tr}\log A=0$. Then $\rho(1)$ is the automorphism induced by $A$, the weights are $\pm ct$ on the eigenvectors of $A$ and $0$ on $e_3$. Put $\tau=2\pi i/c$, so that $\rho(\tau)=1$, and $\Gamma_N=\{\exp(ae_1+be_2+\tfrac m2e_3):a,b,m\in\Z\}$, a lattice in $\Heis_3(\R)$ preserved by $\rho(1)$. For $\alpha\in\R$ let
\[
\Gamma_\alpha=\bigl\{(m+n\tau,\ \exp(in\alpha e_3)\,g):\ m,n\in\Z,\ g\in\Gamma_N\bigr\}.
\]
Since $e_3$ is central and fixed by $\rho$, and $\rho(n\tau)=1$, this is a discrete subgroup, and $\Gamma_0=\Delta\ltimes\Gamma_N$ with $\Delta=\Z+\Z\tau$ is split. Here $R=\Heis_3(\R)$ and $M=1$, which gives (R), and (W) holds. The homomorphism of Proposition~\ref{prop:normalform} is $u(m+n\tau)=n\alpha e_3$. By Theorem~\ref{thm:C}, $X_\alpha=G/\Gamma_\alpha$ is pseudoconcave, with the explicit exhaustion
\[
\varrho=e^{2c\Rea t}|Y_+|^2+e^{-2c\Rea t}|Y_-|^2+\theta\,\Bigl|Y_3-\frac{\alpha c}{2\pi}\Ima t\Bigr|^2 ,
\]
where $Y_\pm$ are the coset coordinates along the eigenvectors of $A$ and $Y_3$ the one along $e_3$. It has no non-constant psh function, and it is non-compact.

\emph{Splitting.} Put $\lambda=\alpha c/2\pi$, so that $\lambda\tau=i\alpha$, and $A_\mu=\{(t,\exp(\mu te_3))\}$ for $\mu\in\C$. Since $e_3$ is central and fixed by $\rho$, $A_\mu$ is a subgroup complementary to $N$, and its elements act on $N$ by $\rho$. As in Remark~\ref{rem:nonsplit}(1), $\Gamma_\alpha$ splits modulo $R$ over $A_\lambda$: indeed $(m+n\tau,\exp(in\alpha e_3))=(m+n\tau,\exp(\lambda(m+n\tau)e_3))\cdot(0,\exp(-\lambda me_3))$ with $\exp(-\lambda me_3)\in R$. If $\alpha\in\frac\pi c\Z$, then $\lambda\in\frac12\Z$, so $\exp(\lambda me_3)\in\Gamma_N$, and $\Gamma_\alpha=(\Gamma_\alpha\cap A_\lambda)\ltimes\Gamma_N$ splits over $A_\lambda$.

Now let $\alpha\notin\frac\pi c\Z$. Then $\Gamma_\alpha$ splits over no complement of $N$ in $G$. First, every complement is conjugate in $N$ to some $A_\mu$. Its Lie algebra is spanned by $D'+X_0$, where $D'$ generates the factor $\C$ and $X_0\in\n$. For $W\in\operatorname{span}(e_1,e_2)$, $\Ad(\exp W)(D'+X_0)$ equals $D'+X_0-DW$ modulo $\C e_3$, and $D$ is invertible on $\operatorname{span}(e_1,e_2)$. Second, suppose that for some $n_0=\exp(w+w_3e_3)$, with $w\in\operatorname{span}(e_1,e_2)$, the group $n_0^{-1}\Gamma_\alpha n_0$ contains $(\delta,\exp(\mu\delta e_3))$ for every $\delta\in\Delta$. Then $n_0(\delta,\exp(\mu\delta e_3))n_0^{-1}=(\delta,\exp(\mu\delta e_3)\,n_0\,\rho(\delta)(n_0)^{-1})\in\Gamma_\alpha$. For $\delta=1$ this gives $\exp(\mu e_3)\,n_0\,\rho(1)(n_0)^{-1}=\exp\bigl((1-A)w+(\mu-\tfrac12\omega(w,Aw))e_3\bigr)\in\Gamma_N$, where $[w,w']=\omega(w,w')e_3$. Since $1-A\in GL(2,\Z)$, $w\in\Z e_1+\Z e_2$, so $\omega(w,Aw)\in\Z$ and $\mu\in\frac12\Z$. For $\delta=\tau$ it gives $(\tau,\exp(\mu\tau e_3))\in\Gamma_\alpha$, that is, $\mu\tau-i\alpha\in\frac12\Z$. Since $\mu$ is real, $\alpha=2\pi\mu/c\in\frac\pi c\Z$, a contradiction.
\end{example}

\subsection{Necessary conditions from abelian quotients}
In any step, pseudoconcavity passes to quotients and gives necessary conditions that do not use splitting.

\begin{proposition}\label{prop:necessary}
Let $G=\C^k\ltimes_\rho N$ with $N$ simply connected nilpotent of any step, and the image $\Delta$ of $\Gamma$ in $\C^k$ a lattice. Let $H\subset N$ be a closed connected complex subgroup, normal in $G$, with $[N,N]\subset H$ and $H\Gamma$ closed, and assume that $\rho$ induces a diagonalizable action on $\n/\h$. If $X$ is pseudoconcave, or merely has no non-constant pluriharmonic function, then $Y_H=G/H\Gamma$ is pseudoconcave and satisfies conditions {\rm(A1)} and {\rm(A2)} of Theorem~\ref{thm:abelian}.
\end{proposition}

\begin{proof}
$G/H=\C^k\ltimes(N/H)$ with $N/H$ abelian and simply connected. Since $H\Gamma$ is closed, the image of $\Gamma$ in $G/H$ is discrete, with image $\Delta$ in $\C^k$, and $Y_H$ is its quotient. Pluriharmonic functions on $Y_H$ pull back to $X$. Hence $Y_H$ has none that are non-constant, and Theorem~\ref{thm:abelian} gives (A1), (A2), and pseudoconcavity of $Y_H$.
\end{proof}

When $[N,N]\Gamma$ is closed (which need not be the case), $H=[N,N]$ gives conditions on the abelianized quotient: the real span of the image of $\Gamma_N$ in $\n/\h$ is the image of $\rr$, its largest complex subspace is the image of $\mathfrak m+\h$, and (A2) for $Y_H$ is exactly (W).

\section{Going up over a non-compact base: proof of Theorem~\ref{thm:E}}\label{sec:going-up}

\subsection{Setting}
$G=B\ltimes H$, where $B$ is a connected complex Lie group, $H\cong\C^n$ is abelian, and $\Ad(B)|_\h$ is diagonalizable. Thus $\h=\bigoplus_\omega\h_\omega$, where $\omega$ runs over finitely many holomorphic characters $\omega\colon B\to\C^*$ (the \emph{weights}), and $\Ad(b)$ acts on $\h_\omega$ by $\omega(b)$. The discrete subgroup splits, $\Gamma=\Gamma_B\ltimes\Gamma_H$ with $\Gamma_B\subset B$ and $\Gamma_H\subset H$. Put $X=G/\Gamma$, $Y=B/\Gamma_B$, and let $p\colon X\to Y$ be the projection, with fiber $H/\Gamma_H$. Let $W=\spanR\Gamma_H$ and $V=W\cap iW$; both are $\Ad(\Gamma_B)$-invariant. For a weight $\omega$ put $\lambda_\omega=d\log\omega$, a holomorphic $1$-form on $B$ invariant under left and right translations. It descends to a holomorphic $1$-form on $Y$, again denoted $\lambda_\omega$, which vanishes nowhere unless $\omega\equiv1$.

We use the global holomorphic coordinates $(b,F)\in B\times\h$, $g=b\exp F$. Right multiplication by $(\beta,\eta)\in\Gamma$ is
\begin{equation}\label{eq:gu-action}
(b,F)\longmapsto\bigl(b\beta,\ \Ad(\beta)^{-1}F+\eta\bigr).
\end{equation}
The hypotheses of Theorem~\ref{thm:E} are:
\begin{enumerate}
\item[(H1)] $W+iW=\h$;
\item[(H2)] no weight of $\Ad(B)$ on $\h/V$ is trivial;
\item[(Y)] $Y$ is pseudoconcave through a set $Z_Y=\{\varrho_Y<R_1\}$, relatively compact, with $d\varrho_Y\ne0$ and a negative Levi direction at every point of $\partial Z_Y$.
\end{enumerate}
In (H2), $V$ is a priori only $\Ad(\Gamma_B)$-invariant. It is $\Ad(B)$-invariant by Lemma~\ref{lem:char-modulus} below as soon as $Y$ carries no non-constant pluriharmonic function, which holds in both parts of Theorem~\ref{thm:E}. The weights in (H2) are therefore defined. For compact $Y$ we may take $Z_Y=Y$, with $\partial Z_Y=\emptyset$. The proofs of Theorem~\ref{thm:C} and of Theorem~\ref{thm:abelian} produce sets as in (Y).

\begin{lemma}[Characters are determined by their modulus on $\Gamma_B$]\label{lem:char-modulus}
Assume that $Y$ carries no non-constant pluriharmonic function; this holds if $Y$ is pseudoconcave, by (P1). If $\chi,\chi'\colon B\to\C^*$ are holomorphic characters with $|\chi|=|\chi'|$ on $\Gamma_B$, then $\chi=\chi'$. In particular distinct weights have distinct restrictions to $\Gamma_B$, every $\Ad(\Gamma_B)$-invariant subspace of $\h$ is $\Ad(B)$-invariant, and a non-trivial character satisfies $|\chi|\not\equiv1$ on $\Gamma_B$.
\end{lemma}

\begin{proof}
Put $\psi=\chi/\chi'$. Then $\log|\psi|$ is pluriharmonic on $B$, and $\log|\psi(b\beta)|=\log|\psi(b)|+\log|\psi(\beta)|=\log|\psi(b)|$ for $\beta\in\Gamma_B$. Therefore it descends to a pluriharmonic function on $Y$, which is constant. Hence $|\psi|\equiv|\psi(e)|=1$, and the holomorphic function $\psi$ of constant modulus on the connected group $B$ is constant, $\psi\equiv1$. Applied to two weights, this shows that distinct weights have distinct restrictions to $\Gamma_B$. Hence the weight spaces of $\Ad(\Gamma_B)$ are exactly those of $\Ad(B)$, which gives the statement on invariant subspaces. The last statement is the case $\chi'=1$.
\end{proof}

\subsection{Proof of Theorem~\ref{thm:E}}
\emph{Weights on $\h/W$.} Under (H1), multiplication by $i$ gives a $\Gamma_B$-equivariant real isomorphism $W/V\to\h/W$, $W/V$ is a real form of the complex $\Gamma_B$-module $\h/V$, and $(\h/W)\otimes_\R\C\cong\h/V$ as $\Gamma_B$-modules. If $Y$ has no non-constant pluriharmonic function, $V$ is $\Ad(B)$-invariant by Lemma~\ref{lem:char-modulus}, and $\Ad(B)$ acts on $\h/V$ with weights $\omega$. Write $L(\beta)$ for the map of $\h/W$ induced by $\Ad(\beta)$. The eigencharacters of $L(\Gamma_B)$ on $(\h/W)\otimes_\R\C$ are the restrictions $\omega|_{\Gamma_B}$ of the weights on $\h/V$. If $\eta$ is an eigencovector for $\omega$, then $\bar\eta$ is one for $\bar\omega|_{\Gamma_B}$, which is again a restricted weight $\omega'$. Since $|\omega'|=|\omega|$ on $\Gamma_B$, Lemma~\ref{lem:char-modulus} gives $\omega'=\omega$. Consequently every eigencharacter is real-valued on $\Gamma_B$, and conjugate eigencovectors belong to the same weight.

\emph{(a)} Suppose every pluriharmonic function on $X$ is constant. Then so is every holomorphic function, and every pluriharmonic function on $Y$, by pull-back along $p$. Hence Lemma~\ref{lem:char-modulus} applies. If $U:=W+iW\neq\h$, then $U$ is $\Ad(B)$-invariant by Lemma~\ref{lem:char-modulus}. Choose a weight $\omega$ and a non-zero $\C$-linear $\theta\colon\h\to\C$ with $\theta|_U=0$ and $\theta\circ\Ad(b)=\omega(b)\theta$. By \eqref{eq:gu-action}, and since $\theta(\Gamma_H)=0$, the function $\omega(b)\theta(F)$ is $\Gamma$-invariant, holomorphic, and non-constant, a contradiction. This proves (H1). Now let $\omega$ be a trivial weight on $\h/V$. Then $L(\Gamma_B)$ has an eigencovector with eigencharacter $1$, and its real or imaginary part is a non-zero real linear form $\eta$ on $\h/W$ with $\eta\circ L(\beta)=\eta$ for all $\beta\in\Gamma_B$. Let $P\colon\h\to\h/W$ be the projection. By \eqref{eq:gu-action}, and since $P(\Gamma_H)=0$, the function $\eta(PF)$ is $\Gamma$-invariant. It is pluriharmonic, because $\eta\circ P$ is the imaginary part of a $\C$-linear form, and it is non-constant, a contradiction, which proves (H2).

\emph{(b) Coordinates and exhaustion.} By (H1) write $\h=V\oplus\h''$ with a complex complement $\h''$ chosen so that $W=V\oplus W''$ and $W''$ is a real form of $\h''$. Then $P(F)$ is identified with $y:=\Ima F''$, where $F=(F',F'')$. By \eqref{eq:gu-action} and since $\Gamma_H\subset W$, right multiplication by $(\beta,\eta)$ acts on $y$ by $y\mapsto L(\beta)^{-1}y$, with no translation part; this is where the splitting of $\Gamma$ is used. $L(\Gamma_B)$ is a commuting family of semisimple maps with real eigenvalues. Hence there is a basis $\eta_1,\dots,\eta_r$ of $\Hom_\R(\h/W,\R)$ consisting of real common eigencovectors, $\eta_k\circ L(\beta)^{-1}=\omega_k(\beta)^{-1}\eta_k$ for $\beta\in\Gamma_B$, where $\omega_k$ is a weight on $\h/V$. Put $\lambda_k=\lambda_{\omega_k}$. Regard $\varrho_Y$ as a right $\Gamma_B$-invariant function on $B$, fix a constant $c>0$, to be chosen below, and put
\[
\varrho_{\mathrm f}(b,F)=e^{c\,\varrho_Y(b)}\sum_{k=1}^r|\omega_k(b)|^2\,\eta_k(y)^2,\qquad \varrho_1=\varrho_Y\circ p.
\]
By \eqref{eq:gu-action}, and since $\varrho_Y(b\beta)=\varrho_Y(b)$, $\varrho_{\mathrm f}$ is $\Gamma$-invariant and hence a smooth function on $X$. By (H2) every $\lambda_k$ is a non-zero linear form on $\mathfrak b$; being bi-invariant, it is determined by its value at $e$.

Fix $R_2>0$ and put $Z=\{\varrho_1<R_1\}\cap\{\varrho_{\mathrm f}<R_2\}$. It is non-empty, since $\varrho_{\mathrm f}=0$ where $y=0$. It is relatively compact: choose a compact $K\subset B$ whose image contains $\overline{Z_Y}$. On $K$ the functions $e^{c\varrho_Y}|\omega_k|^2$ are bounded below by a positive constant. Therefore, on $p^{-1}(\overline{Z_Y})\cap\{\varrho_{\mathrm f}\le R_2\}$, represented with $b\in K$, the $\eta_k(y)$ and hence $y$ are bounded. The remaining fiber directions form the compact torus $W/\Gamma_H$.

\emph{Levi form of $\varrho_{\mathrm f}$.} Near a point of $X$ choose branches $w_k$ of $\log\omega_k$, put $z''=-iF''$, so that $y=\Rea z''$, and let $\zeta_k$ be the $\C$-linear extension of $\eta_k$ to $\h''=W''\otimes_\R\C$, evaluated at $z''$. Then $\eta_k(y)=\Rea\zeta_k$, and $\zeta_1,\dots,\zeta_r$ are complex coordinates on $\h''$. With $s_k=\Rea w_k+\frac c2\varrho_1$ we have
\[
\varrho_{\mathrm f}=\varphi(s,\Rea\zeta),\qquad \varphi(s,x)=\sum_ke^{2s_k}x_k^2 .
\]
Let $h$ be a tangent vector at a point $x$ and $a=p_*h$. Put $A_k=e^{s_k}\eta_k(y)\in\R$, so that $\sum_kA_k^2=\varrho_{\mathrm f}(x)$, and
\[
S_k=\partial s_k(h)=\tfrac12\bigl(\lambda_k(a)+c\,\partial\varrho_Y(a)\bigr),\qquad T_k=e^{s_k}\,\partial(\Rea\zeta_k)(h)=\tfrac12e^{s_k}d\zeta_k(h).
\]
In the coordinates $(b,F)$, $h=(a,h'')$, and the numbers $T_k$ can be prescribed arbitrarily by the choice of the vertical component $h''$. The functions $\Rea w_k$ and $\Rea\zeta_k$ are pluriharmonic, and $\partial\bar\partial s_k=\frac c2\,\partial\bar\partial\varrho_1$. The chain rule $\partial\bar\partial(\varphi\circ v)=\sum_{i,j}\varphi_{ij}\,\partial v_i\wedge\bar\partial v_j+\sum_i\varphi_i\,\partial\bar\partial v_i$, for real $v$, gives
\begin{align*}
\partial\varrho_{\mathrm f}(h)&=2\sum_kA_k\,(A_kS_k+T_k),\\
\mathcal L_{\varrho_{\mathrm f}}(h)&=\sum_k\Bigl(2\,|T_k+2A_kS_k|^2-4A_k^2|S_k|^2\Bigr)+c\,\varrho_{\mathrm f}(x)\,\mathcal L_{\varrho_Y}(a).
\end{align*}
Indeed $\varphi_{s_ks_k}=4e^{2s_k}x_k^2$, $\varphi_{s_kx_k}=4e^{2s_k}x_k$, $\varphi_{x_kx_k}=2e^{2s_k}$, and $\varphi_{s_k}=2e^{2s_k}x_k^2$, and the $k$-th term of the first sum is $4A_k^2|S_k|^2+8A_k\Rea(S_k\bar T_k)+2|T_k|^2$. Taking $T_k=-A_kS_k$ we obtain $h=(a,h'')$ with
\begin{equation}\label{eq:gu-levi}
\partial\varrho_{\mathrm f}(h)=0,\qquad \mathcal L_{\varrho_{\mathrm f}}(h)=-2\sum_kA_k^2|S_k|^2+c\,\varrho_{\mathrm f}(x)\,\mathcal L_{\varrho_Y}(a).
\end{equation}
Taking instead $a=0$ shows that $\partial\varrho_{\mathrm f}$ is non-zero on some vertical vector wherever $\varrho_{\mathrm f}>0$; in particular $d\varrho_{\mathrm f}\neq0$ on $\{\varrho_{\mathrm f}=R_2\}$.

\emph{Choice of $c$.} Choose $a_0\in\mathfrak b$ with $\lambda_k(a_0)\neq0$ for all $k$, and let $\xi$ be the left-invariant vector field on $B$ with $\xi(e)=a_0$; then $\lambda_k(\xi)\equiv\lambda_k(a_0)$. Put $m_\lambda=\min_k|\lambda_k(a_0)|>0$ and $M_K=1+\max_{b\in K}\bigl(|\partial\varrho_Y(\xi(b))|+|\mathcal L_{\varrho_Y}(\xi(b))|\bigr)$, and choose $0<c<\min\bigl(m_\lambda/(2M_K),\,m_\lambda^2/(8M_K)\bigr)$. Then for $b\in K$ and $a=\xi(b)$ we have $|S_k|\ge\frac12(m_\lambda-cM_K)\ge\frac{m_\lambda}4$, and \eqref{eq:gu-levi} gives, on $\{\varrho_{\mathrm f}=R_2\}$,
\[
\mathcal L_{\varrho_{\mathrm f}}(h)\le-\tfrac18m_\lambda^2R_2+cM_KR_2<0 .
\]

\emph{Boundary points.} Let $x\in\partial Z$ and $b\in K$ a representative of $p(x)$. There are three cases.
\begin{enumerate}[(1)]
\item $\varrho_1(x)=R_1$ and $\varrho_{\mathrm f}(x)<R_2$. Lift a vector $a$ with $\partial\varrho_Y(a)=0$ and $\mathcal L_{\varrho_Y}(a)<0$ to $h=(a,0)$. Then $\partial\varrho_1(h)=0$, $\mathcal L_{\varrho_1}(h)<0$, and $\partial\varrho_1(x)\neq0$. Lemma~\ref{lem:discs} with $m=1$ applies to $\varrho_1$, and for small $U$ we have $U\subset\{\varrho_{\mathrm f}<R_2\}$, whence $U\cap\{\varrho_1<R_1\}=U\cap Z$.
\item $\varrho_1(x)<R_1$ and $\varrho_{\mathrm f}(x)=R_2$. Take $a=\xi(b)$ and $h$ as in \eqref{eq:gu-levi}. By the choice of $c$, Lemma~\ref{lem:discs} with $m=1$ applies to $\varrho_{\mathrm f}$, with $U\subset\{\varrho_1<R_1\}$.
\item $\varrho_1(x)=R_1$ and $\varrho_{\mathrm f}(x)=R_2$ (corners). Take $a$ with $\partial\varrho_Y(a)=0$ and $\mathcal L_{\varrho_Y}(a)<0$, and $h=(a,h'')$ as in \eqref{eq:gu-levi}. Since $\partial\varrho_Y(a)=0$, \eqref{eq:gu-levi} gives $\partial\varrho_{\mathrm f}(h)=0$ and
\[
\mathcal L_{\varrho_{\mathrm f}}(h)=-\tfrac12\sum_kA_k^2|\lambda_k(a)|^2+cR_2\,\mathcal L_{\varrho_Y}(a)\le cR_2\,\mathcal L_{\varrho_Y}(a)<0,
\]
whatever the values $\lambda_k(a)$, some of which may vanish. The function $\varrho_1$ does not depend on the fiber. Hence $\partial\varrho_1(h)=0$ and $\mathcal L_{\varrho_1}(h)=\mathcal L_{\varrho_Y}(a)<0$. Moreover $\partial\varrho_1$ vanishes on vertical vectors and $\partial\varrho_{\mathrm f}$ does not. Consequently $\partial\varrho_1(x)$ and $\partial\varrho_{\mathrm f}(x)$ are linearly independent. Lemma~\ref{lem:discs} with $m=2$ applies.
\end{enumerate}
Thus $Z$ is pseudoconcave in $X$, and $X$ is pseudoconcave. \qed

The set $Z$ has corners. For iterating Theorem~\ref{thm:E} we need a set of the form (Y) on $X$, and the corners can be smoothed away.

\begin{lemma}[Smoothing the corners]\label{lem:smoothing}
Let $R_1$ and $R_2$ be the numbers fixed in the proof of Theorem~\ref{thm:E}(b). There are $\delta>0$, a number $s^*\in(R_1-\delta,R_1)$, and a smooth non-decreasing function $\chi\colon\R\to\R$ with $\chi=0$ on $(-\infty,R_1-\delta]$, $\chi'>0$ on $(R_1-\delta,\infty)$, and $\chi(s^*)=R_2$, such that $\Phi=\varrho_{\mathrm f}+\chi\circ\varrho_1$ and $Z'=\{\Phi<R_2\}$ have the following properties: $Z'$ is non-empty and relatively compact, $d\Phi\neq0$ on $\partial Z'$, and $\Phi$ has a negative Levi direction at every point of $\partial Z'$. In particular, $X$ is pseudoconcave through a set as in {\rm(Y)}.

Since $\varrho_{\mathrm f}\ge0$ and $\chi$ is non-decreasing, the normalization $\chi(s^*)=R_2$ forces $\varrho_1<s^*$ on $Z'$, and $\chi\ge0$ gives $\varrho_{\mathrm f}<R_2$ there. Hence $Z'\subset Z$.
\end{lemma}

\begin{proof}
Let $E\subset Y$ be the set of points $y$ at which $d\varrho_Y(y)\neq0$ and there is $a$ with $\partial\varrho_Y(a)=0$ and $\mathcal L_{\varrho_Y}(a)<0$. It is open. Indeed, if $y_0\in E$ with vector $a_0$, fix $v$ with $\partial\varrho_{Y,y_0}(v)\neq0$, and in local coordinates put $a(y)=a_0-\bigl(\partial\varrho_{Y,y}(a_0)/\partial\varrho_{Y,y}(v)\bigr)v$; then $\partial\varrho_{Y,y}(a(y))=0$, and $\mathcal L_{\varrho_Y}(y;a(y))<0$ for $y$ near $y_0$ by continuity. By (Y), $\partial Z_Y\subset E$. The sets $\overline{Z_Y}\cap\{\varrho_Y\ge R_1-\delta\}$ are compact, decrease as $\delta\to0$, and their intersection is $\overline{Z_Y}\cap\{\varrho_Y=R_1\}=\partial Z_Y$. Hence there is $\delta>0$ with $\overline{Z_Y}\cap\{\varrho_Y\ge R_1-\delta\}\subset E$, and we may take $\delta$ so small that $\{\varrho_Y<R_1-\delta\}$ is non-empty. Now choose $s^*$ and $\chi$ as in the statement.

As noted after the statement, $Z'\subset\{\varrho_1<s^*\}\cap\{\varrho_{\mathrm f}<R_2\}\subset Z$. In particular $Z'$ is relatively compact, and it contains the points with $y=0$ over $\{\varrho_Y<R_1-\delta\}$. Let $x\in\partial Z'$, so that $\Phi(x)=R_2$ and $\varrho_1(x)\le s^*$.

If $\varrho_1(x)<R_1-\delta$, then $\Phi=\varrho_{\mathrm f}$ near $x$ and $\varrho_{\mathrm f}(x)=R_2$, and case~(2) of the proof of Theorem~\ref{thm:E} applies.

If $R_1-\delta\le\varrho_1(x)\le s^*$, then $p(x)\in E$. Take $a$ at $p(x)$ with $\partial\varrho_Y(a)=0$ and $\mathcal L_{\varrho_Y}(a)<0$, and $h=(a,h'')$ as in \eqref{eq:gu-levi}. Then $\partial\varrho_1(h)=0$, $\mathcal L_{\varrho_1}(h)=\mathcal L_{\varrho_Y}(a)<0$, $\partial\varrho_{\mathrm f}(h)=0$, and $\mathcal L_{\varrho_{\mathrm f}}(h)\le c\,\varrho_{\mathrm f}(x)\,\mathcal L_{\varrho_Y}(a)\le0$, as in case~(3). Since $\partial\varrho_1(h)=0$, the term with $\chi''$ drops out, and
\[
\partial\Phi(h)=0,\qquad\mathcal L_\Phi(h)=\mathcal L_{\varrho_{\mathrm f}}(h)+\chi'(\varrho_1)\,\mathcal L_{\varrho_Y}(a).
\]
If $\varrho_{\mathrm f}(x)>0$, the first term is negative. If $\varrho_{\mathrm f}(x)=0$, then $\chi(\varrho_1(x))=R_2>0$, which forces $\chi'(\varrho_1(x))>0$, and the second term is negative. In both cases $\mathcal L_\Phi(h)<0$.

Finally, $d\Phi\neq0$ at $x$. If $\varrho_{\mathrm f}(x)>0$, then $\partial\varrho_{\mathrm f}$ is non-zero on some vertical vector, on which $\partial\varrho_1$ vanishes. If $\varrho_{\mathrm f}(x)=0$, then $d\varrho_{\mathrm f}(x)=0$, since $\varrho_{\mathrm f}\ge0$, and $d\Phi=\chi'(\varrho_1)\,d\varrho_1\neq0$, because $\chi'(\varrho_1(x))>0$ and $p(x)\in E$. Since $\Phi$ is $\Gamma$-invariant, $Z'$ is as in (Y) for $X$.
\end{proof}

Consequently Theorem~\ref{thm:E} can be iterated, as far as hypothesis (Y) is concerned: if $X$ is the base of a further split extension by an abelian group satisfying (H1) and (H2), the total space is again pseudoconcave.

\begin{rem}\label{rem:going-up-proof}
\begin{enumerate}[\rm(1)]
\item \emph{No transversality.} With $c=0$, \eqref{eq:gu-levi} only gives $\mathcal L_{\varrho_{\mathrm f}}(h)=-\frac12\sum_kA_k^2|\lambda_k(a)|^2$, which vanishes at a corner where the fiber point is concentrated in weights $\omega_k$ with $\lambda_k(a)=0$. One would then need that no $\lambda_\omega$ vanishes identically on the complex tangent space of $\partial Z_Y$. The twist $e^{c\varrho_Y}$ makes $\varrho_{\mathrm f}$ inherit the negative Levi direction of $\varrho_Y$ at the corners, at the cost of a small error $c\,\mathcal L_{\varrho_Y}$ away from them, which is absorbed by taking $c$ small. The same twist is possible for any going-up step over a base as in (Y), since $\varrho_Y\circ p$ is $\Gamma$-invariant.
\item The extension of the eigencharacters of $\Gamma_B$ to holomorphic characters of $B$, and their reality on $\Gamma_B$, are automatic over a base without non-constant pluriharmonic functions, by Lemma~\ref{lem:char-modulus}.
\item The splitting of $\Gamma$ is used to define $Y$, and to make the action of $\Gamma$ on $\kappa(F)$ and on $y$ linear, in both (a) and (b); see Problem~\ref{prob:going-up}.
\item \emph{Central layers.} If $H$ is central, all weights are trivial, and (H2) fails unless $W=\h$. By part (a), going up through a central $H$ with non-compact fiber is then impossible in the split setting. In Theorem~\ref{thm:D}(2) the center is not a semidirect factor of $G$ split by $\Gamma$, and part (a) does not apply there; central layers of that kind are reached by the bracket directions of Lemma~\ref{lem:bracket} (Remark~\ref{rem:C2pc}).
\end{enumerate}
\end{rem}

\subsection{An example}
\begin{example}\label{ex:going-up}
Let $K=\Q(\sqrt2)$, $\varepsilon=3+2\sqrt2$, $c=\log\varepsilon$, and $\Lambda_0=\Z+\Z\frac{2\pi i}{c}\subset\C$, as in \cite[Prop.~6]{FSZO}.

\emph{The base group $B$.} Let $\n$ be the complex Lie algebra with basis $e_+,e_-,f,z_0,g_+,g_-$ and non-zero brackets
\[
[e_+,e_-]=z_0,\qquad [f,e_\pm]=g_\pm .
\]
It is two-step nilpotent with center $\operatorname{span}(z_0,g_+,g_-)$. Let $T$ act by $\operatorname{ad}T=\operatorname{diag}(c,-c,0,0,c,-c)$ in this basis; this is a derivation, since the weights add under the brackets. Put $B=\C\ltimes N$, with $N$ simply connected with Lie algebra $\n$.

\emph{The lattice.} Embed $a\in\mathcal O_K$ as $a^\sharp=\sigma_1(a)e_++\sigma_2(a)e_-$. For $a,b\in\mathcal O_K$, $[a^\sharp,b^\sharp]=\bigl(\sigma_1(a)\sigma_2(b)-\sigma_2(a)\sigma_1(b)\bigr)z_0\in2\sqrt2\,\Z\,z_0$. Put $z=2\sqrt2\,z_0$ and, for $s\in\Lambda_0$ and $a\in\mathcal O_K$, $[sf,a^\sharp]=s\sigma_1(a)g_++s\sigma_2(a)g_-=:(s\otimes a)^\flat$. Let
\[
L=\Lambda_0f\oplus\mathcal O_K^\sharp\oplus\tfrac12\bigl(\Z z\oplus(\Lambda_0\otimes\mathcal O_K)^\flat\bigr).
\]
Then $[L,L]\subset2L$. Hence $\Gamma_N=\exp L$ is a subgroup by the Baker--Campbell--Hausdorff formula in step two. It is discrete, because $\Lambda_0\otimes\mathcal O_K\to\C^2$, $s\otimes a\mapsto(s\sigma_1(a),s\sigma_2(a))$, is a lattice embedding. Its real Malcev hull $R$ has Lie algebra $\rr=\C f\oplus\R^2\oplus\R z_0\oplus\C g_+\oplus\C g_-$, of real dimension $9$. Thus $\rr+i\rr=\n$, which is (R), and $\mathfrak m=\C f\oplus\C g_+\oplus\C g_-$. $\Ad(\exp T)$ multiplies $\mathcal O_K^\sharp$ and $(\Lambda_0\otimes\mathcal O_K)^\flat$ by the unit $\varepsilon$ in the first embedding and $\varepsilon^{-1}$ in the second, and fixes $f$ and $z$; and $\Ad(\exp\frac{2\pi i}{c}T)=1$. Hence $\Gamma_B=\Lambda_0\ltimes\Gamma_N$ is a discrete subgroup of $B$.

\emph{$Y$ is pseudoconcave.} Here $\bar\n=\n/\mathfrak m$ is spanned by $e_\pm,z_0$, a Heisenberg algebra with weights $\pm c,0$. (W) holds. Thus $Y=B/\Gamma_B$ is pseudoconcave by Theorem~\ref{thm:C}, through $Z_Y=\{\varrho_Y<R_0\}$ as in its proof. It is non-compact, of dimension $7$.

\emph{The fiber.} The character $\omega\colon B\to\C^*$, $\omega(\exp(tT)\exp(F))=e^{c\,\pi_f(F)}$, where $\pi_f(F)$ is the $f$-coordinate of $F\in\n$, is well defined: $\pi_f$ vanishes on $[\n,\n]$ and is $\Ad(\exp tT)$-invariant because $f$ has weight $0$. Let $H=\C^2$ with $\Ad(b)=\operatorname{diag}(\omega(b),\omega(b)^{-1})$, and $\Gamma_H=\{(\sigma_1(a),\sigma_2(a)):a\in\mathcal O_K\}$. For $\gamma=\exp(tT)\exp(F)\in\Gamma_B$, $\pi_f(F)=m_1+m_2\frac{2\pi i}c$ with $m_j\in\Z$, giving $\omega(\gamma)=\varepsilon^{m_1}$, and $\Ad(\gamma)$ preserves $\Gamma_H$. Put $G=B\ltimes H$, $\Gamma=\Gamma_B\ltimes\Gamma_H$, and $X=G/\Gamma$, of dimension $9$.

\emph{Hypotheses of Theorem~\ref{thm:E}.} $\Ad(B)|_\h$ is diagonal and $\Gamma$ splits. $W=\R^2$, hence $V=0$ and $W+iW=\h$. The weights $\omega^{\pm1}$ on $\h$ are non-trivial. Hypothesis (Y) holds by the proof of Theorem~\ref{thm:C}, and Theorem~\ref{thm:E} shows that $X$ is pseudoconcave.

\emph{Relation to Theorem~\ref{thm:C}.} The nilradical of $G$ is $N_G=\operatorname{span}(e_\pm,z_0,g_\pm)\oplus\h$, since $f$ acts on $\h$ by $\pm c$. Hence $G=\C^2\ltimes N_G$ with $\C^2$ spanned by $T$ and $f$, the image of $\Gamma$ in $\C^2$ is the lattice $\Lambda_0\times\Lambda_0$, and $\Gamma$ splits over it. On $\bar\n_G=\n_G/\mathfrak m_G$, with $\mathfrak m_G=\C g_+\oplus\C g_-$, the action is diagonal with weights $\pm c\,t$ (on $e_\pm$), $0$ (on $z_0$), and $\pm c\,s$ (on $\h$). Thus (W) holds for $G$, and Theorem~\ref{thm:C} applies to $G$ directly. Note that $f$ acts on $\n_G$ itself non-semisimply ($e_\pm\mapsto g_\pm$); only the action on $\bar\n_G$ matters.
\end{example}

\section{The scope of Theorem~\ref{thm:E}}\label{sec:new}

Throughout, $G=B\ltimes H$, $\Gamma=\Gamma_B\ltimes\Gamma_H$, $X$, $Y$, $W$, $V$ are as in Section~\ref{sec:going-up}, and $Y$ has no non-constant pluriharmonic function; this holds in both parts of Theorem~\ref{thm:E}.

\subsection{Going up does not raise the step}
\begin{lemma}\label{lem:ne-nilradical}
Let $\lambda_\omega=d\log\omega$ for the weights $\omega$ of $\Ad(B)$ on $\h$, and $\n_B'=\n_B\cap\bigcap_\omega\ker\lambda_\omega$, where $\n_B$ is the nilradical of $\mathfrak b$. Then the nilradical of $\g$ is $\n_G=\n_B'\oplus\h$, and $\h$ is central in $\n_G$. In particular, if $\n_B'\neq0$, then $\n_G$ has the same step as $\n_B'$, which is at most the step of $\n_B$.
\end{lemma}

\begin{proof}
$\n_B'$ is an ideal of $\mathfrak b$, since the $\lambda_\omega$ vanish on $[\mathfrak b,\mathfrak b]$, and $\operatorname{ad}x|_\h=\operatorname{diag}(\lambda_\omega(x))=0$ for $x\in\n_B'$. As a consequence, $\n_B'\oplus\h$ is a nilpotent ideal of $\g$ in which $\h$ is central. Conversely, the image of $\n_G$ in $\mathfrak b=\g/\h$ is a nilpotent ideal lying in $\n_B$, and for $x$ in it $\operatorname{ad}x|_\h$ is both semisimple and nilpotent. Hence $\lambda_\omega(x)=0$, and $\n_G\subset\n_B'\oplus\h$.
\end{proof}

Consequently, iterating Theorem~\ref{thm:E} never raises the step of the nilradical above that of the nilradical $\n_B$ of the first base. For a base $B=\C^k\ltimes N_B$ as in Theorem~\ref{thm:abelian}, $\n_B$ is abelian. For a base as in Theorem~\ref{thm:C}, $\n_B$ is the Lie algebra of $N_B$, of step at most two, as soon as the weights on $\bar\n_B$ have no common zero $t\neq0$. Indeed, if $t+x$, with $t\in\C^k$ and $x\in\n_B$, lies in the nilradical of $\mathfrak b$, then $D(t)+\operatorname{ad}x$ is nilpotent. On each quotient $\operatorname{gr}_j$ of the lower central series of $\bar\n_B$ the map $\operatorname{ad}x$ induces $0$, so $D(t)$ is nilpotent there. It is also semisimple there (\S\ref{subsec:weights}), so all weights vanish at $t$, and $t=0$. Without this condition, a direction $t$ in the common kernel acts trivially on $\bar\n_B$ but may act on $\n_B$ by a non-zero nilpotent derivation with values in $\mathfrak m_B$, and then $\C t\oplus\n_B$ can have step three. Iterating the theorem is discussed in Remark~\ref{rem:scope}.

\subsection{The characters factor through a compact torus}
\begin{proposition}\label{prop:torus}
Assume {\rm(H1)}. Let $\Omega=(\omega)_\omega\colon B\to(\C^*)^r$ be the product of the weights on $\h$, and $B'=\ker\Omega$. Then:
\begin{enumerate}[\rm(a)]
\item $\Omega(\Gamma_B)$ is discrete, $B'\Gamma_B$ is closed in $B$, and $B'\Gamma$ is closed in $G$; moreover $B'$ is normal in $G$.
\item $Y'=B/B'\Gamma_B$ is a compact complex torus.
\item $X'=G/B'\Gamma=\bigl((B/B')\ltimes H\bigr)/\Gamma'$ is a manifold of the type of Theorem~\ref{thm:abelian}, with the same $W$, $V$, and weights as $X$. In particular, $X'$ is pseudoconcave if and only if {\rm(H1)} and {\rm(H2)} hold.
\end{enumerate}
Thus $X$ fibers over both $Y$ and $X'$, compatibly over $Y'$, and the forms $\lambda_\omega$ used in the proof of Theorem~\ref{thm:E} are pulled back from $Y'$.
\end{proposition}

\begin{proof}
(a) For $\beta\in\Gamma_B$, $\Ad(\beta)$ preserves $\Gamma_H$, a lattice in $W$. Its restriction $T_\beta$ to $W$ is therefore an automorphism of $\Gamma_H$, an integer matrix in a basis of $\Gamma_H$. The $T_\beta$ commute, and each is semisimple, since it is annihilated by the squarefree real polynomial $\operatorname{lcm}(p,\bar p)$, where $p$ is the minimal polynomial of the diagonalizable map $\Ad(\beta)|_\h$. Hence the $\Q$-algebra $E\subset\operatorname{End}(\Gamma_H\otimes\Q)$ generated by the $T_\beta$ is a product $K_1\times\dots\times K_q$ of number fields, the ring generated by them is an order $\mathcal O\subset E$, and $\beta\mapsto T_\beta$ is a homomorphism $\Gamma_B\to\mathcal O^*$. Let $\Sigma$ be the set of embeddings $E\to\C$, and $\Psi(\beta)=(\sigma(T_\beta))_{\sigma\in\Sigma}$. The image of $\mathcal O^*\subset\prod_j\mathcal O_{K_j}^*$ in $(\C^*)^\Sigma$ is discrete, since by Dirichlet's unit theorem \cite{Neu99} the vectors $(\log|\sigma(u)|)_\sigma$ form a discrete set, and by Kronecker's theorem only the finitely many roots of unity have all $|\sigma(u)|=1$. Therefore $\Psi(\Gamma_B)$ is discrete.

To compare $\Psi$ with $\Omega$, note that the joint eigencharacters of the $T_\beta$ on $W\otimes_\R\C$ are the maps $\beta\mapsto\sigma(T_\beta)$, $\sigma\in\Sigma$. The $\C$-linear map $W\otimes_\R\C\to\h$, $w\otimes z\mapsto zw$, is equivariant and surjective by (H1). Its kernel is the image of the injective, conjugate-linear, equivariant map $V\to W\otimes_\R\C$, $v\mapsto v\otimes1+(iv)\otimes i$, since both have complex dimension $\dim_\R W-\dim_\C\h=\dim_\C V$. Hence, for each $\sigma$ there is a weight $\omega_\sigma$ on $\h$ such that $\sigma(T_\beta)=\omega_\sigma(\beta)$ for all $\beta$, or $\sigma(T_\beta)=\overline{\omega_\sigma(\beta)}$ for all $\beta$; and every weight $\omega$ on $\h$ is of the form $\beta\mapsto\sigma(T_\beta)$ for some $\sigma$, because $\h$ is a quotient of the semisimple module $W\otimes_\R\C$. Thus $\Psi=f\circ\Omega$ and $\Omega=g\circ\Psi$ on $\Gamma_B$, with $f$ continuous (each coordinate is a coordinate of $\Omega$ or its conjugate) and $g$ a coordinate projection. If $\Omega(\beta_n)$ converges, then so does $\Psi(\beta_n)=f(\Omega(\beta_n))$, which is therefore eventually constant, and so is $\Omega(\beta_n)=g(\Psi(\beta_n))$. Hence $\Omega(\Gamma_B)$ is discrete, and $B'\Gamma_B=\Omega^{-1}(\Omega(\Gamma_B))$ is closed. Finally, $B'$ acts trivially on $H$. Hence it is normal in $G$.

(b) $Y'$ is the quotient of the connected abelian complex Lie group $B/B'$ by a discrete subgroup; write it as $\C^q/\Lambda$. Pluriharmonic functions on $Y'$ pull back to $Y$ and are therefore constant. If $\Lambda$ did not span $\C^q$ over $\R$, a non-zero real linear form vanishing on $\Lambda$ would give a non-constant pluriharmonic function. Hence $\Lambda$ is a lattice and $Y'$ is compact.

(c) By (b), the image of $\Gamma_B$ in $B/B'$ is a lattice; pass to the universal covering $A\cong\C^q$ of $B/B'$. The group $\Gamma_H$, and hence $W$, $V$, and the weights, are unchanged, and Theorem~\ref{thm:abelian} applies.
\end{proof}

\begin{corollary}\label{cor:ne-compact}
If $Y$ is compact, then $X\to X'$ has compact fiber $B'/(B'\cap\Gamma_B)$, and Theorem~\ref{thm:E}(b) follows from Theorem~\ref{thm:abelian} and going up through compact fibers {\rm(P3)}.
\end{corollary}

\begin{example}[Step three over a compact base]\label{ex:ne-step3}
Let $\n_\Q$ be the free three-step nilpotent Lie algebra on $x,y$ ($u=[x,y]$, $v=[x,u]$, $w=[y,u]$), graded in degrees $1,1,2,3,3$, with integral structure $\n_\Z$. Let $K=\Q(\sqrt2)$, $L=K(i)$, $\varepsilon=3+2\sqrt2$, $c=\log\varepsilon$. One embedding from each pair of complex embeddings of $L$ gives $\n_L\otimes_\Q\R\cong\n_\C\oplus\n_\C$, in which $\n_{\mathcal O_L}$ is a lattice; let $N_B$ be the corresponding simply connected complex group, and put $\Gamma_N=\exp(12\,\n_{\mathcal O_L})$. In step three the Baker--Campbell--Hausdorff formula is $\log(e^Pe^Q)=P+Q+\frac12[P,Q]+\frac1{12}\bigl([P,[P,Q]]+[Q,[Q,P]]\bigr)$, and for $P,Q\in12\,\n_{\mathcal O_L}$ the bracket terms lie in $72\,\n_{\mathcal O_L}$ and $144\,\n_{\mathcal O_L}$. Hence $\Gamma_N$ is a subgroup, and it is a lattice in $N_B$, because $12\,\n_{\mathcal O_L}$ is a lattice in $\n_\C\oplus\n_\C$. The grading automorphism, multiplication by $\varepsilon^d$ in degree $d$, preserves the Lie ring $12\,\n_{\mathcal O_L}$, hence $\Gamma_N$, and acts on the two copies by $\varepsilon^{\pm d}$. Let $B=\C\ltimes N_B$ with $\operatorname{ad}T$ of weight $\pm dc$ on degree $d$ of the two copies, $\Gamma_B=(\Z+\frac{2\pi i}c\Z)\ltimes\Gamma_N$, and $H=\C^2$ with weights $e^{\pm ct}$ and $\Gamma_H=\{(\sigma_1a,\sigma_2a):a\in\mathcal O_K\}$. Then $Y$ is compact, (H1) and (H2) hold, and $X$ is a non-compact pseudoconcave manifold of dimension $13$ whose nilradical $N_B\times H$ has step three. Neither Theorem~\ref{thm:C} nor Theorem~\ref{thm:abelian} applies. However, by Corollary~\ref{cor:ne-compact}, $X$ is just a nilmanifold bundle over the three-dimensional manifold of \cite[Prop.~6]{FSZO}. Here $B'=\ker\Omega=\frac{2\pi i}c\Z\ltimes N_B$ is not connected, $B/B'\cong\C/\frac{2\pi i}c\Z$, the fiber of $X\to X'$ is $N_B/\Gamma_N$, and $X'$ is that threefold.
\end{example}

\subsection{Bases from Theorems~\ref{thm:abelian} and~\ref{thm:C}}
\begin{rem}\label{rem:scope}
Corollary~\ref{cor:ne-compact} settles compact bases. For the bases of Theorems~\ref{thm:abelian} and~\ref{thm:C} we expect the same: if $B=\C^k\ltimes N_B$ is a base from one of these theorems, every $X$ to which Theorem~\ref{thm:E} applies should already be covered by Theorem~\ref{thm:abelian}, or by Theorem~\ref{thm:C}. Since characters kill $[\mathfrak b,\mathfrak b]$, each $\lambda_\omega$ is a linear form in $t$ plus a linear form on the zero-weight part of $\n_B/[\n_B,\n_B]$, and one would move lifts $\tilde F$ of these zero-weight directions into the abelian factor, writing $G=(\C^k\oplus\tilde F)\ltimes N_G$ with the image of $\Gamma$ in $\C^k\oplus\tilde F$ a lattice by Proposition~\ref{prop:torus}(a). We expect this to work when $N_B$ is abelian, and when $N_B$ has step two and $\tilde F$ can be chosen abelian. If the lifts cannot be chosen to commute, $G$ is not of the form $\C^{k'}\ltimes N$, and the question becomes number-theoretic. We have not worked out these cases in detail, and the case of non-commuting lifts is open.

The main obstacle is the splitting hypothesis of Theorem~\ref{thm:E}. Theorems~\ref{thm:abelian} and~\ref{thm:C} do not need $\Gamma$ to split. The comparison therefore runs in one direction only. A split $X$ over such a base can be covered by Theorem~\ref{thm:C} even though $\Gamma$ does not split over any decomposition $G=\C^{k'}\ltimes N$ (Example~\ref{ex:ne-nonsplit}). Splitting is also what blocks iteration. By Lemma~\ref{lem:ne-nilradical}, iterating Theorem~\ref{thm:E} does not raise the step of the nilradical. A tower $B\ltimes H_1\ltimes H_2$ should reduce to a single going-up step over $B\times F$, where $F$ is the zero-weight part of $\h_1$, but this requires $\Gamma\cap H_1$ to split along a decomposition $\h_1=F\oplus\h_1''$, which need not hold. See Problem~\ref{prob:going-up}.
\end{rem}

\begin{example}[Non-split over every decomposition]\label{ex:ne-nonsplit}
In Example~\ref{ex:going-up}, fix $\alpha\in\R\setminus\Q$, let $\phi\colon\Lambda_0\to\R$ be the homomorphism $\phi(m_1+m_2\frac{2\pi i}c)=m_2\alpha$, and replace the summand $\Lambda_0f$ of $L$ by $\{sf+\phi(s)z:s\in\Lambda_0\}$. Since $z$ is central in $\n$, all brackets are unchanged. Thus $[L,L]\subset2L$ and $\Gamma_N=\exp L$ is again a subgroup. It is discrete, since its projection to the $f$-coordinate is $\Lambda_0$ and its intersection with $\{s=0\}$ is unchanged. The real span of $L$, and hence $\rr$, $\mathfrak m$, and $\omega$, are unchanged. Hence $Y$ is again pseudoconcave by Theorem~\ref{thm:C}, $\Gamma=\Gamma_B\ltimes\Gamma_H$ still splits over $G=B\ltimes H$, and Theorem~\ref{thm:E} shows that $X$ is pseudoconcave.

\emph{$\Gamma$ does not split over any decomposition $G=\C^2\ltimes N_G$.} Here $[\g,\g]=\n_G$, which forces $N=N_G$ in any such decomposition, and it has an abelian complement $A=\exp\operatorname{span}(T+u,f+v)$ with $u,v\in\n_G$. The ideal $\mathfrak j=\C g_+\oplus\C g_-\oplus\h$ of $\g$ gives the quotient $\mathfrak q=\g/\mathfrak j$, in which $f$ and $z_0$ are central and $e_\pm,z_0$ span a Heisenberg algebra. Suppose $\Gamma=(\Gamma\cap A)\ltimes(\Gamma\cap N_G)$. For $s\in\Lambda_0$, the element $\gamma_s=\exp(sf+\phi(s)z)\in\Gamma$ is then $a_sn_s$ with $a_s=\exp(s(f+v))\in A$ and $n_s\in\Gamma\cap N_G$. In $Q=G/\exp\mathfrak j$, using that $f$ is central in $\mathfrak q$, the image of $n_s$ is $\exp\bigl(-s\bar v+\phi(s)z\bigr)$, where $\bar v\in\operatorname{span}(e_\pm,z_0)$ is the image of $v$. The image of $\Gamma\cap N_G$ in $Q$ is $\exp\bigl(\mathcal O_K^\sharp\oplus\frac12\Z z\bigr)$. Comparing $z$-coefficients gives $-s v_z+\phi(s)\in\frac12\Z$ for all $s\in\Lambda_0$, where $v_z$ is the $z$-coefficient of $\bar v$. For $s=1$ this gives $v_z\in\frac12\Z$; in particular $v_z$ is real. For $s=\frac{2\pi i}c$, taking imaginary parts gives $v_z=0$, and then $\alpha\in\frac12\Z$, which is a contradiction.

\emph{Theorem~\ref{thm:C} applies.} The image of $\Gamma$ in $\C^2=\operatorname{span}(T,f)$ and the group $\Gamma\cap N_G$ are the same as in Example~\ref{ex:going-up}. Hence (R) and (W) hold for $G$ as there. Theorem~\ref{thm:C} does not need $\Gamma$ to split; via Proposition~\ref{prop:normalform} it shows directly that $X$ is pseudoconcave.
\end{example}

\section{Examples: Heisenberg groups over rings of integers}\label{sec:examples}

In this section we prove Theorem~\ref{thm:D} by checking the hypotheses of Theorems~\ref{thm:B} and~\ref{thm:C}.

\subsection{Number fields and Cousin groups}
Let $K$ be a number field with real embeddings $\sigma_1,\dots,\sigma_{r_1}$ and complex embeddings $\tau_1,\dots,\tau_{r_2}$, one from each conjugate pair, and $\mathcal O_K$ its ring of integers. Put $n=r_1+r_2$ and
\[
\iota=(\sigma_1,\dots,\sigma_{r_1},\tau_1,\dots,\tau_{r_2})\colon\mathcal O_K\to\C^n .
\]
The real span of $\iota(\mathcal O_K)$ is $W=\R^{r_1}\times\C^{r_2}$, in which $\iota(\mathcal O_K)$ is a lattice.

\begin{lemma}\label{lem:OKcousin}
If $r_2\ge1$, then $\C^n/\iota(\mathcal O_K)$ is a Cousin group.
\end{lemma}

\begin{proof}
We have $W+iW=\C^n$. By Lemma~\ref{lem:cousin} and its proof, it suffices to show that a $\C$-linear form $\ell$ with $\ell(\iota(\mathcal O_K))\subset\Z$ vanishes. Write $\ell(z)=\sum_jp_jz_j+\sum_kq_kz_{r_1+k}$. Since $\ell(\iota(a))$ is real, it equals its complex conjugate:
\[
\textstyle\sum_j(p_j-\bar p_j)\sigma_j(a)+\sum_k\bigl(q_k\tau_k(a)-\bar q_k\bar\tau_k(a)\bigr)=0\qquad(a\in\mathcal O_K).
\]
The $r_1+2r_2$ embeddings are linearly independent over $\C$ (Dedekind). Hence $q_k=0$ and $p_j\in\R$. Then $a\mapsto\ell(\iota(a))$ is additive with integer values on $\mathcal O_K$; it therefore extends to a $\Q$-linear form $K\to\Q$. By non-degeneracy of the trace form it equals $a\mapsto\operatorname{Tr}_{K/\Q}(xa)=\sum_j\sigma_j(xa)+\sum_k2\Rea\tau_k(xa)$ for some $x\in K$. Comparing coefficients of $\tau_k(a)$ by linear independence gives $\tau_k(x)=0$, and thus $x=0$. Then $\sum_jp_j\sigma_j(a)=0$ for all $a$, and linear independence gives $p_j=0$. Hence $\ell=0$.
\end{proof}

\subsection{The examples}
For a commutative ring $S$ let $\operatorname{Heis}(S)$ be $S^3$ with the product
\[
(a,b,c)(a',b',c')=(a+a',\,b+b',\,c+c'+ab').
\]
Put
\[
N=\operatorname{Heis}(\C)^n=\operatorname{Heis}(\C^n),\qquad\Gamma_N=\{(\iota(a),\iota(b),\iota(c)):a,b,c\in\mathcal O_K\}\cong\operatorname{Heis}(\mathcal O_K),
\]
where products in $\C^n$ are taken componentwise; $\Gamma_N$ is a subgroup because $\iota(a)\iota(b')=\iota(ab')$. Let $\Delta\subset\C^k$ be a lattice and $\varepsilon,\eta\colon\Delta\to\mathcal O_K^*$ homomorphisms. We say that they are \emph{realized holomorphically} if there are $\C$-linear forms $\alpha_i,\beta_i$ on $\C^k$, $1\le i\le n$, with
\[
e^{\alpha_i(\delta)}=\iota_i(\varepsilon(\delta)),\qquad e^{\beta_i(\delta)}=\iota_i(\eta(\delta))\qquad(\delta\in\Delta).
\]
Such forms are unique: if $e^{\alpha_i}=e^{\alpha_i'}$ on $\Delta$, then $\alpha_i=\alpha_i'$ by Lemma~\ref{lem:realweights}(1). Then $\rho(t)(x,y,z)=\bigl(e^{\alpha(t)}x,\,e^{\beta(t)}y,\,e^{\alpha(t)+\beta(t)}z\bigr)$, taken componentwise, is a holomorphic action of $\C^k$ on $N$ by automorphisms. Each $\rho(\delta)$ maps $\Gamma_N$ onto itself, by $(\iota(a),\iota(b),\iota(c))\mapsto(\iota(\varepsilon a),\iota(\eta b),\iota(\varepsilon\eta c))$. Hence $\Gamma=\Delta\ltimes\Gamma_N$ is a discrete subgroup of $G=\C^k\ltimes_\rho N$, and $X=G/\Gamma$ is the space of Theorem~\ref{thm:D}.

\begin{example}\label{ex:explicit}
Let $K=\Q(2^{1/4})$. It has two real embeddings $\sigma_{1,2}(2^{1/4})=\pm2^{1/4}$ and one pair of complex ones, $\tau(2^{1/4})=i\,2^{1/4}$. Thus $r_1=2$ and $r_2=1$. The unit $u=(1+\sqrt2)^2$ satisfies $\sigma_1(u)=\sigma_2(u)=u$ and $\tau(u)=u^{-1}$. Put $\varkappa=\log u$, $k=1$, $\Delta=\Z+\Z\frac{2\pi i}{\varkappa}$ and, for integers $a,b$,
\[
\varepsilon\bigl(m+m'\tfrac{2\pi i}{\varkappa}\bigr)=u^{am},\qquad\eta\bigl(m+m'\tfrac{2\pi i}{\varkappa}\bigr)=u^{bm}.
\]
These are realized holomorphically by $\alpha(t)=a\varkappa\,t\,(1,1,-1)$ and $\beta(t)=b\varkappa\,t\,(1,1,-1)$. The choice $(a,b)=(1,2)$ gives a group of derived length $3$ and no non-constant psh function; $(a,b)=(1,-1)$ gives the case $\eta=\varepsilon^{-1}$ of Theorem~\ref{thm:D}(2); and $(a,b)=(1,0)$ gives a non-constant pluriharmonic function.
\end{example}

\subsection{Proof of Theorem~\ref{thm:D}}

\begin{proposition}\label{prop:heisOK}
In the setting of \S\ref{sec:examples}, assume $r_1\ge1$ and $r_2\ge1$.
\begin{enumerate}[\rm(1)]
\item The real Malcev hull of $\Gamma_N$ is $R=\operatorname{Heis}(\R)^{r_1}\times\operatorname{Heis}(\C)^{r_2}$, with the real factors in the coordinates of the real embeddings.
\item Condition {\rm(R)} holds, $M=\{1\}^{r_1}\times\operatorname{Heis}(\C)^{r_2}$, $\bar N=\operatorname{Heis}(\C)^{r_1}$, and $\bar R=\operatorname{Heis}(\R)^{r_1}$.
\item The weights of $\rho$ on $\bar\n/[\bar\n,\bar\n]$ are $\alpha_1,\dots,\alpha_{r_1},\beta_1,\dots,\beta_{r_1}$, and those on $[\bar\n,\bar\n]$ are $\alpha_j+\beta_j$, $j\le r_1$. Here some $\alpha_j$ vanishes if and only if $\varepsilon$ is trivial, and some $\beta_j$ vanishes if and only if $\eta$ is trivial.
\end{enumerate}
\end{proposition}

\begin{proof}
(1) The group $R$ is a closed connected subgroup containing $\Gamma_N$. Its center $Z(R)=\{(0,0,z):z\in W\}$ meets $\Gamma_N$ in the lattice $\iota(\mathcal O_K)$ of $W$, and the image of $\Gamma_N$ in $R/Z(R)\cong W^2$ is the lattice $\iota(\mathcal O_K)^2$. Therefore $R/\Gamma_N$ is compact, and $R$ is the Malcev hull by uniqueness.

(2) The Lie algebra of $\operatorname{Heis}(\R)$ is a real form of that of $\operatorname{Heis}(\C)$, which gives (R) and the formula for $M$, hence those for $\bar N$ and $\bar R$.

(3) The abelianization of $\bar\n$ consists of the $x$- and $y$-coordinates of the real embeddings, on which $\rho$ acts with weights $\alpha_j,\beta_j$, $j\le r_1$, and $[\bar\n,\bar\n]$ consists of their $z$-coordinates, with weights $\alpha_j+\beta_j$. If $\alpha_j=0$, then $\sigma_j(\varepsilon(\delta))=1$ for all $\delta$, and $\varepsilon$ is trivial because $\sigma_j$ is injective. Conversely, if $\varepsilon$ is trivial, then $|e^{\alpha_j}|\equiv1$ on $\Delta$, and $\alpha_j=0$ by Lemma~\ref{lem:realweights}(1). The same applies to $\eta$.
\end{proof}

\begin{proof}[Proof of Theorem~\ref{thm:D}]
By Proposition~\ref{prop:heisOK}, the hypotheses of Theorem~\ref{thm:B}(b) hold, with $\Gamma=\Delta\ltimes\Gamma_N$ split and $\rho$ diagonal. Hence $X$ carries no non-constant psh function if and only if no $\alpha_j$ or $\beta_j$ with $j\le r_1$ vanishes, i.e.\ if and only if $\varepsilon$ and $\eta$ are both non-trivial. The space $X$ is non-compact: it fibers over the torus $\C^k/\Delta$ with fiber $N/\Gamma_N$, and $\dim_\R N=6n$ exceeds $\dim R=3r_1+6r_2$.

(1) Suppose $\varepsilon$ and $\eta$ are non-trivial. Then all $\alpha_i$ and $\beta_i$ are non-zero, also for the complex embeddings, since $e^{\alpha_i(\delta)}=\iota_i(\varepsilon(\delta))\ne1$ for some $\delta$. For generic $t\in\C^k$ the map $\rho(t)-1$ is therefore invertible on the $x$- and $y$-coordinates. Hence $G'\subset N$, since $G/N$ is abelian, and $G'N'=N$. Since $N'$ is central in $N$, we get $N'=[G'N',G'N']=[G',G']\subset G'$, hence $G'=N$. Hence $G''=N'=Z(N)\ne1$ and $G'''=1$, and $G$ has derived length $3$. The image of $\Gamma$ in $G/Z(N)=\C^k\ltimes\C^{2n}$ is the discrete group $\Delta\ltimes\iota(\mathcal O_K)^2$. Hence $Z(N)\Gamma$ is closed, and the orbits of $Z(N)$ in $X$ are the Cousin groups $\C^n/\iota(\mathcal O_K)$ of Lemma~\ref{lem:OKcousin}, which are non-compact. Example~\ref{ex:explicit} with $(a,b)=(1,2)$ is an instance.

(2) If $\eta=\varepsilon^{-1}$, then $\alpha+\beta=0$ by Lemma~\ref{lem:realweights}(1). Thus $\rho$ is trivial on $Z(N)$, and $H:=Z(N)$ is central in $G$. The image of $\Gamma$ in $G/H=\C^k\ltimes\C^{2n}$ is the discrete group $\Delta\ltimes\iota(\mathcal O_K)^2$. Hence $H\Gamma$ is closed, the $H$-orbits are the Cousin groups $\C^n/\iota(\mathcal O_K)$ of Lemma~\ref{lem:OKcousin}, and they are non-compact. The base $G/H\Gamma$ is non-compact, since it fibers over $\C^k/\Delta$ with fiber $\C^{2n}/\iota(\mathcal O_K)^2$. Since $\varepsilon$ is non-trivial, $X$ has no non-constant psh function.

(3) The weights on $\bar\n$ are $\alpha_j,\beta_j,\alpha_j+\beta_j$, $j\le r_1$, and (W) holds since $\varepsilon,\eta$ are non-trivial. Hence Theorem~\ref{thm:C} applies.
\end{proof}

\begin{rem}\label{rem:C2pc}
If $\varepsilon$ is non-trivial and $\eta=\varepsilon^{-1}$, Theorem~\ref{thm:D}(2),(3) give a non-compact pseudoconcave $X$ fibered by the central non-compact Cousin groups $\C^n/\iota(\mathcal O_K)$ over the non-compact base $G/H\Gamma$. By the open mapping theorem (P2) the base is pseudoconcave, in agreement with Theorem~\ref{thm:abelian}, which applies to it directly. The central fiber is not a semidirect factor of $G$ split by $\Gamma$. Theorem~\ref{thm:E} therefore does not produce this example; its pseudoconcavity comes from the bracket directions of Lemma~\ref{lem:bracket}.
\end{rem}

\begin{remark}
The Main Theorem of \cite{FG} states: if $G$ is a connected complex solvable Lie group, $\Gamma\subset G$ is discrete, and $H\subset G$ is a connected complex subgroup contained in the center of $G$ such that the $H$-orbits in $G/\Gamma$ are closed, $G/H\Gamma$ is compact, and $H/(H\cap\Gamma)$ is non-compact, then $G/\Gamma$ carries a non-constant pluriharmonic function. In Theorem~\ref{thm:D}(2), with $H=Z(N)$, the proof above shows that all its hypotheses hold except compactness of $G/H\Gamma$, and the conclusion fails. This shows that the hypothesis cannot be dropped, as stated after Theorem~\ref{thm:D}.
\end{remark}

\begin{rem}\label{rem:abelian-compact}
\begin{enumerate}[\rm(1)]
\item \emph{The abelian case.} Replacing $\operatorname{Heis}(\C^n)$ by $\C^n$, with $\Gamma_N=\iota(\mathcal O_K)$ and weights $\alpha_i$, gives the spaces of \cite[Ex.~8.2]{FG} when $K=\Q(2^{1/4})$ and $\varepsilon(m+m'\frac{2\pi i}{\varkappa})=u^m$. There $M=\{0\}\times\C^{r_2}$, $\bar N=\C^{r_1}$, and the weights on $\bar N$ are the non-zero forms $\alpha_j$, $j\le r_1$. Theorem~\ref{thm:B} thus recovers the absence of non-constant psh functions proved in \cite{FG} by a convexity argument.
\item \emph{Compact factors.} If $X_2$ is a compact complex solvmanifold, then a psh function on $X\times X_2$ is constant on the compact slices. Consequently $X\times X_2$ has no non-constant psh function whenever $X$ has none. For instance, $X_2=U_5(\C)/U_5(\Z[i])$, with $U_5$ the group of upper unitriangular $5\times5$ matrices, has a group of derived length $3$. Theorem~\ref{thm:D}(1) shows that non-metabelian groups occur even without such factors.
\end{enumerate}
\end{rem}
\section{Open problems}\label{sec:open}

\subsection{Pseudoconcavity in higher step}
\begin{problem}\label{prob:higher}
Prove Theorem~\ref{thm:C} for split $\Gamma$ and $N$ of arbitrary step, that is, add pseudoconcavity to Theorem~\ref{thm:B}(b) in the split case. The exhaustion of Proposition~\ref{prop:step3} is available; the Levi computation of Lemma~\ref{lem:bracket} must be carried out modulo the lower central series, by downward induction as in Subsection~\ref{subsec:step3} (Remark~\ref{rem:Re}(3)). A positive answer would give pseudoconcave bases of step three, from which Theorem~\ref{thm:E} could produce new examples (Section~\ref{sec:new}).
\end{problem}

\subsection{Non-split \texorpdfstring{$\Gamma$}{Gamma} in higher step}
Subsection~\ref{subsec:step3} treats split $\Gamma$ in every step. For non-split $\Gamma$ in step three or more, the monodromy involves left multiplication by elements $\exp(iQ)$ with $Q\in\bar\rr$. In step two this is a translation of the coset coordinate (Lemma~\ref{lem:coset}(3)). In step three it is not affine: the Baker--Campbell--Hausdorff formula and Lemma~\ref{lem:coset3} give
\[
Y\bigl(\exp(iQ)\exp(iY)\bigr)=Q+Y+\tfrac16[Q,[Q,Y]]-\tfrac13[Y,[Y,Q]],
\]
which is quadratic in $Y$. Consequently Lemma~\ref{lem:affine} and the normal form of Proposition~\ref{prop:normalform} do not carry over without new work. The same normalization should work layer by layer along the lower central series: on each layer the cocycle is a coboundary on the non-zero weights and a homomorphism on the zero weights, to be absorbed by a term $\ell(t)$ as in Section~\ref{sec:pc}. But the coset coordinates of the deeper layers depend polynomially on $Y$, and we have not checked the details. The curves and the downward induction of Subsection~\ref{subsec:step3} do not use the monodromy. The main difficulty therefore lies in constructing an invariant exhaustion adapted to a grading of $\bar\rr$, and in controlling the translation parts on the weight-$0$ set.

\begin{question}
Does Theorem~\ref{thm:B}(b) hold for non-split $\Gamma$ when $N$ has step at least three, for instance when $0$ is not a weight on $\bar\n/[\bar\n,\bar\n]$?
\end{question}

\subsection{Going up}
\begin{problem}\label{prob:going-up}
\begin{enumerate}[\rm(1)]
\item \emph{The form of (Y).} By Lemma~\ref{lem:smoothing}, the corners of the set produced by Theorem~\ref{thm:E} cause no difficulty. Is every pseudoconcave $Y=B/\Gamma_B$ pseudoconcave through a set as in (Y)? This holds for compact $Y$, for pseudoconcave quotients of nilpotent groups, which are compact \cite{Huc10}, \cite[Thm.~7.7]{FG}, for every pseudoconcave space in the settings of Theorems~\ref{thm:abelian} and~\ref{thm:C}, and for spaces obtained from these by products, by going up through compact fibers, or by Theorem~\ref{thm:E}. The proof of Theorem~\ref{thm:E} cannot simply be run with a general pseudoconcave $Z_Y$, since it uses $\varrho_Y$ both in the twist $e^{c\varrho_Y}$ and for the base directions at the corners.
\item \emph{A new example.} Find $X$ with $G$ solvable to which Theorem~\ref{thm:E} applies, but which is not obtained from Theorems~\ref{thm:C} and~\ref{thm:abelian} by products and bundles with compact fiber. Without solvability this is easy but not of interest: for a non-uniform lattice $\Gamma_S\subset SL(2,\C)$ and $X_0$ the manifold of \cite[Prop.~6]{FSZO}, Theorem~\ref{thm:E} applies to $SL(2,\C)/\Gamma_S\times X_0$, which is not a bundle with compact fiber over any solvmanifold, but its pseudoconcavity is elementary. By Remark~\ref{rem:scope}, we expect that this needs a non-compact pseudoconcave base not obtained from these theorems, for instance one of step three (Problem~\ref{prob:higher}).
\item \emph{Non-split $\Gamma$.} Without splitting, $\Gamma$ acts on the coordinates $y$ by affine maps. The translation parts form a cocycle $c\colon\Gamma_B\to\h/W$. Since characters kill $[B,B]$, the subgroup $K=\Gamma_B\cap[B,B]$ acts trivially on $\h$, and $c|_K$ is a $\Gamma_B$-equivariant homomorphism. If $c|_K=0$, then $c$ factors through the abelian group $\Gamma_B/K$, and by Lemma~\ref{lem:char-modulus}, (H2), and Neumann's lemma it is a coboundary, and the proof of Theorem~\ref{thm:E} applies. The obstruction is therefore a non-zero equivariant homomorphism $K\to\h/W$, which needs a weight on $\h/V$ that also occurs in the action of $\Gamma_B$ on $K^{\rm ab}\otimes\C$. Such homomorphisms exist. For example, take the base $B=\C\ltimes_\rho\C^2$, $\Gamma_B=\Delta\ltimes\Lambda$, of \cite[Prop.~6]{FSZO}, with $\Delta$ and $\Lambda$ as in Example~\ref{ex:heis-elliptic} and $\rho(t)=\operatorname{diag}(e^{ct},e^{-ct})$, and $H=\C^2$ with $\Ad((t,x))|_\h=\rho(t)$. Put $\Gamma=\{\exp(\mu+i\lambda)\,(\delta,\lambda):\delta\in\Delta,\ \lambda,\mu\in\Lambda\}$; in the coordinates $(b,F)$ of Section~\ref{sec:going-up} this is $\{((\delta,\lambda),\rho(\delta)^{-1}(\mu+i\lambda))\}$. It is a discrete subgroup, since $\exp(h)\,b\,\exp(h')\,b'=\exp(h+\Ad(b)h')\,bb'$, and the obstruction is $c(\lambda)=i\lambda\bmod W$ on $K=\Lambda$. In this example, however, $G=\C\ltimes\C^4$ has abelian nilradical and Theorem~\ref{thm:abelian}, which needs no splitting, applies.
\item \emph{Non-diagonalizable $\Ad(B)|_\h$}, where Jordan blocks should add polynomial factors to $\varrho_{\mathrm f}$.
\end{enumerate}
\end{problem}

\subsection{Non-abelian bases}
A natural approach to (Q1) for general $G$ is an induction along towers of $G$-equivariant fibrations $X\to G/H\Gamma$ with abelian fiber $H/(H\cap\Gamma)$. If $X$ has no non-constant psh function, neither has the base, a quotient of the lower-dimensional group $G/H$. By the theorem of Remmert and Morimoto \cite{Rem58}, \cite[Thm.~3.2]{Mor66}, see also \cite{AK01}, the fiber is isomorphic to $\C^a\times(\C^*)^b\times C$ with $C$ a Cousin group. Theorem~\ref{thm:E} is a first result on the inductive step.

Theorem~\ref{thm:D}(2) shows that the obvious tower need not be adapted to the monodromy. There $H=Z(N)$ is central, and $\Gamma$ acts trivially on the fiber $\C^n/\iota(\mathcal O_K)$, although $X$ has no non-constant psh function. The normal abelian subgroup $H_1=\{(x,0,z)\}$ behaves better. Conjugation by $(0,\iota(b),0)\in\Gamma_N$ acts on it by $(x,z)\mapsto(x,z-x\iota(b))$, and $\Delta$ acts by $\varepsilon$ on $x$. Hence no non-zero $\C$-linear form on $\mathfrak h_1$ that is real on $H_1\cap\Gamma$ is fixed by $\Gamma$, and the same holds for the base $\C^k\ltimes\C^n_y$ with the action of $\eta$. A structure theorem must therefore allow towers other than the one given by the center.

\begin{conjecture}
Let $X=G/\Gamma$ be non-compact with no non-constant plurisubharmonic function. Then there are connected normal complex subgroups $1=G_0\subset G_1\subset\dots\subset G_m$ of $G$ with $G_m\Gamma$ closed, $G/G_m\Gamma$ compact, and each $G_{i}/G_{i-1}$ abelian with $G_{i}\Gamma$ closed, such that for every $i$ no non-zero $\C$-linear form on $\mathfrak g_i/\mathfrak g_{i-1}$ that is real on the image of $G_i\cap\Gamma$ is fixed by the action of $\Gamma$ by conjugation.
\end{conjecture}

\subsection{Pseudoconvexity}
Every complex nilmanifold carries a plurisubharmonic exhaustion \cite[Zusatz to Prop.~2.9]{Huc10}, \cite[Thm.~8.1]{GMO13}, while the spaces of \cite[Ex.~8.6]{GMO13} and \cite[Ex.~8.2]{FG} are not pseudoconvex. In all these examples the obstruction is a unit eigenvalue off the unit circle.

\begin{question}
If every $\Ad(\gamma)$, $\gamma\in\Gamma$, has all eigenvalues of modulus one, does $X=G/\Gamma$ carry a continuous plurisubharmonic exhaustion?
\end{question}

\section*{Statements and Declarations}

\subsection*{Competing interests}
The authors have no competing interests to declare.

\subsection*{Funding}
The authors received no external funding for the preparation of this article.

\subsection*{Data availability}
Not applicable: no datasets were generated or analyzed in this work.

\subsection*{Author contributions}
Both authors contributed to the conception of the problems, the development of the arguments, and the writing of the manuscript, and both read and approved the final version.

\subsection*{Use of artificial intelligence}
The authors used the AI system Claude (Anthropic) in preparing this article: to draft and typeset the manuscript, to search the literature, and to check computations. Some of the arguments were developed in discussions with it. The authors verified all statements and proofs and take full responsibility for the content.

\end{document}